\documentclass[12pt,final]{amsart}
\usepackage[utf8]{inputenc}
\usepackage[T1]{fontenc}
\usepackage{lmodern}
\usepackage{amsmath,amssymb,amsthm,mathtools}
\usepackage[margin=1in]{geometry}
\usepackage{mathrsfs,microtype}
\usepackage[shortlabels]{enumitem}
\usepackage[ocgcolorlinks,linkcolor=blue,citecolor=blue,urlcolor=blue]{hyperref}
\hypersetup{pdftitle={Reconstructing the Lam\'e moduli in three-dimensional isotropic elasticity},pdfauthor={Ching-Lung Lin, Yi-Hsuan Lin, Hongyu Liu, Gen Nakamura}}
\numberwithin{equation}{section}
\allowdisplaybreaks[2]
\mathtoolsset{showonlyrefs}
\newtheorem{theorem}{Theorem}[section]
\newtheorem{lemma}[theorem]{Lemma}
\newtheorem{proposition}[theorem]{Proposition}
\newtheorem{corollary}[theorem]{Corollary}
\theoremstyle{definition}

\newtheorem{remark}[theorem]{Remark}
\newcommand{\R}{\mathbb R}
\newcommand{\C}{\mathbb C}
\newcommand{\norm}[1]{\lVert #1\rVert}
\newcommand{\para}[1]{\vspace{3mm}\noindent\textbf{#1.}}
\newcommand{\HH}{\mathsf H}
\newcommand{\NN}{\mathsf N}
\newcommand{\cL}{\mathscr L}
\DeclareMathOperator{\Div}{div}
\DeclareMathOperator{\tr}{tr}

\title[Reconstruction of isotropic elasticity]{Reconstructing the Lam\'e moduli in three-dimensional isotropic elasticity}

\author[C.-L. Lin]{Ching-Lung Lin}
\address{Department of Mathematics, National Cheng Kung University, Tainan 701, Taiwan.}
\email{cllin2@mail.ncku.edu.tw}

\author[Y.-H. Lin]{Yi-Hsuan Lin}
\address{Department of Applied Mathematics, National Yang Ming Chiao Tung University, Hsinchu, Taiwan \& Faculty of Mathematics, University of Duisburg-Essen, Essen, Germany}
\email{yihsuanlin3@gmail.com}

\author[H. Liu]{Hongyu Liu}
\address{Department of Mathematics, City University of Hong Kong, Kowloon, Hong Kong, China}
\email{hongyu.liuip@gmail.com, hongyliu@cityu.edu.hk}

\author[G. Nakamura]{Gen Nakamura}
\address{Department of Mathematics, Hokkaido University, Japan}
\address{Research Center of Mathematics for Social Creativity, Research Institute for Electronic Science, Hokkaido University, Japan}
\email{nakamuragenn@gmail.com}

\date{}

\begin{document}
	
	\begin{abstract}
		We establish the first exact reconstruction of both smooth Lam\'e moduli in three-dimensional isotropic elasticity from the full static displacement-to-traction map. For each null direction, measurements on a single material determine the space of restrictions of the leading complex geometrical optics amplitudes to an exterior shell. From this space we construct local transport frames without prior knowledge of either modulus in the interior. Combining the shear amplitudes on the shell with the holomorphic structure in the null direction gives the scaled displacement. A scalar equation for the pressure amplitudes then determines both moduli by integration along paths. We also give an independent proof of global uniqueness combining a longitudinal identity with mixed pressure--shear moments.
	\end{abstract}
	
	\maketitle
	\tableofcontents
	
	\section{Introduction}\label{sec:introduction}
	
	We reconstruct both Lam\'e moduli of a three-dimensional isotropic elastic body from the traction corresponding to each prescribed static boundary displacement.
	
	Let $\Omega\subset\R^3$ be a bounded connected domain with $C^\infty$ boundary, and let $\lambda,\mu\in C^\infty(\overline\Omega)$ satisfy the strong convexity condition
	\begin{equation}\label{eq:positivity}
		\mu>0,\quad 3\lambda+2\mu>0\quad\text{on }\overline\Omega.
	\end{equation}
	For a displacement $u:\Omega\to\R^3$, the elasticity operator is given by
	\begin{equation}\label{eq:elasticity}
		L_{\lambda,\mu}u=\Div(\mu(\nabla u+\nabla u^T))+\nabla(\lambda\Div u),\quad (\nabla u)_{ab}=\partial_bu_a.
	\end{equation}
	In component formulas we write all sums explicitly. For each $f\in H^{1/2}(\partial\Omega)^3$, the Dirichlet problem $L_{\lambda,\mu}u=0$ in $\Omega$, $u=f$ on $\partial\Omega$, has a unique solution $u\in H^1(\Omega)^3$. The associated \emph{displacement-to-traction (DtT) map} is
	\begin{equation}\label{eq:DNdefinition}
		\Lambda_{\lambda,\mu}:H^{1/2}(\partial\Omega)^3\to H^{-1/2}(\partial\Omega)^3,\quad f\mapsto[\mu(\nabla u+\nabla u^T)+\lambda(\Div u)I]\nu|_{\partial\Omega},
	\end{equation}
	where $\nu$ is the outward unit normal. The elastic energy form defines the traction for nonsmooth data. We use the same notation for the complex-linear extension of $\Lambda_{\lambda,\mu}$.
	
	For constant moduli, the symbol of $-L_{\lambda,\mu}$ at a nonzero real covector $\xi$ has eigenvalue $\mu|\xi|^2$ on $\xi^\perp$ and $(\lambda+2\mu)|\xi|^2$ in the direction of $\xi$. When $\mu$ varies, the terms involving $\nabla\mu$ in \eqref{eq:elasticity} couple the transverse and longitudinal components. The question is how to recover both moduli from measurements of the total traction.
	
	\begin{theorem}[Reconstruction]\label{thm:exactreconstruction}
		Let $\Omega\subset\R^3$ be a bounded connected domain with smooth boundary, and let $\lambda,\mu\in C^\infty(\overline\Omega)$ satisfy \eqref{eq:positivity}. Then the Lam\'e moduli $\lambda$ and $\mu$ can be reconstructed throughout $\Omega$ from the DtT map $\Lambda_{\lambda,\mu}$.
	\end{theorem}
	
	The reconstruction uses the exact DtT map of a single material and requires no smallness or analyticity assumptions. Global uniqueness follows immediately.
	
	\begin{corollary}[Global uniqueness]\label{cor:uniqueness}
		Let $(\lambda_j,\mu_j)$, $j=1,2$, satisfy the assumptions of Theorem~\ref{thm:exactreconstruction} on the same domain. If $\Lambda_{\lambda_1,\mu_1}=\Lambda_{\lambda_2,\mu_2}$, then $\lambda_1=\lambda_2$ and $\mu_1=\mu_2$ in $\Omega$.
	\end{corollary}
	
	\subsection{Related results and motivation}
	
	For the linearized problem at a constant pair of Lam\'e moduli, inversion formulas for both perturbations were obtained in \cite{Ike90}. For the nonlinear problem, the symbol of the DtT map gives the normal derivatives of the moduli in two dimensions \cite{ANS91} and the full boundary Taylor series in dimensions $n\ge2$ \cite{NU95,TL23}. Boundary determination from localized measurements was studied in \cite{LN} for Lam\'e moduli of finite regularity. The boundary values can also be recovered almost surely in the random error model of \cite{CLLZ21}.
	
	If both moduli are real analytic near $\overline\Omega$, their boundary Taylor series determine them throughout $\Omega$ by analytic continuation. In the smooth case, perturbations compactly supported in $\Omega$ leave all boundary jets unchanged. The layer stripping algorithm in \cite{NU97} uses a Riccati equation to approximate the DtT map on successive interior surfaces and repeats the boundary determination on each surface.
	
	For piecewise constant Lam\'e moduli on a known partition, Lipschitz stability from local boundary measurements holds under geometric assumptions on the interfaces \cite{BFMRV14,BFV14}. For the Neumann-to-Dirichlet map, the results in \cite{EHMR21} include a Lipschitz estimate for ordered pairs of moduli in a finite-dimensional class and numerical reconstructions obtained by minimizing a regularized Kohn--Vogelius functional.
	
	Suppose a finite set of measurements gives a Lipschitz stability estimate on a compact subset of a finite-dimensional coefficient space. Since the data misfit controls the coefficient error, minimizing the misfit over a sufficiently fine finite net gives an initial guess within the convergence radius of Landweber iteration \cite{AS22} or the Levenberg--Marquardt method \cite{INN27}. For exact data and sufficiently regular forward maps, both methods converge locally under H\"older stability with exponent greater than $1/2$ \cite{dHQS12,INN27}.
	
	Monotonicity methods recover the outer shape of positive and negative inclusions \cite{EGH25}. Divergence-free localization recovers the outer shape of inclusions in $\mu$ independently of inhomogeneities in $\lambda$ \cite{GHP26}.
	
	In two dimensions, global uniqueness for both variable moduli was proved in \cite{IY15}. Earlier three-dimensional results assume small gradients of the shear moduli \cite{ER02,NU03} or additional structure on $\mu$, such as axial symmetry, separation of variables or quasianalyticity in one direction \cite{CJLT26}. For partial data with constant shear moduli, see \cite{IUY12}. At a fixed positive frequency outside the Dirichlet spectrum, the full time-harmonic map determines both smooth moduli and a smooth positive mass density \cite{DDDZ26}.
	
	Global uniqueness for the three-dimensional static problem with smooth moduli satisfying \eqref{eq:positivity} was recently established in \cite{DD26U,OAI}. Both proofs compare the transport equations of two materials with the same DtT map. The matrix integral identities and Cauchy--Plemelj factorization in \cite{DD26U} also lead to logarithmic stability \cite{DD26S}. This estimate alone does not imply the H\"older bound used in the local convergence results above.
	
	The choice of boundary displacements illustrates the difference between uniqueness and reconstruction. In \cite[Propositions~4.2 and~5.3]{OAI}, one uses both moduli of the first material to construct complex geometrical optics (CGO) solutions. Prescribing the same displacements for the second material gives the same tractions. How can we recover the leading CGO amplitudes from $\Lambda_{\lambda,\mu}$ alone?
	
	\subsection{Idea of the reconstruction}
	
	For the scalar conductivity equation, a boundary integral equation determines the trace of a CGO solution with prescribed asymptotic behavior \cite{Nachman}. For a related construction on admissible manifolds, see \cite{KSU}. In elasticity, both moduli enter the equations for the leading amplitudes. Extend the Euclidean dot product bilinearly to $\C^3$ and fix $\theta\in\C^3\setminus\{0\}$ satisfying the null condition $\theta\cdot\theta=0$. Use the boundary jets to extend the moduli smoothly to a ball $\mathcal B\supset\overline\Omega$ with constant values $(\lambda_0,\mu_0)$ on an outer shell $\mathcal A$. The CGO solutions $u_h$ constructed in Section~\ref{sec:physical} satisfy $e^{-\theta\cdot x/h}(u_h,\Div u_h)\to(a_0,b_0)$ in $L^2(\mathcal B)^4$ as $h\to0^+$. The leading state $Z=(a_0,b_0)$ satisfies the matrix transport system \eqref{eq:Rlead}--\eqref{eq:Slead} with $\theta\cdot a_0=0$. For general matrix transport equations, an invertible solution tending to the identity at infinity need not exist \cite[Section~1]{ER04}. The erratum \cite{NU03} to \cite{NU94} explains the related difficulty of prescribing initial data.
	
	By varying the boundary displacement freely, we recover for each $\theta$ the space of restrictions of leading states to $\mathcal A$. We call this family of spaces the \emph{shell data} and use it to choose local frames without imposing a normalization at infinity. We adapt the construction of elastic solutions and the passage to weak limits in \cite[Sections~3--5]{OAI}. Our use of holomorphic dependence on the null direction and the reduction to a first-order system for the shear modulus are motivated by \cite[Section~6]{OAI}.
	
	For each displacement on $\partial\mathcal B$, the measured map and a Dirichlet problem in $\mathcal B\setminus\overline\Omega$ determine $(u,\Div u)$ on $\mathcal A$. By Proposition~\ref{prop:CGOrealization} and density, every leading state restricted to $\mathcal A$ is a limit of weighted observations of exact elastic solutions. Conversely, by \eqref{eq:uniformobservation}, every weak limit of such observations as $h\to0$ is the restriction of a leading state. This gives the shell projection in \eqref{eq:projectorformula}.
	
	The shell data determine whether two smooth leading states agree at an interior point $x$ even before we know their values there. Normalize $\theta$ by $|\operatorname{Re}\theta|=1$ and put $n=\operatorname{Re}\theta\times\operatorname{Im}\theta$. The functions $p(y)=\theta\cdot(y-x)$ and $q(y)=n\cdot(y-x)$ vanish at $x$ and are annihilated by $D_\theta=\theta\cdot\nabla$. For smooth leading states $Z_1,Z_2$, the sum $pZ_1+qZ_2$ is a leading state vanishing at $x$. To prove the converse, we use a smooth transport frame in which the components are holomorphic in $\mathfrak z=\theta\cdot y$ for fixed $t=n\cdot y$. Integration along the segment from $x$ to $y$ then gives the decomposition $Z=pZ_1+qZ_2$ whenever $Z(x)=0$ (Lemma~\ref{lem:fiber}).
	
	Let $\mathcal E_x(\theta)$ be the quotient of the smooth shell space by the restrictions of these sums. Evaluation identifies $\mathcal E_x(\theta)$ with $\theta^\perp\times\C$, where $\theta^\perp=\{a\in\C^3:\theta\cdot a=0\}$. The null lines $[\theta]=\C\theta$ form the projective null conic in $\mathbb{CP}^2$, which we identify with $\mathbb{CP}^1$. The quotients form a rank-three bundle $\mathcal E$ over $\mathcal B\times\mathbb{CP}^1$. The shell data determine local frames and the matrices of the transport operator in $x$ and the Cauchy--Riemann operator in $[\theta]$.
	
	Write $\sqrt\mu\,a_0=X\theta+\gamma n$. For fixed $\theta$, the equation $D_\theta\gamma=0$ makes the shear amplitude $\gamma$ holomorphic in $\mathfrak z$ on each plane $n\cdot y=t$. Cauchy's integral formula recovers $\gamma$ from the shell values $\sqrt{\mu_0}\,n\cdot a_0$. Varying $t$ gives $\gamma$ throughout $\mathcal B$ without changing $\theta$.
	
	Adding a multiple of $\theta$ to the scaled displacement leaves $\gamma$ unchanged. To recover $X$, we fix $x$ and vary $[\theta]$. Write $\mathcal E_x$ for the restriction of $\mathcal E$ to $\{x\}\times\mathbb{CP}^1$. Under evaluation, each component of a global holomorphic section of $\mathcal E_x$ is a holomorphic function on $\mathbb{CP}^1$ and is constant. Since no nonzero vector is orthogonal to every null direction, the global holomorphic sections are precisely the constant pairs $(0,b)$. Their values at $[\theta]$ form the pure divergence line $\mathcal Z_x(\theta)$. These lines form a subbundle $\mathcal Z$ of $\mathcal E$.
	
	Modulo $\mathcal Z_x(\theta)$, a state is determined by its displacement. By Lemma~\ref{lem:canonicaldisplacement}, there is a unique holomorphic family of linear maps from $\mathcal E_x(\theta)/\mathcal Z_x(\theta)$ to $\theta^\perp$ with the prescribed shear component in every direction. The family sends the class of $(a_0,b_0)$ to $\sqrt\mu\,a_0$. In particular, we recover $X$ even for pressure states, for which $\gamma=0$.
	
	For fixed $\theta$, a nonvanishing $C^1$ local section $e$ of $\mathcal Z$ and its covariant derivative in the direction $\theta$ span the pressure plane $\{\gamma=0\}$. We obtain two independent pressure solutions by canceling the shear components of three leading states. Since $D_\theta\gamma=0$, linear combinations with shear amplitudes as coefficients still solve the transport equations. The resulting pairs $(D_\theta X,X)$ are linearly independent and determine both coefficients of the scalar equation $D_\theta^2X+A_\theta D_\theta X+B_\theta X=0$. Since $A_\theta=-D_\theta\log c$ with $c=(\lambda+\mu)/(\lambda+2\mu)$, varying $\theta$ gives $\nabla\log c$. Integration from the shell recovers $c$.
	
	By \eqref{eq:operinvariants}, $A_\theta$ and $B_\theta$ also determine $V_\theta=\theta^TK\theta$ for a real symmetric trace-free tensor $K$. Three suitably chosen null directions suffice to recover $K$. For $\eta=\log\sqrt\mu$, we express the trace-free Hessian of $\eta$ in terms of $K$, $c$, the first two derivatives of $\log c$ and $\nabla\eta$. Taking the divergence gives a first-order system for $(\eta,\nabla\eta,\tfrac13\Delta\eta)$ along paths from the shell. Solving this system gives $\mu$, and $\lambda=\mu(2c-1)/(1-c)$.
	
	For the two materials in Corollary~\ref{cor:uniqueness}, let $c_j$ and $K_j$ denote $c$ and $K$ for $(\lambda_j,\mu_j)$, $j=1,2$. The longitudinal identity in \cite{ER02} gives $K_1=K_2$ but leaves an ambiguity even when one pair of moduli is constant (Remark~\ref{rem:radial}). Mixed pressure--shear moments give $c_1=c_2$.
	
	\para{Organization of the paper} Section~\ref{sec:physical} constructs the elastic CGO solutions. In Section~\ref{sec:transportdata} we recover the transport bundle from the boundary measurements. Section~\ref{sec:reconstruction} completes the proof of Theorem~\ref{thm:exactreconstruction}. Section~\ref{sec:uniqueness} contains the proof by mixed pressure--shear moments. Appendix~\ref{app:notation} collects the main notation.

	\section{Physical complex geometrical optics solutions}\label{sec:physical}
	
	The transport equations govern the leading displacement and divergence amplitudes $(a_0,b_0)$. On every smaller concentric ball, a smooth solution of the transport equations with $\theta\cdot a_0=0$ is the weighted $L^2$ limit of the displacement and divergence of exact elastic solutions. For $\gamma=0$, the scalar transport equation reduces to the homogeneous pressure equation used in Section~\ref{sec:reconstruction}. For $\gamma\ne0$, the source term enters the mixed identity in Section~\ref{sec:uniqueness}.
	
	\subsection{The displacement--divergence system}\label{subsec:augmented}
	
	Fix a coefficient pair $(\lambda,\mu)$ and write $L:=L_{\lambda,\mu}$, $k:=\lambda+\mu$, and $\ell:=\lambda+2\mu$. The strong convexity condition \eqref{eq:positivity} gives $k>\mu/3$ and $\ell>4\mu/3$. Set $c=k/\ell$. Since $4k-\ell=3\lambda+2\mu>0$ and $\ell-k=\mu>0$, $1/4<c<1$. Write $A:B:=\sum_{i,j}A_{ij}B_{ij}$ for matrix contraction and $(v\otimes w)_{ij}:=v_iw_j$ for the tensor product. For a $3\times3$ matrix $A$, denote the trace-free part by $A^{\mathrm{tf}}=A-(\tr A)I/3$. For a vector field $u$ and an independent scalar field $p$, set
	\begin{align}
		R(u,p)&:=\mu\Delta u+k\nabla p+(\nabla u+\nabla u^T)\nabla\mu+p\nabla\lambda,\label{eq:reducedu}\\
		S_0(u,p)&:=\ell\Delta p+2\nabla k\cdot\nabla p+2\nabla\mu\cdot\Delta u+2\nabla^2\mu:\nabla u+(\Delta\lambda)p.\label{eq:reducedp}
	\end{align}
	For $p=\Div u$, expanding \eqref{eq:elasticity} gives $R(u,p)=Lu$. Taking the divergence gives $S_0(u,p)=\Div Lu$. Subtracting $2\mu^{-1}\nabla\mu\cdot R(u,p)$ from $S_0(u,p)$ cancels $2\nabla\mu\cdot\Delta u$. The operator $\cL(u,p):=(\mu^{-1}R(u,p),\ell^{-1}(S_0(u,p)-2\mu^{-1}\nabla\mu\cdot R(u,p)))$ has principal part $\Delta I_4$ and satisfies $\cL(u,\Div u)=0$ for every elastic solution. For the reduction to a system for $(u,\Div u)$ with diagonal principal part, see \cite{Weck69} and the discussion in \cite[Section~1]{IY04}.
	
	\subsection{Transport on the null planes}\label{subsec:transport}
	
	Put $\mathsf{i}=\sqrt{-1}$. Hilbert space inner products are Hermitian and linear in the second argument. A nonzero vector $\theta\in\C^3$ is null if $\theta\cdot\theta=0$. Set $\theta^\perp=\{\xi\in\C^3:\theta\cdot\xi=0\}$. Write $D_\theta=\theta\cdot\nabla$ and $D=D_\theta$ for fixed $\theta$. For a null vector, the real and imaginary parts are orthogonal and have equal length. A null vector is \emph{normalized} if $|\operatorname{Re}\theta|=1$. For a normalized null vector, write $\theta=e_1+\mathsf{i}e_2$ with $e_1,e_2$ real and orthonormal. Then $\theta\cdot\bar\theta=2$. Set $n=e_1\times e_2$, $\bar D=\bar\theta\cdot\nabla$, and $v_n=n\cdot\nabla v$ for a scalar function $v$.
	
	For $h>0$, set $E_h=e^{\theta\cdot x/h}$ and consider a formal expansion $u_h=E_h(a_0+ha_1+\cdots)$ of an elastic displacement. The coefficient of $h^{-2}$ in $E_h^{-1}Lu_h$ is $\mu(\theta\cdot\theta)a_0+k\theta(\theta\cdot a_0)$. Since $k>0$ and $\theta$ is null, the coefficient vanishes precisely when $\theta\cdot a_0=0$. Under the constraint $\theta\cdot a_0=0$, the term of order $h^{-1}$ in $E_h^{-1}\Div u_h$ vanishes, leaving $b_0=\Div a_0+\theta\cdot a_1$ at order $h^0$.
	
	Since $E_h^{-1}\Delta(E_h v)=\Delta v+2h^{-1}Dv$ and the coefficient of $h^{-1}$ in $E_h^{-1}\nabla u_h$ is $a_0\otimes\theta$, the terms of order $h^{-1}$ in $E_h^{-1}R(u_h,\Div u_h)=0$ and $E_h^{-1}S_0(u_h,\Div u_h)=0$ give
	\begin{align}
		R^\theta(a,b)&:=2\mu Da+(D\mu)a+\theta(kb+\nabla\mu\cdot a),\quad R^\theta(a_0,b_0)=0,\label{eq:Rlead}\\
		S^\theta(a,b)&:=2\ell Db+2(Dk)b+4\nabla\mu\cdot Da+2(D\nabla\mu)\cdot a,\quad S^\theta(a_0,b_0)=0.\label{eq:Slead}
	\end{align}
	
	We call a pair $(a_0,b_0)$ satisfying $\theta\cdot a_0=0$ and \eqref{eq:Rlead}--\eqref{eq:Slead} a \emph{leading state}. For the remainder of this subsection, fix a normalized null vector $\theta$. Since $\theta\cdot\theta=\theta\cdot n=0$, $\theta^\perp=\C\theta\oplus\C n$. Write $a_0=a_{0,\parallel}\theta+a_{0,\perp}n$, where $a_{0,\parallel}=\bar\theta\cdot a_0/2$ and $a_{0,\perp}=n\cdot a_0$. Set $r=\sqrt\mu$ and $\rho=r^{-2}=\mu^{-1}$. Define the scaled longitudinal amplitude $X$ and the shear amplitude $\gamma$ by
	\begin{equation}\label{eq:a}
		X:=ra_{0,\parallel},\quad \gamma:=ra_{0,\perp},\quad a_0=r^{-1}(X\theta+\gamma n).
	\end{equation}
	Taking the dot products of \eqref{eq:Rlead} with $n$ and $\bar\theta/2$ gives $2\mu Da_{0,\perp}+(D\mu)a_{0,\perp}=2rD\gamma=0$ and $2\mu Da_{0,\parallel}+2(D\mu)a_{0,\parallel}+kb_0+\mu_n a_{0,\perp}=0$, respectively. Since $\mu a_{0,\parallel}=rX$ and $\mu_n a_{0,\perp}=2r_n\gamma$, the two scalar equations become
	\begin{equation}\label{eq:amplitudetransport}
		D\gamma=0,\quad 2D(rX)=-kb_0-2r_n\gamma.
	\end{equation}
	In particular, $D(ra_0)=(DX)\theta$ and $DX=-kb_0/(2r)-\tfrac12\nabla\log\mu\cdot(ra_0)$.
	
	A leading state with $\gamma=0$ is called a \emph{pressure state}, since the leading displacement $a_0=r^{-1}X\theta$ is parallel to the complex phase gradient $\theta$, in analogy with the longitudinal polarization of pressure waves. For a pressure state, $2D(rX)=-kb_0$, so $(DX,X)$ determines $(a_{0,\parallel},b_0)$ for a fixed material. Subsection~\ref{sec:canonicaldisplacement} identifies $X$ from boundary measurements.
	
	To eliminate $b_0$ and obtain an equation for the pressure amplitude, write $z=rX=\mu a_{0,\parallel}$, $T=(\ell/\mu)b_0$, and $\beta=\mu c$. Since $kb_0=\beta T$, the equation for $D(rX)$ already involves only $z,T,\gamma$. To find $DT$, divide \eqref{eq:Slead} by $2\mu$ and eliminate $2\mu Da_0$ using \eqref{eq:Rlead}. The result is
	\[
	0=\frac{\ell}{\mu}Db_0+\Big(\frac{Dk}{\mu}-\frac{kD\mu}{\mu^2}\Big)b_0+\Big(\frac{D\nabla\mu}{\mu}-\frac{2D\mu}{\mu^2}\nabla\mu\Big)\cdot a_0 .
	\]
	Since $D(\ell/\mu)=D(k/\mu)=(Dk)/\mu-k(D\mu)/\mu^2$, the first two terms sum to $D((\ell/\mu)b_0)=DT$. Differentiating $\nabla\rho=-\mu^{-2}\nabla\mu$ gives $-\mu D\nabla\rho=(D\nabla\mu)/\mu-2(D\mu)\nabla\mu/\mu^2$, so $DT=\mu(D\nabla\rho)\cdot a_0$. Inserting $a_0=(z/\mu)\theta+(\gamma/r)n$ and using $(D\nabla\rho)\cdot\theta=D^2\rho$ and $(D\nabla\rho)\cdot n=D(\rho_n)$ gives
	\begin{equation}\label{eq:triangular}
		D\gamma=0,\quad Dz=-\frac{\beta}{2}T-r_n\gamma,\quad DT=(D^2\rho)z+rD(\rho_n)\gamma.
	\end{equation}
	To eliminate $T$ from \eqref{eq:triangular}, we choose a positive weight $w$ so that the coefficient of $T$ in $w^2Dz$ is constant. Writing $Y=wz$, we have $D(w^2Dz)=D(wDY-YDw)=wD^2Y-YD^2w$, with no first derivative of $Y$. Fix $B>0$ and set
	\begin{equation}\label{eq:definitions}
		w:=\sqrt{B/\beta},\quad \sigma:=wr=\sqrt{B/c},\quad Y:=wz=\sigma X.
	\end{equation}
	In Subsection~\ref{subsec:exterior} we take $B$ equal to the shell value of $\beta$ so that $w=1$ on $\mathcal A$. Differentiating $wDY-YDw=w^2Dz=-BT/2-w^2r_n\gamma$ and substituting the equations for $DT$ and $D\gamma$ in \eqref{eq:triangular} gives
	\begin{equation}\label{eq:scalarop}
		\begin{aligned}
			D^2Y+V_\theta Y=-\Big(\frac{D(w^2r_n)}{w}+\frac{Br}{2w}D(\rho_n)\Big)\gamma,\quad \text{where}\quad V_\theta:=\frac{B}{2w^2}D^2\rho-\frac{D^2w}{w}.
		\end{aligned}
	\end{equation}
	Differentiating $\rho_n=-2r_n/r^3$ gives $D(\rho_n)=-2D(r_n)/r^3+6(Dr)r_n/r^4$. Since $w-B/(wr^2)=w(1-c)>0$, the coefficient of $-\gamma$ equals $w(1-c)D(r_n)+(2Dw+3BDr/(wr^3))r_n$. Define the material tensors
	\begin{align}
		\HH&:=\frac{B}{2w^2}\nabla^2(r^{-2})-\frac{\nabla^2w}{w}=\frac{B}{2w^2}\nabla^2\rho-\frac{\nabla^2w}{w},\label{eq:H}\\
		\NN&:=w(1-c)\nabla^2r+\Big(2\nabla w+\frac{3B}{wr^3}\nabla r\Big)\otimes\nabla r.\label{eq:N}
	\end{align}
	The identities $D^2v=\theta^T(\nabla^2v)\theta$, $D(r_n)=\theta^T(\nabla^2r)n$ and $(Dw)r_n=\theta^T(\nabla w\otimes\nabla r)n$ express the coefficients of $Y$ and $-\gamma$ as $V_\theta=\theta^T\HH\theta$ and $\theta^T\NN n$, respectively. The tensor $\HH$ is symmetric. With $\mathcal P_\theta:=D^2+V_\theta$, every leading state satisfies
	\begin{equation}\label{eq:scalartransport}
		\mathcal P_\theta Y=-(\theta^T\NN n)\gamma,\quad D\gamma=0.
	\end{equation}
	For a pressure state, $Y=\sigma X$ satisfies $D^2Y+V_\theta Y=0$.
	
	Conversely, given $(Y,\gamma)$ satisfying \eqref{eq:scalartransport}, set $z=Y/w$ and $T=-2(Dz+r_n\gamma)/\beta$. Differentiating $BT=-2(wDY-(Dw)Y+w^2r_n\gamma)$ and using \eqref{eq:scalartransport} gives $DT=(D^2\rho)Y/w+rD(\rho_n)\gamma$, the third equation of \eqref{eq:triangular}. Since $\beta=B/w^2$ and $\mu/\ell=1-c$, the amplitudes are
	\begin{equation}\label{eq:inverseamps}
		z=\frac{Y}{w},\quad a_{0,\parallel}=\frac{Y}{wr^2},\quad T=-\frac{2w}{B}DY+\frac{2Dw}{B}Y-\frac{2w^2}{B}r_n\gamma,\quad b_0=(1-c)T,
	\end{equation}
	and $a_0=a_{0,\parallel}\theta+(\gamma/r)n$.
	
	Section~\ref{sec:uniqueness} also uses the contraction of $\NN$ with $\theta$ in place of $n$. For $\sigma=wr$, the terms containing $D^2w$ in $D^2(wr)+V_\theta wr$ cancel by \eqref{eq:scalarop}. Using $D^2\rho=-2r^{-3}D^2r+6r^{-4}(Dr)^2$ and $B/(wr^2)=wc$, we obtain
	\begin{equation}\label{eq:longcompat}
		\begin{aligned}
			\mathcal P_\theta\sigma&=wD^2r+2(Dw)(Dr)+rD^2w+\frac{Br}{2w}D^2\rho-rD^2w\\
			&=w(1-c)D^2r+2(Dw)(Dr)+\frac{3B}{wr^3}(Dr)^2=\theta^T\NN\theta,
		\end{aligned}
	\end{equation}
	where the last equality follows from \eqref{eq:N}.
	
	\subsection{Physical solutions and the conjugated elasticity operator}\label{subsec:rightinverse}
	
	Let $\widehat v$ denote the Fourier transform of $v$. For $s\in\R$ and $h>0$, define the semiclassical Sobolev norm by $\|v\|_{H_h^s(\R^3)}:=\|(1+h^2|\xi|^2)^{s/2}\widehat v(\xi)\|_{L^2_\xi}$. For an open set $U\subset\R^3$, equip $H_h^s(U)$ with the restriction norm $\|v\|_{H_h^s(U)}:=\inf\{\|\widetilde v\|_{H_h^s(\R^3)}:\widetilde v|_U=v\}$.
	
	\begin{proposition}\label{prop:CGOrealization}
		Let $\mathcal U'\Subset\mathcal U$ be concentric balls. Assume the coefficients are smooth in $\mathcal U$ and satisfy \eqref{eq:positivity}. Fix a nonzero null vector $\theta$. Let $(a_0,b_0)$ be smooth on a neighborhood of $\overline{\mathcal U}$ and satisfy $\theta\cdot a_0=0$ and \eqref{eq:Rlead}--\eqref{eq:Slead} in $\mathcal U$. For every positive integer $M$ and all sufficiently small $h>0$, the elasticity equation $Lu_h=0$ in $\mathcal U'$ admits a solution of the form
		\begin{equation}\label{eq:CGOstatement}
			e^{-\theta\cdot x/h}u_h=\sum_{j=0}^M h^ja_j+r_h,\quad \|r_h\|_{H_h^K(\mathcal U')}\le C_Kh^{M-1},
		\end{equation}
		for every fixed integer $K\ge2$. The amplitudes are smooth and independent of $h$. The constant $C_K$ depends only on $M,K,\theta$, the coefficients, the prescribed leading state, and the two balls. For $M\ge3$, $e^{-\theta\cdot x/h}(u_h,\Div u_h)\to(a_0,b_0)$ in $L^2(\mathcal U')^4$ with error $O(h)$.
	\end{proposition}
	
	We first construct a right inverse for $P_{\theta,h}:=E_h^{-1}LE_h$ to correct the displacement. Since $E_h^{-1}\Div(E_hr_h)=\Div r_h+h^{-1}\theta\cdot r_h$, a correction of order $h^{M-1}$ in $H_h^1$ contributes $O(h^{M-2})$ to the weighted divergence in $L^2$.
	
	\begin{lemma}[A right inverse for the conjugated elasticity operator]\label{lem:conjugatedLameInverse}
		Let $\mathcal U'\Subset\mathcal V\Subset\mathcal U$ be concentric balls as in Proposition~\ref{prop:CGOrealization}. Fix a normalized null vector $\theta$. For all sufficiently small $h>0$, every $U\in C_c^\infty(\mathcal V)^4$ satisfies
		\begin{equation}\label{eq:Carleman}
			\|E_h^{-1}U\|_{H_h^1(\R^3)}\le Ch\|E_h^{-1}\cL U\|_{H_h^{-1}(\R^3)}.
		\end{equation}
		For the same range of $h$, the operator $P_{\theta,h}$ admits a bounded linear right inverse $F\mapsto r_F$ on $L^2(\mathcal V)^3$. For every $F\in L^2(\mathcal V)^3$, $r_F$ satisfies $P_{\theta,h}r_F=F$ in $\mathcal V$, $\|r_F\|_{L^2(\mathcal V)}\le C\|F\|_{L^2(\mathcal V)}$, and
		\begin{equation}\label{eq:physicalrightinverse}
			\|r_F\|_{H_h^2(\mathcal U')}\le C\|F\|_{L^2(\mathcal V)}.
		\end{equation}
		For every fixed integer $K\ge2$ and $F\in H^{K-2}(\mathcal V)^3$,
		\begin{equation}\label{eq:higherphysicalinverse}
			\|r_F\|_{H_h^K(\mathcal U')}\le C_K(\|F\|_{L^2(\mathcal V)}+h^2\|F\|_{H_h^{K-2}(\mathcal V)}).
		\end{equation}
		The constants are independent of $h$ and may depend on the balls, $\theta$, the coefficients, and the Sobolev order.
	\end{lemma}
	
	\begin{proof}
		Set $\varphi=-\operatorname{Re}\theta\cdot x$, $\varphi_\epsilon=\varphi+h\varphi^2/(2\epsilon)$ and $W=e^{\varphi_\epsilon/h}U$. For $0<h\ll\epsilon\ll1$, $\nabla\varphi_\epsilon$ is uniformly bounded on $\mathcal V$. Since $\cL-\Delta I_4$ has order at most one and $he^{\varphi_\epsilon/h}\partial_j U=(h\partial_j-\partial_j\varphi_\epsilon)W$, we have $h\|e^{\varphi_\epsilon/h}(\cL-\Delta I_4)U\|_{L^2}\le C\|W\|_{H_h^1}$. Applying \cite[Lemma~2.1]{ST} componentwise to $W$ at Sobolev index $-1$ and using $\|\cdot\|_{H_h^{-1}}\le\|\cdot\|_{L^2}$ gives
		\[
		\|W\|_{H_h^1}\le C\sqrt\epsilon (h\|e^{\varphi_\epsilon/h}\cL U\|_{H_h^{-1}}+\|W\|_{H_h^1}),
		\]
		where all norms are taken on $\R^3$ and $C$ is independent of $h$ and $\epsilon$. Fix $\epsilon>0$ with $C\sqrt\epsilon\le1/2$ and absorb the last term for all sufficiently small $h>0$. To obtain \eqref{eq:Carleman}, write $e^{\varphi_\epsilon/h}=e^{\varphi^2/(2\epsilon)}e^{\mathsf{i}\operatorname{Im}\theta\cdot x/h}E_h^{-1}$. For $\chi\in C_c^\infty(\mathcal U)$ equal to one near $\overline{\mathcal V}$, multiplication by $\chi e^{\pm\varphi^2/(2\epsilon)}$ is uniformly bounded in $h$ on $H_h^1$ by the product rule and on $H_h^{-1}$ by duality. The oscillatory factor translates the semiclassical Fourier variable by a fixed vector.
		
		Apply \eqref{eq:Carleman} to $U=(u,\Div u)$ with $u\in C_c^\infty(\mathcal V)^3$. By \eqref{eq:reducedu}--\eqref{eq:reducedp}, $\cL(u,\Div u)=(\mu^{-1}Lu,\ell^{-1}(\Div Lu-2\mu^{-1}\nabla\mu\cdot Lu))$. Put $g=E_h^{-1}Lu$. Since $E_h^{-1}\Div Lu=\Div g+h^{-1}\theta\cdot g$ and $h\nabla:L^2\to H_h^{-1}$ is uniformly bounded, \eqref{eq:Carleman} gives
		\[
		\|E_h^{-1}(u,\Div u)\|_{H_h^1}\le Ch(\|g\|_{L^2}+\|\Div g+h^{-1}\theta\cdot g\|_{H_h^{-1}})\le C\|g\|_{L^2}.
		\]
		Taking $u=E_h v$ gives $\|v\|_{L^2}\le C\|P_{\theta,h}v\|_{L^2}$ for $v\in C_c^\infty(\mathcal V)^3$. Since $L$ is formally self-adjoint, $P_{\theta,h}^*=P_{-\bar\theta,h}$. Applying the same estimate with direction $-\bar\theta$ gives $\|v\|_{L^2}\le C\|P_{\theta,h}^*v\|_{L^2}$.
		
		For $F\in L^2(\mathcal V)^3$, the functional $P_{\theta,h}^*v\mapsto\langle F,v\rangle_{L^2(\mathcal V)}$ has norm at most $C\|F\|_{L^2(\mathcal V)}$. Extend the functional by continuity to the $L^2$ closure of $P_{\theta,h}^*C_c^\infty(\mathcal V)^3$, and let $r_F$ denote the Riesz representative. Then $\langle r_F,P_{\theta,h}^*v\rangle=\langle F,v\rangle$, so $P_{\theta,h}r_F=F$ in $\mathcal V$. The map $F\mapsto r_F$ is linear and $\|r_F\|_{L^2(\mathcal V)}\le C\|F\|_{L^2(\mathcal V)}$.
		
		Take $B(x_0,2h)\subset\mathcal V$ and set $v(y)=e^{\theta\cdot y}r_F(x_0+hy)$. On $B(0,2)$ the rescaled elasticity equation for $v$ has right-hand side $h^2e^{\theta\cdot y}F(x_0+hy)$. For $x_0$ in a compact subset of $\mathcal V$, the rescaled operators are uniformly elliptic with uniform coefficient bounds through every fixed order. Interior elliptic regularity gives
		\[
		\|v\|_{H^K(B(0,1))}\le C_K(\|v\|_{L^2(B(0,2))}+h^2\|e^{\theta\cdot y}F(x_0+hy)\|_{H^{K-2}(B(0,2))}).
		\]
		For every multi-index $\alpha$, $\partial_y^\alpha e^{\pm\theta\cdot y}$ is bounded on $B(0,2)$. Fix a cutoff in $C_c^\infty(\mathcal V)$ equal to one near $\overline{\mathcal U'}$. Cover the support of the cutoff by balls $B(x_0,h)$ so that the doubled balls lie in $\mathcal V$ and have bounded overlap. For $f_h(y)=f(x_0+hy)$ and $a=1,2$, the change of variables gives $h^{3/2}\|\partial_y^\alpha f_h\|_{L^2(B(0,a))}=\|(h\partial_x)^\alpha f\|_{L^2(B(x_0,ah))}$. Square the rescaled estimates and sum over the cover. Multiplication by the cutoff gives an extension for the restriction norm. The $L^2$ bound for $r_F$ now gives \eqref{eq:higherphysicalinverse}. Taking $K=2$ gives \eqref{eq:physicalrightinverse}.
	\end{proof}
	
	\subsection{Higher amplitudes and the construction of physical solutions}\label{subsec:correction}
	
	Fix a normalized null vector $\theta=e_1+\mathsf{i}e_2$, and let $n=e_1\times e_2$ and $\Pi_\theta=\operatorname{span}_{\R}\{e_1,e_2\}$. On $tn+\Pi_\theta$, the coordinates $x=tn+y_1e_1+y_2e_2$ and $\mathfrak z=\theta\cdot x=y_1+\mathsf{i}y_2$ give $D_\theta=\partial_{y_1}+\mathsf{i}\partial_{y_2}=2\partial_{\bar{\mathfrak z}}$. We reduce the transport equations on the parallel planes to the same Cauchy--Riemann equation.
	
	\begin{lemma}[Solvability of the transport equation]\label{lem:CRinverse}
		Let $\mathcal D$ be a bounded open disk in $\Pi_\theta$ and let $S\subset\R^d$ be open. Let $M$ be a smooth $\C^{m\times m}$-valued function on the product of $S$ and an open neighborhood of $\overline{\mathcal D}$. Set $M_s(y)=M(s,y)$ and $\mathcal H=L^2(\mathcal D;\C^m)$. For a $\C^m$-valued function $Z$, define $T_sZ=D_\theta Z-M_sZ$, where $D_\theta$ acts componentwise. The formal adjoint is $T_s^*v=-\overline{\theta}\cdot\nabla v-M_s^*v$, where $M_s^*$ denotes the conjugate transpose of $M_s$. For every compact $K\subset S$, there is a smooth invertible matrix $C_s(y)=C(s,y)$ near $K\times\overline{\mathcal D}$ satisfying $D_\theta C_s=M_sC_s$.
		\begin{enumerate}[\rm(i)]
			\item\label{item_1_lem_CRinverse} For every compact $K\subset S$, the zero extension of $v\in C_c^\infty(\mathcal D;\C^m)$ to $\Pi_\theta$ satisfies, uniformly for $s\in K$,
			\begin{equation}\label{eq:CRsupported}
				\|v\|_{H^1(\Pi_\theta)}\le C_K\|T_sv\|_{\mathcal H}, \quad \|v\|_{H^1(\Pi_\theta)}\le C_K\|T_s^*v\|_{\mathcal H} .
			\end{equation}
			\item\label{item_2_lem_CRinverse} For every compact $K\subset S$, the transport operators admit a family of right inverses $R_s\in\mathcal L(\mathcal H)$ depending smoothly in operator norm on $s$ in a neighborhood $U\subset S$ of $K$. In particular, $T_sR_sF=F$ in $\mathcal D'(\mathcal D;\C^m)$ for every $s\in U$ and $F\in \mathcal H$. If $s\mapsto F_s$ belongs to $C^\infty(U;\mathcal H)$ and $(s,y)\mapsto F_s(y)$ is smooth on $U\times\mathcal D$, then $(s,y)\mapsto(R_sF_s)(y)$ has a smooth representative on $U\times\mathcal D$.
			\item\label{item_3_lem_CRinverse} Suppose $s_0\in S$ and $Z_*\in C^\infty(\mathcal D;\C^m)$ satisfies $T_{s_0}Z_*=0$. On some neighborhood $U_1\subset S$ of $s_0$, there is a family $Z\in C^\infty(U_1\times\mathcal D;\C^m)$ satisfying $T_sZ(s,\cdot)=0$ for $s\in U_1$ and $Z(s_0,\cdot)=Z_*$.
		\end{enumerate}
	\end{lemma}
	
	\begin{proof}
		Fix a compact $K\subset S$. If $d=0$, adjoin a real parameter and take $K=\{0\}$. In the coordinates $(y_1,y_2,s)$ put $\vartheta=(1,\mathsf{i},0,\ldots,0)\in\C^{2+d}$. Multiply $M$ by a smooth compactly supported cutoff equal to one near $K\times\overline{\mathcal D}$ and extend by zero to obtain $\widetilde M$. On a ball containing the support of the cutoff, apply \cite{Esk01} in the form stated in \cite[Lemma~1.1 and (1.6)]{ER04} with $A_1=\mathsf{i}\widetilde M$ and $A_j=0$ for $j>1$. Since $\vartheta\cdot\nabla=D_\theta$, the resulting smooth invertible matrix satisfies $D_\theta C_s=M_sC_s$ near $K\times\overline{\mathcal D}$.
		
		For \ref{item_1_lem_CRinverse}, the product rule and the adjoint identity give
		\[
		T_sv=C_sD_\theta(C_s^{-1}v),\quad T_s^*v=-(C_s^{-1})^*\bar D(C_s^*v).
		\]
		For $u\in C_c^\infty(\mathcal D;\C^m)$, Plancherel's identity gives $\|\nabla u\|_{L^2}=\|D_\theta u\|_{L^2}=\|\bar Du\|_{L^2}$. Applying Poincar\'e's inequality to $C_s^{-1}v$ and $C_s^*v$ gives \eqref{eq:CRsupported} since $C_s^{\pm1}$ are uniformly bounded in $C^1$ for $s\in K$.
		
		For \ref{item_2_lem_CRinverse}, choose $U$ with $K\subset U\Subset S$ so that $C_s$ is defined near $\overline U\times\overline{\mathcal D}$. In integrals over planar domains, $d\mathfrak w$ and $d\mathfrak z$ denote Lebesgue measure on $\C\simeq\R^2$. Extending the input by zero outside $\mathcal D$, define the Cauchy transform and the right inverse by
		\begin{equation}\label{eq:CRparaminverse}
			\mathcal C f(\mathfrak z)=\frac{1}{2\pi}\int_\C\frac{f(\mathfrak w)}{\mathfrak z-\mathfrak w}\,d\mathfrak w,\quad R_sF=C_s\mathcal C(C_s^{-1}F).
		\end{equation}
		Since $D_\theta(1/(2\pi\mathfrak z))=\delta_0$, convolution gives $D_\theta\mathcal C f=\mathcal C D_\theta f=f$ for compactly supported distributions on the plane. In particular, $T_sR_sF=F$ on $\mathcal D$. The kernel is integrable on $\mathcal D-\mathcal D$, so Young's inequality gives boundedness on $\mathcal H$. Smooth dependence of $R_s$ in operator norm follows from \eqref{eq:CRparaminverse}.
		
		For joint smoothness near $y_0\in\mathcal D$, split $C_s^{-1}F_s$ using a cutoff in $C_c^\infty(\mathcal D)$ equal to one near $y_0$. For the part with the cutoff, differentiate the smooth compactly supported input in the convolution. For the remaining part, the support stays away from $y_0$, so we may differentiate the kernel in $y$ and the input in $s$ in $\mathcal H$.
		
		For \ref{item_3_lem_CRinverse}, take $K=\{s_0\}$. Since $D_\theta(C_{s_0}^{-1}Z_*)=0$, the required family is $Z(s,y)=C_s(y)C_{s_0}(y)^{-1}Z_*(y)$.
	\end{proof}
	
	The transport equation and the divergence constraint both impose conditions on $\theta\cdot a_j$. To check compatibility at each order, we compute the equation for the divergence error. Write $q=q(u,p):=\Div u-p$ and set $P_0q:=\mu\Delta q+\nabla\mu\cdot\nabla q$. By \eqref{eq:reducedu}--\eqref{eq:reducedp}, $R(u,p)=Lu-k\nabla q-q\nabla\lambda$ and $S_0(u,p)=\Div Lu-\ell\Delta q-2\nabla k\cdot\nabla q-(\Delta\lambda)q$. Taking the divergence of the first identity and subtracting the second gives
	\begin{equation}\label{eq:defect}
		\Div R(u,p)-S_0(u,p)=P_0q(u,p).
	\end{equation}
	
	\begin{lemma}[Higher amplitudes and the divergence constraint]\label{lem:CGOamplitudes}
		Fix a normalized null vector $\theta$ and let $(a_0,b_0)$ satisfy the assumptions of Proposition~\ref{prop:CGOrealization}. For every concentric ball $\mathcal V\Subset\mathcal U$ and every integer $M\ge1$, smooth pairs $(a_j,b_j)$, $1\le j\le M$, on a neighborhood of $\overline{\mathcal V}$ can be chosen independently of $h$ to satisfy
		\begin{equation}\label{eq:recursion}
			R^\theta(a_j,b_j)=-R(a_{j-1},b_{j-1}),\quad S^\theta(a_j,b_j)=-S_0(a_{j-1},b_{j-1}),\quad \theta\cdot a_j=b_{j-1}-\Div a_{j-1},
		\end{equation}
		where $R^\theta$ and $S^\theta$ are given by \eqref{eq:Rlead} and \eqref{eq:Slead}, respectively.
	\end{lemma}
	
	\begin{proof}
		Set $P^\theta v=2\mu Dv+(D\mu)v$. Taking the dot product of \eqref{eq:Rlead} with $\theta$ and using $\theta\cdot\theta=0$ gives $\theta\cdot R^\theta(a,b)=P^\theta(\theta\cdot a)$. Prescribing $R^\theta(a,b)=F$ and $\theta\cdot a=s_\theta$ requires $\theta\cdot F=P^\theta s_\theta$.
		
		To verify $\theta\cdot F=P^\theta s_\theta$ at each step of the recursion, apply \eqref{eq:defect} to $(E_h a,E_h b)$ and divide by $E_h$. Conjugation by $E_h$ replaces $\nabla$ by $\nabla+h^{-1}\theta$. Since $\theta\cdot\theta=0$, the definitions of $R^\theta$ and $S^\theta$ in \eqref{eq:Rlead} and \eqref{eq:Slead} give
		\begin{equation}\label{eq:conjugation-RSq}
			\begin{aligned}
				E_h^{-1}R(E_h a,E_h b)&= R(a,b)+h^{-1}R^\theta(a,b),\\
				E_h^{-1}S_0(E_h a,E_h b)&= S_0(a,b)+h^{-1}S^\theta(a,b),\\
				E_h^{-1}q(E_h a,E_h b)&= q(a,b)+h^{-1}\theta\cdot a.
			\end{aligned}
		\end{equation}
		By $E_h^{-1}P_0(E_h v)=P_0v+h^{-1}P^\theta v$, comparison of the coefficients of $h^{-1}$ in the conjugated form of \eqref{eq:defect} gives
		\begin{equation}\label{eq:amplitudecompatibility}
			\theta\cdot R(a,b)-P^\theta q(a,b)=S^\theta(a,b)-\Div R^\theta(a,b)+P_0(\theta\cdot a).
		\end{equation}
		
		First consider $R^\theta(a,b)=F$, $S^\theta(a,b)=G$, and $\theta\cdot a=s_\theta$ for smooth data satisfying $\theta\cdot F=P^\theta s_\theta$. Write $a=a_\parallel\theta+a_\perp n+\tfrac12s_\theta\bar\theta$, so $\theta\cdot a=s_\theta$. Since $\nabla\mu\cdot a=(D\mu)a_\parallel+\mu_n a_\perp+\tfrac12(\bar D\mu)s_\theta$, taking the dot products of $R^\theta(a,b)=F$ with $\bar\theta/2$ and $n$ gives
		\[
		2\mu Da_\parallel=\tfrac12\bar\theta\cdot F-2(D\mu)a_\parallel-\mu_n a_\perp-\tfrac12(\bar D\mu)s_\theta-kb,\quad
		2\mu Da_\perp=n\cdot F-(D\mu)a_\perp.
		\]
		The compatibility condition $\theta\cdot F=P^\theta s_\theta$ gives the remaining identity $\theta\cdot R^\theta(a,b)=\theta\cdot F$. Since $\bar\theta,n,\theta$ form a basis, the three scalar identities imply $R^\theta(a,b)=F$. Subtracting $\mu^{-1}\nabla\mu\cdot R^\theta(a,b)$ from $\tfrac12 S^\theta(a,b)$ cancels $2\nabla\mu\cdot Da$, so $S^\theta(a,b)=G$ becomes
		\[
		\ell Db=\frac{G}{2}-\frac{\nabla\mu\cdot F}{\mu}+\Big(\frac{2D\mu}{\mu}\nabla\mu-D\nabla\mu\Big)\cdot a+\Big(\frac{kD\mu}{\mu}-Dk\Big)b.
		\]
		Substituting the decomposition of $a$ and collecting the coefficients of $v=(a_\parallel,a_\perp,b)^T$ gives
		\begin{equation}\label{eq:rankthree}
			Dv=\mathsf M_\theta v+J,
		\end{equation}
		where
		\[
		\mathsf M_\theta=
		\begin{pmatrix}
			-D\mu/\mu&-\mu_n/(2\mu)&-k/(2\mu)\\
			0&-D\mu/(2\mu)&0\\
			(2(D\mu)^2/\mu-D^2\mu)/\ell&(2(D\mu)\mu_n/\mu-D(\mu_n))/\ell&(kD\mu/\mu-Dk)/\ell
		\end{pmatrix}
		\]
		and
		\[
		J=\begin{pmatrix}
			(\bar\theta\cdot F-(\bar D\mu)s_\theta)/(4\mu)\\
			(n\cdot F)/(2\mu)\\
			(G/2-\mu^{-1}\nabla\mu\cdot F+((D\mu)(\bar D\mu)/\mu-\tfrac12D\bar D\mu)s_\theta)/\ell
		\end{pmatrix}.
		\]
		
		Let $\mathcal B'\Subset\mathcal B$ be concentric balls with the data smooth on $\mathcal B$. Multiply $\mathsf M_\theta$ and $J$ by a cutoff in $C_c^\infty(\mathcal B)$ equal to one near $\overline{\mathcal B'}$ and extend by zero. Choose an open disk $\mathcal D\subset\Pi_\theta$ containing the projection of $\overline{\mathcal B'}$. For $t$ in the compact interval $\{n\cdot x:x\in\overline{\mathcal B'}\}$, put $J_t(y)=J(tn+y)$ on $\mathcal D$. Lemma~\ref{lem:CRinverse}\ref{item_2_lem_CRinverse} gives the smooth solution $v(tn+y)=(R_tJ_t)(y)$ of \eqref{eq:rankthree} near $\overline{\mathcal B'}$. Substituting $a_\parallel,a_\perp$ in the decomposition of $a$ gives the required pair $(a,b)$.
		
		Choose concentric balls $\mathcal V=\mathcal V_M\Subset\mathcal V_{M-1}\Subset\cdots\Subset\mathcal V_0\Subset\mathcal U$ and write $q_j=q(a_j,b_j)$. The leading state satisfies $R^\theta(a_0,b_0)=0$, $S^\theta(a_0,b_0)=0$, and $\theta\cdot a_0=0$, so \eqref{eq:amplitudecompatibility} gives $\theta\cdot R(a_0,b_0)=P^\theta q_0$. Suppose at step $j$ that $\theta\cdot R(a_{j-1},b_{j-1})=P^\theta q_{j-1}$. Then $F=-R(a_{j-1},b_{j-1})$, $G=-S_0(a_{j-1},b_{j-1})$, and $s_\theta=-q_{j-1}$ satisfy $\theta\cdot F=P^\theta s_\theta$. Applying the construction on $\mathcal V_j\Subset\mathcal V_{j-1}$ gives $(a_j,b_j)$ satisfying \eqref{eq:recursion} near $\overline{\mathcal V_j}$. Substituting \eqref{eq:recursion} into \eqref{eq:amplitudecompatibility} gives
		\[
		\theta\cdot R(a_j,b_j)-P^\theta q_j
		=\Div R(a_{j-1},b_{j-1})-S_0(a_{j-1},b_{j-1})-P_0q_{j-1}=0
		\]
		by \eqref{eq:defect}. Induction gives \eqref{eq:recursion} through $j=M$. The data and right inverses at each step are independent of $h$.
	\end{proof}
	
	\begin{proof}[Proof of Proposition~\ref{prop:CGOrealization}]
		Suppose first that $\theta$ is normalized. Choose a concentric ball $\mathcal V$ with $\mathcal U'\Subset\mathcal V\Subset\mathcal U$ and take the amplitudes of Lemma~\ref{lem:CGOamplitudes} on $\mathcal V$. Set $a^{[M]}=\sum_{j=0}^Mh^ja_j$, $b^{[M]}=\sum_{j=0}^Mh^jb_j$, and $q_M=\Div a_M-b_M$. By \eqref{eq:recursion}, the terms through order $h^{M-1}$ cancel in both identities
		\[
		E_h^{-1}\Div(E_ha^{[M]})-b^{[M]}=h^Mq_M,\quad E_h^{-1}R(E_ha^{[M]},E_hb^{[M]})=h^MR(a_M,b_M).
		\]
		Replacing $E_hb^{[M]}$ by $\Div(E_ha^{[M]})$ in \eqref{eq:reducedu} gives
		\[
		P_{\theta,h}a^{[M]}=E_h^{-1}L(E_ha^{[M]})=h^{M-1}k\theta q_M+h^M(R(a_M,b_M)+k\nabla q_M+q_M\nabla\lambda).
		\]
		The amplitudes are smooth near $\overline{\mathcal V}$ and independent of $h$, so $\|P_{\theta,h}a^{[M]}\|_{H_h^s(\mathcal V)}\le C_sh^{M-1}$ for each integer $s\ge0$. Apply the right inverse in Lemma~\ref{lem:conjugatedLameInverse} to $-P_{\theta,h}a^{[M]}$ to obtain $r_h$. Then $u_h=E_h(a^{[M]}+r_h)$ solves $Lu_h=0$ in $\mathcal V$, and \eqref{eq:higherphysicalinverse} gives \eqref{eq:CGOstatement}. The divergence satisfies
		\[
		E_h^{-1}\Div u_h-b_0=b^{[M]}-b_0+h^Mq_M+\Div r_h+h^{-1}\theta\cdot r_h,
		\]
		where $\Div r_h$ and $h^{-1}\theta\cdot r_h$ are $O(h^{M-2})$ in $L^2(\mathcal U')$ by \eqref{eq:CGOstatement}. Since $a^{[M]}-a_0$ and $b^{[M]}-b_0$ are $O(h)$, the weighted physical pair converges with error $O(h)$ for $M\ge3$.
		
		For arbitrary $\theta$, put $\kappa=|\operatorname{Re}\theta|$. The leading equations are homogeneous in $\theta$, and replacing $(\theta,h)$ by $(\theta/\kappa,h/\kappa)$ preserves $E_h$. The normalized construction gives the expansion in powers of $h/\kappa$. Absorb $\kappa^{-j}$ into the $j$th amplitude. Since $\kappa$ is fixed, the $H_h^K$ and $H_{h/\kappa}^K$ norms are uniformly equivalent.
	\end{proof}

	\section{From boundary measurements to the transport bundle}\label{sec:transportdata}
	
	The projective null conic consists of the lines $[\theta]=\C\theta$ with $\theta\in\C^3\setminus\{0\}$ and $\theta\cdot\theta=0$. We identify the conic with $\mathbb{CP}^1$ by \eqref{eq:conicframe}. For fixed $[\theta]$, we first recover the space of shell restrictions of leading states. The main point is to decide from the shell values alone whether two states agree at an interior point $x$. The resulting quotients form the transport bundle $\mathcal E$ over $\mathcal B\times\mathbb{CP}^1$.
	
	\subsection{Boundary determination and extension}\label{subsec:boundary}
	
	The full DtT map determines the boundary values of $(\lambda,\mu)$ and their normal derivatives of every order by \cite[Theorem~1.2]{TL23}, since \eqref{eq:positivity} gives $\mu>0$ and $\lambda+\mu>\mu/3$. The boundary jets suffice to choose the exterior moduli for the forward problems.
	
	\begin{lemma}[Exterior extension of the Lam\'e moduli]\label{lem:exteriormaterial}
		Let $U$ be an exterior collar of $\Gamma=\partial\Omega$, and fix constants $(\lambda_0,\mu_0)$ satisfying \eqref{eq:positivity}. Every pair $(\lambda,\mu)\in C^\infty(\overline\Omega;\R^2)$ satisfying \eqref{eq:positivity} extends smoothly to $\R^3$, with \eqref{eq:positivity} valid throughout $\R^3$ and $(\lambda,\mu)=(\lambda_0,\mu_0)$ on $\R^3\setminus(\overline\Omega\cup U)$. The exterior values can be chosen to depend only on the boundary jets of $(\lambda,\mu)$.
	\end{lemma}
	
	\begin{proof}
		Choose signed normal coordinates $x=y+t\nu(y)$, $|t|<t_0$, with $\nu$ the outward unit normal and the exterior half of the collar contained in $U$. For a positive function $f\in C^\infty(\overline\Omega)$ and a constant $f_0>0$, the boundary jets of $f$ determine $g_j(y):=\partial_t^j\log(f(y+t\nu(y))/f_0)|_{t=0^-}$ for every $j\ge0$. Fix $\chi\in C_c^\infty((-1,1))$ equal to one near zero. Let $\epsilon_j>0$ be the radii chosen below. On the exterior half of the collar set
		\[
		G(y,t)=\sum_{j=0}^\infty \chi(t/\epsilon_j)\frac{t^j}{j!}g_j(y).
		\]
		Take $\epsilon_0=t_0/2$ and fix a finite atlas on $\Gamma$. For $j\ge1$, choose the largest $\epsilon_j\in\{2^{-k}\epsilon_0:k=j,j+1,\ldots\}$ such that the $C^{\lfloor j/2\rfloor}$ norm of the $j$th summand on $\Gamma\times[0,t_0]$ is at most $2^{-j}$. A derivative of order at most $\lfloor j/2\rfloor$ with $b$ normal derivatives is $O(\epsilon_j^{j-b})$, so an admissible radius exists. The series converges in every $C^m$ norm, and $\partial_t^jG(\cdot,0)=g_j$ because $\chi=1$ near zero. Extend $G$ by zero outside the collar. The positive function $f_0e^G$ matches all boundary jets of $f$ and equals $f_0$ off $U$.
		
		Apply the scalar construction to $\mu$ and $3\lambda+2\mu$ with exterior constants $\mu_0$ and $3\lambda_0+2\mu_0$, respectively. Subtract twice the extension of $\mu$ from the extension of $3\lambda+2\mu$ and divide by three to obtain $\lambda$ in the exterior. Positivity of the scalar extensions gives \eqref{eq:positivity} throughout the exterior. The interior and exterior normal jets agree on $\Gamma$ as smooth functions of $y$. Tangential differentiation gives equality of all mixed jets, and the two pairs glue smoothly across $\Gamma$.
	\end{proof}
	
	\para{The map on a surrounding ball} Write $B_s=B(0,s)$ and choose $R$ so that $B_R$ contains $\overline\Omega$ and the collar in Lemma~\ref{lem:exteriormaterial}. Set $\mathcal B=B_{R_o}$ with $R_o>R$. In the known exterior region $\mathcal B\setminus\overline\Omega$, prescribe displacements $f_\Gamma$ on $\Gamma$ and $f$ on $\partial\mathcal B$. Let $t_\Gamma$ and $t_o$ denote the corresponding tractions with respect to the outward unit normals of the exterior region. Write the exterior DtT map in the block form
	\[
	\begin{pmatrix}
		t_\Gamma\\
		t_o
	\end{pmatrix}
	=
	\begin{pmatrix}
		A_{\mathrm{sh}} & B_{\mathrm{sh}}\\
		C_{\mathrm{sh}} & D_{\mathrm{sh}}
	\end{pmatrix}
	\begin{pmatrix}
		f_\Gamma\\
		f
	\end{pmatrix}.
	\]
	Let $f_\Gamma$ now denote the trace on $\Gamma$ of the solution in $\mathcal B$ with boundary value $f$. Since the two outward unit normals on $\Gamma$ are opposite, traction continuity gives $t_\Gamma=-\Lambda_{\lambda,\mu}f_\Gamma$. The first row yields $(\Lambda_{\lambda,\mu}+A_{\mathrm{sh}})f_\Gamma=-B_{\mathrm{sh}}f$.
	
	We first take real boundary data and extend the resulting operators by complex linearity. For $\varphi\in H^{1/2}(\Gamma)^3$, glue the interior solution with trace $\varphi$ to the exterior solution with traces $(\varphi,0)$ to obtain $w\in H_0^1(\mathcal B)^3$. Set $e(w):=(\nabla w+\nabla w^T)/2$. Green's identity gives
	\[
	\begin{aligned}
		\langle(\Lambda_{\lambda,\mu}+A_{\mathrm{sh}})\varphi,\varphi\rangle
		=\int_{\mathcal B}(2\mu|e(w)|^2+\lambda|\Div w|^2)\,dx\ge C^{-1}\|e(w)\|_{L^2(\mathcal B)}^2,
	\end{aligned}
	\]
	where the inequality follows from $2\mu|e(w)|^2+\lambda|\Div w|^2=2\mu|e(w)^{\mathrm{tf}}|^2+\tfrac13(3\lambda+2\mu)|\Div w|^2$ and \eqref{eq:positivity}. Since $w\in H_0^1(\mathcal B)^3$ and $w|_\Gamma=\varphi$, the trace theorem and Korn's inequality give $\|\varphi\|_{H^{1/2}(\Gamma)^3}\le C\|w\|_{H^1(\mathcal B)^3}\le C\|e(w)\|_{L^2(\mathcal B)}$. The bounded, coercive operator $\Lambda_{\lambda,\mu}+A_{\mathrm{sh}}:H^{1/2}(\Gamma)^3\to H^{-1/2}(\Gamma)^3$ is invertible by the Lax--Milgram theorem. Let $\Lambda_o$ denote the DtT map on $\partial\mathcal B$. Solving for $f_\Gamma$ and substituting into $\Lambda_o f=C_{\mathrm{sh}}f_\Gamma+D_{\mathrm{sh}}f$ gives
	\begin{equation}\label{eq:shellDN}
		f_\Gamma=-(\Lambda_{\lambda,\mu}+A_{\mathrm{sh}})^{-1}B_{\mathrm{sh}}f,\quad
		\Lambda_o=D_{\mathrm{sh}}-C_{\mathrm{sh}}(\Lambda_{\lambda,\mu}+A_{\mathrm{sh}})^{-1}B_{\mathrm{sh}}.
	\end{equation}

	\subsection{Leading states from exterior observations}\label{subsec:exterior}
	
	Choose $R<R_i<R_o$ and set $\mathcal A=\mathcal B\setminus\overline{B_{R_i}}$, where the material equals $(\lambda_0,\mu_0)$. Write $k_0=\lambda_0+\mu_0$, $c_0=k_0/(k_0+\mu_0)$, and $B=\mu_0c_0$ for the shell values of $k,c,\beta$, respectively. For each boundary displacement $f\in H^{1/2}(\partial\mathcal B)^3$, let $u_f$ be the solution of
	\[
	\begin{cases}
		Lu_f=0 & \text{ in } \mathcal B, \\
		u_f=f &\text{ on }\partial\mathcal B.
	\end{cases}
	\] 
	The boundary trace of the solution in Proposition~\ref{prop:CGOrealization} depends on the unknown moduli. We let $f$ vary freely. For a fixed nonzero null vector $\theta$ and $h>0$, define the observation operator by
	\begin{equation}\label{eq:observation}
		\mathcal O_h:H^{1/2}(\partial\mathcal B)^3\to  L^2(\mathcal A)^4,\quad f\mapsto  E_h^{-1}(u_f,\Div u_f)|_{\mathcal A},
	\end{equation}
	where $E_h=e^{\theta\cdot x/h}$. Let $\Delta_{\partial\mathcal B}$ be the nonpositive Laplace--Beltrami operator on $\partial\mathcal B$. Use the boundary inner product $\langle(I-\Delta_{\partial\mathcal B})^{1/4}f,(I-\Delta_{\partial\mathcal B})^{1/4}g\rangle_{L^2}$, with the powers of $I-\Delta_{\partial\mathcal B}$ acting componentwise, and the $L^2(\mathcal A)^4$ inner product to define $\mathcal O_h^*$. Given $f$, compute $f_\Gamma$ by \eqref{eq:shellDN}. Solving the Dirichlet problem for $L_{\lambda,\mu}$ in $\mathcal B\setminus\overline\Omega$ with boundary values $f_\Gamma$ on $\Gamma$ and $f$ on $\partial\mathcal B$ determines $u_f$ and $\Div u_f$ on $\mathcal A$. Since $E_h^{-1}\in L^\infty(\mathcal A)$ for each fixed $h>0$, the energy estimate for $u_f$ implies that $\mathcal O_h$ is bounded.
	
	For fixed $\theta$, we consider leading states $Z=(a_0,b_0)\in L^2(\mathcal B)^4$ satisfying $\theta\cdot a_0=0$ and \eqref{eq:Rlead}--\eqref{eq:Slead} in distributions. The \emph{shell space} $\mathcal S_\theta$ consists of the restrictions $F=Z|_{\mathcal A}$ of leading states. The state $Z$ is a \emph{leading extension} of $F$. By homogeneity of the transport equations and the constraint, $\mathcal S_{\kappa\theta}=\mathcal S_\theta$ for $\kappa\in\C\setminus\{0\}$. The family $\{\mathcal S_\theta\}_{[\theta]\in\mathbb{CP}^1}$ is called the \emph{shell data}.
	
	\begin{proposition}[Recovery of the shell space]\label{prop:transportprojection}
		Fix a null vector $\theta\in\C^3\setminus\{0\}$. For each $h>0$, let $Q_{h,\theta}$ be the orthogonal projection in $L^2(\mathcal A)^4$ onto $\overline{\operatorname{ran}\mathcal O_h}^{\,L^2(\mathcal A)^4}$, with $\mathcal O_h$ defined by \eqref{eq:observation}. The shell space $\mathcal S_\theta$ is closed. If $Q_\theta$ denotes the orthogonal projection onto $\mathcal S_\theta$, then $Q_{h,\theta}F\to Q_\theta F$ in $L^2(\mathcal A)^4$ as $h\to0$ for every $F\in L^2(\mathcal A)^4$.
		
		For each $h,\alpha>0$, the operator $\mathcal O_h^*\mathcal O_h+\alpha I$ is invertible on $H^{1/2}(\partial\mathcal B)^3$, and
		\begin{equation}\label{eq:projectorformula}
			Q_\theta F=\lim_{h\to0^+}\lim_{\alpha\to0^+}\mathcal O_h(\mathcal O_h^*\mathcal O_h+\alpha I)^{-1}\mathcal O_h^*F.
		\end{equation}
		Both limits are taken in $L^2(\mathcal A)^4$. For fixed $h>0$, the inner limit equals $Q_{h,\theta}F$.
	\end{proposition}
	
	\begin{proof}
		Dividing $\theta$ and $h$ by $|\operatorname{Re}\theta|$ preserves $E_h$ and the space of leading states. Assume $|\operatorname{Re}\theta|=1$. Let $U=(u_f,\Div u_f)$ and choose $\chi\in C_c^\infty(\mathcal B)$ equal to one near $\overline{B_{R_i}}$. Interior elliptic regularity gives $\chi U\in C_c^\infty(\mathcal B)^4$. Since $\cL U=0$, estimate \eqref{eq:Carleman} applied to $\chi U$ gives
		\[
		\norm{\chi E_h^{-1}U}_{H_h^1}\le Ch\norm{E_h^{-1}[\cL,\chi]U}_{H_h^{-1}}\le C\norm{E_h^{-1}U}_{L^2(\mathcal A)}.
		\]
		For the last inequality, write $V=E_h^{-1}U$. The product rule gives $hE_h^{-1}[\Delta,\chi]U=2\sum_{k=1}^3 h\partial_k((\partial_k\chi)V)+(2D\chi-h\Delta\chi)V$. Since $\operatorname{supp}\nabla\chi\Subset\mathcal A$ and $h\partial_k:L^2\to H_h^{-1}$ is uniformly bounded, the right-hand side is bounded in $H_h^{-1}$ by $C\|V\|_{L^2(\mathcal A)}$. The lower-order terms contribute only bounded matrix multiples of $V$ on $\mathcal A$. The identities $\chi=1$ on $B_{R_i}$ and $V|_{\mathcal A}=\mathcal O_h f$ give
		\begin{equation}\label{eq:uniformobservation}
			\norm{E_h^{-1}U}_{L^2(\mathcal B)}\le C\norm{\mathcal O_h f}_{L^2(\mathcal A)}
		\end{equation}
		uniformly in $f$ and all sufficiently small $h>0$.
		
		Proposition~\ref{prop:CGOrealization} requires smooth leading states on a neighborhood of $\overline{\mathcal B}$. We first prove density of their restrictions in $\mathcal S_\theta$. Let $Z=(a_0,b_0)\in L^2(\mathcal B)^4$ be a leading state. Put $n=\operatorname{Re}\theta\times\operatorname{Im}\theta$ and write $a_0=a_{0,\parallel}\theta+a_{0,\perp}n$. By \eqref{eq:rankthree}, the transport column $v=(a_{0,\parallel},a_{0,\perp},b_0)^T$ satisfies $Dv=\mathsf M_\theta v$. Lemma~\ref{lem:CRinverse} on a cylinder containing $\overline{\mathcal B}$ in its interior, with parameter $t=n\cdot y$, gives a smooth invertible matrix $C$ near $\overline{\mathcal B}$ satisfying $DC=\mathsf M_\theta C$. For $H=C^{-1}v$, the product rule gives $C\,DH=Dv-(DC)H=0$ in distributions on $\mathcal B$.
		
		We record the approximation for every integer $m\ge0$ for use in Lemma~\ref{lem:shellquotient}. Suppose $H\in H^m(\mathcal B)^3$ and $DH=0$. For $0<\varrho<1$, the column $H_\varrho(y)=H(\varrho y)$ satisfies $DH_\varrho=0$ on $B_{R_o/\varrho}$. Since $\partial^\alpha H_\varrho=\varrho^{|\alpha|}(\partial^\alpha H)(\varrho\,\cdot)$, continuity of dilations in $L^2(\R^3)$ applied to the zero extension of each $\partial^\alpha H$, $|\alpha|\le m$, gives $H_\varrho\to H$ in $H^m(\mathcal B)^3$ as $\varrho\uparrow1$. For each $\varrho$, mollify at a radius less than $R_o/\varrho-R_o$ with error less than $1-\varrho$ in $H^m(\mathcal B)^3$. The mollified column solves the homogeneous equation near $\overline{\mathcal B}$. Taking $m=0$, multiplying by $C$ and returning to the displacement and divergence components gives smooth leading states converging to $Z$ in $L^2(\mathcal B)^4$.
		
		Let $Z$ be one of the smooth approximants just constructed. Choose concentric balls $\mathcal B\Subset\mathcal U'\Subset\mathcal U$ with $\overline{\mathcal U}$ contained in the neighborhood where $Z$ satisfies the leading equations and the constraint. By Proposition~\ref{prop:CGOrealization} with $M=3$, there are solutions $u_h$ such that $E_h^{-1}(u_h,\Div u_h)\to Z$ in $L^2(\mathcal B)^4$ as $h\to0$. Restriction to $\mathcal A$ gives $\mathcal O_h(u_h|_{\partial\mathcal B})\to F:=Z|_{\mathcal A}$ in $L^2(\mathcal A)^4$. Passing to the limit in \eqref{eq:uniformobservation} yields
		\begin{equation}\label{eq:leadingshellestimate}
			\norm{Z}_{L^2(\mathcal B)^4}\le C\norm{F}_{L^2(\mathcal A)^4}.
		\end{equation}
		Orthogonal projection gives $\norm{F-Q_{h,\theta}F}_{L^2(\mathcal A)^4}\le\norm{F-\mathcal O_h(u_h|_{\partial\mathcal B})}_{L^2(\mathcal A)^4}\to0$ as $h\to0$. Estimate \eqref{eq:leadingshellestimate} and convergence of $Q_{h,\theta}F$ to $F$ extend by density to every $L^2$ leading state, since the constant in \eqref{eq:leadingshellestimate} is independent of the smooth approximant and $I-Q_{h,\theta}$ is a contraction. By \eqref{eq:leadingshellestimate} applied to differences, a Cauchy sequence of shell restrictions has extensions converging in $L^2(\mathcal B)^4$. The extension limit satisfies the leading equations and the constraint in distributions. Restriction to $\mathcal A$ gives the shell limit, so $\mathcal S_\theta$ is closed.
		
		It remains to prove that $Q_{h,\theta}G\to0$ in $L^2(\mathcal A)^4$ for every $G\in\mathcal S_\theta^\perp$. We first show that every weak limit of weighted shell observations as $h\to0$ belongs to $\mathcal S_\theta$.
		
		Let $(h_j)_{j\ge1}$ be an arbitrary sequence of positive numbers tending to zero. For each $j\ge1$, let $F_j\in\overline{\operatorname{ran}\mathcal O_{h_j}}^{\,L^2(\mathcal A)^4}$ and suppose that $F_j\rightharpoonup F$ in $L^2(\mathcal A)^4$. By the definition of the closure, choose $f_j\in H^{1/2}(\partial\mathcal B)^3$ such that $\norm{\mathcal O_{h_j}f_j-F_j}_{L^2(\mathcal A)^4}<1/j$. Let $u_{f_j}$ be the corresponding elastic solution in $\mathcal B$ and set $(v_j,p_j):=E_{h_j}^{-1}(u_{f_j},\Div u_{f_j})$. Since $(F_j)_{j\ge1}$ is bounded, \eqref{eq:uniformobservation} gives a uniform bound for $(v_j,p_j)$ in $L^2(\mathcal B)^4$. Passing to a subsequence, we have $(v_j,p_j)\rightharpoonup(a_0,b_0)$ in $L^2(\mathcal B)^4$. Since $(v_j,p_j)|_{\mathcal A}=\mathcal O_{h_j}f_j\rightharpoonup F$ in $L^2(\mathcal A)^4$, we obtain $(a_0,b_0)|_{\mathcal A}=F$.
		
		The operators $R$, $S_0$, and $q$ vanish on $(u_{f_j},\Div u_{f_j})=E_{h_j}(v_j,p_j)$. Applying \eqref{eq:conjugation-RSq} gives
		\[
		R^\theta(v_j,p_j)=-h_jR(v_j,p_j),\quad
		S^\theta(v_j,p_j)=-h_jS_0(v_j,p_j),\quad
		\theta\cdot v_j=h_j(p_j-\Div v_j).
		\]
		Since $h_j(v_j,p_j)\to0$ in $L^2(\mathcal B)^4$ and $R$, $S_0$, and $q$ are differential operators of order at most two with smooth coefficients, the right-hand sides converge to zero in $H^{-2}(\mathcal B)$ componentwise. Passing to the limit in distributions gives \eqref{eq:Rlead}--\eqref{eq:Slead} and $\theta\cdot a_0=0$. In particular, $(a_0,b_0)$ is a leading state and $F\in\mathcal S_\theta$.
		
		Now fix $G\in\mathcal S_\theta^\perp$ and take $F_j=Q_{h_j,\theta}G$. Since $\norm{F_j}_{L^2(\mathcal A)^4}\le\norm{G}_{L^2(\mathcal A)^4}$, every subsequence of $(F_j)_{j\ge1}$ admits a further subsequence converging weakly to some $W\in L^2(\mathcal A)^4$. By the preceding argument, $W\in\mathcal S_\theta$. Along this subsequence, orthogonality gives
		\[
		\norm{F_j}_{L^2(\mathcal A)^4}^2=\langle G,F_j\rangle_{L^2(\mathcal A)^4}\to\langle G,W\rangle_{L^2(\mathcal A)^4}=0.
		\]
		Since the sequence $(h_j)_{j\ge1}$ was arbitrary, $Q_{h,\theta}G\to0$ in $L^2(\mathcal A)^4$ as $h\to0$. Convergence on $\mathcal S_\theta$ and $\mathcal S_\theta^\perp$ gives $Q_{h,\theta}F\to Q_\theta F$ for every $F\in L^2(\mathcal A)^4$.
		
		We recover $Q_{h,\theta}F$ by \emph{Tikhonov regularization}. For a bounded operator $\mathcal O:\mathcal X\to\mathcal Y$ between Hilbert spaces, let $Q$ be the orthogonal projection onto $\overline{\operatorname{ran}\mathcal O}$ in $\mathcal Y$. For $F\in\mathcal Y$ and $\alpha>0$, the unique minimizer of $\norm{\mathcal O f-F}_{\mathcal Y}^2+\alpha\norm{f}_{\mathcal X}^2$ is $f_\alpha=(\mathcal O^*\mathcal O+\alpha I)^{-1}\mathcal O^*F$ by the normal equation and $\mathcal O^*\mathcal O+\alpha I\ge\alpha I$. Since $\mathcal O f-QF\perp(I-Q)F$, we have $\norm{\mathcal O f-F}_{\mathcal Y}^2=\norm{\mathcal O f-QF}_{\mathcal Y}^2+\norm{(I-Q)F}_{\mathcal Y}^2$. Applying this identity to $f_\alpha$ and $f$ in the minimizing inequality and dropping $\alpha\norm{f_\alpha}_{\mathcal X}^2$ on the left gives
		\[
		\norm{\mathcal O f_\alpha-QF}_{\mathcal Y}^2\le\norm{\mathcal O f-QF}_{\mathcal Y}^2+\alpha\norm{f}_{\mathcal X}^2,\quad f\in\mathcal X.
		\]
		Taking the upper limit as $\alpha\to0^+$ and then the infimum over $f$ gives $\mathcal O f_\alpha\to QF$ since $QF\in\overline{\operatorname{ran}\mathcal O}$. Applying $\mathcal O$ to the normal equation $\mathcal O^*(F-\mathcal O f_\alpha)=\alpha f_\alpha$ gives $(\mathcal O\mathcal O^*+\alpha I)(F-\mathcal O f_\alpha)=\alpha F$. The residual satisfies
		\[
		F-\mathcal O f_\alpha=\alpha(\mathcal O\mathcal O^*+\alpha I)^{-1}F\to (I-Q)F\quad\text{as }\alpha\to0^+,
		\]
		where $I-Q$ is the orthogonal projection onto $(\operatorname{ran}\mathcal O)^\perp=\ker\mathcal O^*$. Taking $\mathcal O=\mathcal O_h$ for fixed $h>0$ gives the inner limit $Q_{h,\theta}F$ in \eqref{eq:projectorformula}. Letting $h\to0^+$ completes the proof.
	\end{proof}
	
	Since $\mathcal S_{\kappa\theta}=\mathcal S_\theta$ for $\kappa\ne0$, we have $Q_{\kappa\theta}=Q_\theta$ and may take $|\operatorname{Re}\theta|=1$ in \eqref{eq:projectorformula}. When differentiating the transport equations with respect to $\bar\zeta$ in a local holomorphic coordinate $\zeta$ on the projective null conic, we use the representative $\theta/\theta_k$ on the chart $\theta_k\ne0$, since the ratios $\theta_j/\theta_k$ are holomorphic in $\zeta$.
	
	\subsection{Equality of two leading states at an interior point}\label{subsec:fibers}
	
	By Proposition~\ref{prop:transportprojection}, a shell field $F\in L^2(\mathcal A)^4$ admits a leading extension exactly when $Q_\theta F=F$. Estimate \eqref{eq:leadingshellestimate} applied to differences gives uniqueness. Denote the extension by $Z_F$ and fix $x\in\mathcal B$. To compare the values of two leading states at $x$, we need pointwise evaluation of their extensions. Since the transport equation contains no derivative in the direction normal to the planes spanned by $\operatorname{Re}\theta$ and $\operatorname{Im}\theta$, we first show that the Sobolev regularity of the shell restrictions extends to the interior. For integers $m\ge0$, set
	\begin{equation}\label{eq:Sobolevspaces}
		\mathcal S_\theta^m:=\mathcal S_\theta\cap H^m(\mathcal A)^4=\ker(I-Q_\theta\colon H^m(\mathcal A)^4\to L^2(\mathcal A)^4),\quad \mathcal S_\theta^\infty:=\bigcap_{m\ge0}\mathcal S_\theta^m.
	\end{equation}
	The kernel in \eqref{eq:Sobolevspaces} is closed in $H^m(\mathcal A)^4$. On $H^m(\mathcal A)^4$ and its subspace $\mathcal S_\theta^m$ use the inner product $\langle F,G\rangle_m=\sum_{k=0}^m\int_{\mathcal A}\overline{\nabla^kF}:\nabla^kG\,dy$, linear in $G$. Use the same convention on $\mathcal B$. Contraction over all tensor indices makes spatial and displacement rotations unitary. Convergence in $\mathcal S_\theta^\infty$ means convergence in every shell $H^m$ norm.
	
	\begin{lemma}[Regularity from the shell]\label{lem:transportSobolev}
		Let $m\ge0$ be an integer. For every nonzero null vector $\theta$ and every $F\in\mathcal S_\theta^m$, the unique leading extension $Z_F=(a_0,b_0)\in L^2(\mathcal B)^4$ belongs to $H^m(\mathcal B)^4$ and satisfies
		\begin{equation}\label{eq:transportSobolev}
			\norm{Z_F}_{H^m(\mathcal B)^4}\le C_m\norm{F}_{H^m(\mathcal A)^4},
		\end{equation}
		where the constant $C_m>0$ depends only on $m$, the extended Lam\'e moduli $(\lambda,\mu)$, the ball $\mathcal B$, and the shell $\mathcal A$. If $m>j+3/2$ for an integer $j\ge0$, the evaluation maps $F\mapsto(\partial^\alpha Z_F)(x)$, $|\alpha|\le j$, are bounded from $\mathcal S_\theta^m$ to $\C^4$ uniformly in $x\in\mathcal B$ and $\theta$. For fixed $\theta$, the evaluation maps depend continuously on $x$ in operator norm.
	\end{lemma}
	
	\begin{proof}
		By homogeneity of the leading equations and the constraint, take $\theta=e_1+\mathsf{i}e_2$ with $e_1,e_2$ orthonormal. Put $n=e_1\times e_2$. Since $\theta\cdot a_0=0$, write $a_0=a_{0,\parallel}\theta+a_{0,\perp}n$. By \eqref{eq:rankthree}, the vector $v=(a_{0,\parallel},a_{0,\perp},b_0)^T$ satisfies $T_\theta v=0$, where $T_\theta=D_\theta I_3-\mathsf M_\theta$.
		
		Let $w\in L^2(\R^3)^3$ be supported in a fixed compact set $K$. We show that $T_\theta w\in H^m(\R^3)^3$ implies $w\in H^m(\R^3)^3$ with
		\begin{equation}\label{eq:fullsupportedtransport}
			\|w\|_{H^m(\R^3)^3}\le C_{m,K}\|T_\theta w\|_{H^m(\R^3)^3}.
		\end{equation}
		Use coordinates $y=O(z_1,z_2,t)^T$ with $O=(e_1,e_2,n)\in SO(3)$, so $D_\theta=\partial_{z_1}+\mathsf{i}\partial_{z_2}$. Choose a bounded cylinder $\mathcal D\times I$ containing all $O^TK$ in its interior. The rotated coefficients are smooth in $(z_1,z_2,t,O)$. Cover $SO(3)$ by finitely many compact subsets of coordinate charts. On each subset apply Lemma~\ref{lem:CRinverse} with $t\in\overline I$ and the rotation coordinates as parameters. The resulting matrices satisfy $D_\theta C_O=\mathsf M_\theta C_O$ in rotated coordinates, with uniform $C^m$ bounds for $C_O^{\pm1}$.
		
		Extend $C_O^{-1}w$ by zero outside the cylinder. Since $D_\theta(C_O^{-1}w)=C_O^{-1}T_\theta w$, the identity $\mathcal C D_\theta=I$ for compactly supported distributions gives $C_O^{-1}w=\mathcal C(C_O^{-1}T_\theta w)$ with $\mathcal C$ as in \eqref{eq:CRparaminverse}. For $|\alpha|\le m$, we obtain
		\[
		\partial^\alpha(C_O^{-1}w)=\mathcal C\big(\partial^\alpha(C_O^{-1}T_\theta w)\big).
		\]
		Here convolution in $(z_1,z_2)$ commutes with distributional derivatives, including $\partial_t$. Since $1/\mathfrak z\in L^1(\mathcal D-\mathcal D)$, Young's inequality on each disk followed by integration in $t$ bounds the $L^2$ norm of the left-hand side by $C_{m,K}\|T_\theta w\|_{H^m(\R^3)^3}$. Multiplication by $C_O$ gives \eqref{eq:fullsupportedtransport}.
		
		Choose $\chi\in C_c^\infty(\mathcal B)$ equal to one near $\overline{B_{R_i}}$, so $\operatorname{supp}\nabla\chi\Subset\mathcal A$. The zero extension of $\chi v$ satisfies $T_\theta(\chi v)=(D_\theta\chi)v\in H^m(\R^3)^3$ since $v|_{\mathcal A}\in H^m(\mathcal A)^3$. By \eqref{eq:fullsupportedtransport}, $\norm{\chi v}_{H^m(\R^3)^3}\le C_m\norm{v}_{H^m(\mathcal A)^3}$. Since $1-\chi$ vanishes near $\overline{B_{R_i}}$, multiplication by $1-\chi$ also gives $\norm{(1-\chi)v}_{H^m(\mathcal B)^3}\le C_m\norm{v}_{H^m(\mathcal A)^3}$. Taking $\mathsf M_\theta=0$ gives the identical bounds for $D_\theta v=0$. For either equation, addition yields
		\begin{equation}\label{eq:threecomponentshell}
			\|v\|_{H^m(\mathcal B)^3}\le C_m\|v|_{\mathcal A}\|_{H^m(\mathcal A)^3}.
		\end{equation}
		The change of coordinates from $v$ to $Z_F$ is constant in space and satisfies $|v|\le |Z_F|\le\sqrt{2}|v|$. Estimate \eqref{eq:threecomponentshell} gives \eqref{eq:transportSobolev}. For $m>j+3/2$, Sobolev embedding into $C^{j,\beta}(\overline{\mathcal B})^4$ for $0<\beta<\min\{1,m-j-3/2\}$ gives the evaluation bounds and operator norm continuity in $x$.
	\end{proof}
	
	For $F\in\mathcal S_\theta^\infty$, Lemma~\ref{lem:transportSobolev} gives $Z_F\in C^\infty(\overline{\mathcal B})^4$. Define $\operatorname{ev}_xF=Z_F(x)$. To characterize the kernel of $\operatorname{ev}_x$ from the shell data, we consider linear functions vanishing at $x$ whose multiplication preserves the transport equations.
	
	For $\xi\in\theta^\perp$, put $p_{\xi,x}(y)=\xi\cdot(y-x)$. Normalize $\theta$ as in the proof of Lemma~\ref{lem:transportSobolev}. Since $D_\theta p_{\xi,x}=\theta\cdot\xi=0$, the transport column $v$ of $Z_F$ satisfies
	\[
	D_\theta(p_{\xi,x}v)=p_{\xi,x}D_\theta v=\mathsf M_\theta(p_{\xi,x}v).
	\]
	The product $p_{\xi,x}Z_F$ is a leading state vanishing at $x$ with shell restriction $p_{\xi,x}F$. Define
	\begin{equation}\label{eq:datafiber}
		\mathcal I_{x,\theta}^\infty:=\operatorname{span}\{p_{\xi,x}F:\xi\in\theta^\perp,\ F\in\mathcal S_\theta^\infty\},\quad \mathcal E_x(\theta):=\mathcal S_\theta^\infty/\mathcal I_{x,\theta}^\infty.
	\end{equation}
	The spaces $\mathcal I_{x,\theta}^\infty$ and $\mathcal E_x(\theta)$ depend only on $[\theta]$, since $\mathcal S_{\kappa\theta}^\infty=\mathcal S_\theta^\infty$ and $(\kappa\theta)^\perp=\theta^\perp$ for $\kappa\ne0$. Write $[F]_x:=F+\mathcal I_{x,\theta}^\infty$ for the class of $F$ in $\mathcal E_x(\theta)$.
	
	\begin{lemma}[Equality at a point]\label{lem:fiber}
		For $F,G\in\mathcal S_\theta^\infty$, $Z_F(x)=Z_G(x)$ if and only if $F-G\in\mathcal I_{x,\theta}^\infty$. Evaluation induces an isomorphism from $\mathcal E_x(\theta)$ onto $\theta^\perp\times\C$.
	\end{lemma}
	
	\begin{proof}
		For each generator $G=p_{\xi,x}F$ in \eqref{eq:datafiber}, uniqueness of the leading extension gives $Z_G=p_{\xi,x}Z_F$, so $\operatorname{ev}_xG=Z_G(x)=p_{\xi,x}(x)Z_F(x)=0$. By linearity, $\mathcal I_{x,\theta}^\infty\subset\ker\operatorname{ev}_x$. For the reverse inclusion, suppose $Z_F(x)=0$. Normalize $\theta=e_1+\mathsf{i}e_2$ with $e_1,e_2$ real and orthonormal, and put $n=e_1\times e_2$. Since $\theta^\perp=\C\theta\oplus\C n$, it suffices to consider the two multipliers $p_{\theta,x}$ and $p_{n,x}$. In the coordinates $\mathfrak z=\theta\cdot y$ and $t=n\cdot y$, they are $\mathfrak z-\mathfrak z_0$ and $t-t_0$, where $\mathfrak z_0=\theta\cdot x$ and $t_0=n\cdot x$. The first multiplier combines the two coordinates in the plane spanned by $e_1,e_2$ into a single complex variable, while the second gives the normal component of $y-x$.
		
		Write the transport column of $Z_F$ as $v=CH$ using the smooth invertible matrix $C$ from the proof of Proposition~\ref{prop:transportprojection}. Since $D_\theta C=\mathsf M_\theta C$ and $D_\theta v=\mathsf M_\theta v$, we have $D_\theta H=2\partial_{\bar{\mathfrak z}}H=0$ and $H(x)=0$. In particular, $H$ is holomorphic in $\mathfrak z$ for each fixed $t$. Along the segment $y_s=x+s(y-x)$ in $\mathcal B$, the term involving $\bar{\mathfrak z}-\bar{\mathfrak z}_0$ in the chain rule vanishes since $\partial_{\bar{\mathfrak z}}H=0$. Applying the fundamental theorem of calculus to $s\mapsto H(y_s)$ and using $H(x)=0$ gives
		\[
		H(y)=(\mathfrak z-\mathfrak z_0)\int_0^1(\partial_{\mathfrak z}H)(y_s)\,ds+(t-t_0)\int_0^1(\partial_tH)(y_s)\,ds,
		\]
		where both integrals are smooth up to the boundary and holomorphic in $\mathfrak z$ for each fixed $t$. Multiplying by $C$ gives the transport columns of two smooth leading states $Z_1,Z_2$ satisfying $Z_F=p_{\theta,x}Z_1+p_{n,x}Z_2$. Restriction to $\mathcal A$ gives $F\in\mathcal I_{x,\theta}^\infty$, proving $\ker\operatorname{ev}_x=\mathcal I_{x,\theta}^\infty$.
		
		Finally, for any $(\alpha\theta+\beta n,b)\in\theta^\perp\times\C$, the transport column $C(y)C(x)^{-1}(\alpha,\beta,b)^T$ gives a smooth leading state with the prescribed value at $x$. This proves surjectivity and the asserted isomorphism.
	\end{proof}
	
	For $m\ge2$, Lemmas~\ref{lem:transportSobolev} and~\ref{lem:fiber} give a continuous surjective map
	\[
	\operatorname{ev}_x:\mathcal S_\theta^m\to\theta^\perp\times\C,\quad F\mapsto Z_F(x).
	\]
	For each $F\in\mathcal S_\theta^m$, the shell fields $G\in\mathcal S_\theta^m$ satisfying $Z_G(x)=Z_F(x)$ form the affine space $F+\ker\operatorname{ev}_x$. The unique element of smallest $H^m(\mathcal A)^4$ norm in this space is the orthogonal projection of $F$ onto $(\ker\operatorname{ev}_x)^\perp$ in $\mathcal S_\theta^m$. To construct local frames from the shell data, we recover this orthogonal representative without knowing the interior value $Z_F(x)$.
	
	We first construct the orthogonal projection $P_\theta^{(m)}$ in $H^m(\mathcal A)^4$ onto $\mathcal S_\theta^m$. The known projection $Q_\theta$ is orthogonal with respect to the $L^2$ inner product. By \eqref{eq:Sobolevspaces}, the bounded operator $N_{m,\theta}:=I-Q_\theta:H^m(\mathcal A)^4\to L^2(\mathcal A)^4$ has kernel $\mathcal S_\theta^m$. The adjoint $N_{m,\theta}^*$ is taken with respect to the $H^m$ and $L^2$ inner products on the shell.
	
	We again use Tikhonov regularization, now with the penalty centered at $F$. For $F\in H^m(\mathcal A)^4$ and $\delta>0$, consider the unique minimizer $G_\delta$ of $\norm{N_{m,\theta}G}_{L^2(\mathcal A)^4}^2+\delta\norm{G-F}_{H^m(\mathcal A)^4}^2$ over $G\in H^m(\mathcal A)^4$. The normal equation is $(N_{m,\theta}^*N_{m,\theta}+\delta I)G_\delta=\delta F$. We claim that
	\begin{equation}\label{eq:Sobolevprojection}
		G_\delta=\delta(N_{m,\theta}^*N_{m,\theta}+\delta I)^{-1}F \to P_\theta^{(m)}F\quad\text{in }H^m(\mathcal A)^4\quad\text{as }\delta\to0^+.
	\end{equation}
	Apply the residual formula in the proof of Proposition~\ref{prop:transportprojection} with $\mathcal O=N_{m,\theta}^*$ and $\alpha=\delta$. The residual is $G_\delta$ and converges to the orthogonal projection of $F$ onto $(\operatorname{ran}N_{m,\theta}^*)^\perp=\ker N_{m,\theta}=\mathcal S_\theta^m$, proving \eqref{eq:Sobolevprojection}.
	
	We next recover $\ker\operatorname{ev}_x$ by extending the characterization in Lemma~\ref{lem:fiber} to $\mathcal S_\theta^m$. Fix a basis $\xi_1,\xi_2$ of $\theta^\perp$. For $x\in\mathcal B$, define
	\begin{equation}\label{eq:def-of-T}
		T:(\mathcal S_\theta^m)^2\to\mathcal S_\theta^m, \quad T(F_1,F_2)=p_{\xi_1,x}F_1+p_{\xi_2,x}F_2.
	\end{equation}
	Since $D_\theta p_{\xi_j,x}=0$, the product rule in distributions shows that multiplication by $p_{\xi_j,x}$ preserves leading states. Each multiplier is bounded on $H^m(\mathcal A)^4$, so $T$ is bounded. In $\mathcal S_\theta^m$, let $J_{x,\theta}^{(m)}=\overline{\operatorname{ran}T}^{\,\mathcal S_\theta^m}$ and let $\Pi_{x,\theta}^{(m)}$ denote the orthogonal projection onto $(J_{x,\theta}^{(m)})^\perp$.
	
	For $F\in\mathcal S_\theta^m$, denote by $[F]_x$ the unique class in $\mathcal E_x(\theta)$ with value $Z_F(x)$ under the evaluation isomorphism of Lemma~\ref{lem:fiber}. For an arbitrary representative $\theta$, put $\kappa=|\operatorname{Re}\theta|$, $\widehat\theta=\theta/\kappa$ and $n=\operatorname{Re}\widehat\theta\times\operatorname{Im}\widehat\theta$. Write $Z_F(x)=(a_0,b_0)$ with $a_0=a_{0,\parallel}\theta+a_{0,\perp}n$. Define $A_x:\mathcal S_\theta^m\to\C^3$ by $A_xF=(a_{0,\parallel},a_{0,\perp},b_0)^T$, where $a_{0,\parallel}=(\bar\theta\cdot a_0)/(\theta\cdot\bar\theta)$.
	
	\begin{lemma}[Orthogonal representatives of shell classes]\label{lem:shellquotient}
		Let $m\ge2$ be an integer. For every $x\in\mathcal B$, $J_{x,\theta}^{(m)}=\ker\operatorname{ev}_x$, and the map $[F]_x\mapsto\Pi_{x,\theta}^{(m)}F$ is a linear isomorphism from $\mathcal E_x(\theta)$ onto $(J_{x,\theta}^{(m)})^\perp$. If $j\ge0$ is an integer and $m>j+3/2$, then $A_x$ and $\Pi_{x,\theta}^{(m)}$ depend $C^j$ on $x$ in operator norm.
	\end{lemma}
	
	\begin{proof}
		As in the proof of Lemma~\ref{lem:fiber}, the unique leading extension of $T(F_1,F_2)$ in \eqref{eq:def-of-T} is $p_{\xi_1,x}Z_{F_1}+p_{\xi_2,x}Z_{F_2}$ and vanishes at $x$. Since $\operatorname{ev}_x$ is continuous, its kernel is closed and contains $J_{x,\theta}^{(m)}$. For the reverse inclusion, let $F\in\ker\operatorname{ev}_x$. Using the smooth invertible matrix $C$ from the proof of Proposition~\ref{prop:transportprojection}, write the transport column of $Z_F$ relative to $\widehat\theta$ as $CH$ with $D_\theta H=0$. By \eqref{eq:transportSobolev}, $H\in H^m(\mathcal B)^3$.
		
		Dilation and mollification give smooth columns $H_\nu$ with $D_\theta H_\nu=0$ near $\overline{\mathcal B}$ and $H_\nu\to H$ in $H^m(\mathcal B)^3$ as $\nu\to\infty$. Since $m\ge2$, Sobolev embedding gives $H_\nu(x)\to H(x)=0$. As $H_\nu(x)$ is constant in $y$, the columns $C(y)(H_\nu(y)-H_\nu(x))$ represent smooth leading states vanishing at $x$. Their shell restrictions converge to $F$ in $H^m(\mathcal A)^4$ and belong to $\mathcal I_{x,\theta}^\infty\subset\operatorname{ran}T$ by Lemma~\ref{lem:fiber} and the choice of $\xi_1,\xi_2$, which proves $F\in J_{x,\theta}^{(m)}$. Since evaluation is onto,
		\begin{equation}\label{eq:idealkernel}
			J_{x,\theta}^{(m)}=\ker\operatorname{ev}_x,\quad \dim (J_{x,\theta}^{(m)})^\perp=3.
		\end{equation}
		
		By \eqref{eq:idealkernel}, each class $[F]_x$ has a unique representative in $(J_{x,\theta}^{(m)})^\perp$, namely $\Pi_{x,\theta}^{(m)}F$. Since $\ker(TT^*)=\ker T^*=(J_{x,\theta}^{(m)})^\perp$, the argument for \eqref{eq:Sobolevprojection} with $T^*$ in place of $N_{m,\theta}$ gives, for every $F\in\mathcal S_\theta^m$,
		\begin{equation}\label{eq:fiberprojection}
			\lim_{\epsilon\to0^+}\epsilon(TT^*+\epsilon I)^{-1}F=\Pi_{x,\theta}^{(m)}F\quad\text{in }H^m(\mathcal A)^4.
		\end{equation}
		Formula \eqref{eq:fiberprojection} determines the projection from the shell data alone. To establish regularity in $x$ without differentiating the limit, we derive a second formula in terms of the interior evaluation map $A_x$.
		
		For fixed $\theta$, write $v_F(y)=A_yF$. If $m>j+3/2$, estimate \eqref{eq:transportSobolev} and Sobolev embedding give $\|v_F\|_{C^{j,\beta}(\overline{\mathcal B})^3}\le C\|F\|_{H^m(\mathcal A)^4}$ for some $\beta>0$. For $|\alpha|<j$, Taylor's formula gives
		\[
		|\partial^\alpha v_F(x+h)-\partial^\alpha v_F(x)-(h\cdot\nabla)\partial^\alpha v_F(x)|\le C|h|^{1+\beta}\|F\|_{H^m(\mathcal A)^4}.
		\]
		Taking the supremum over the unit ball of $\mathcal S_\theta^m$ gives $(\partial_x^\alpha A_x)F=\partial^\alpha v_F(x)$ for $|\alpha|\le j$ by induction. The H\"older bound on the derivatives of order $j$ gives continuity in operator norm.
		
		Since $A_x$ is onto, $A_xA_x^*$ is a positive definite $3\times3$ matrix. By \eqref{eq:idealkernel}, $J_{x,\theta}^{(m)}=\ker A_x$. For $F\in\mathcal S_\theta^m$, put $G=\Pi_{x,\theta}^{(m)}F$. The orthogonal decomposition $F=G+(F-G)$ gives
		\[
		G\in(\ker A_x)^\perp=\operatorname{ran}A_x^*,\quad F-G\in\ker A_x,
		\]
		where $\operatorname{ran}A_x^*$ is closed since $A_x^*$ has finite rank. In particular, $A_xG=A_xF$, so $Z_G(x)=Z_F(x)$. Writing $G=A_x^*w$ and solving $A_xA_x^*w=A_xF$ gives
		\begin{equation}\label{eq:projectionclass}
			\Pi_{x,\theta}^{(m)}=A_x^*(A_xA_x^*)^{-1}A_x,\quad [\Pi_{x,\theta}^{(m)}F]_x=[F]_x.
		\end{equation}
		Smoothness of matrix inversion gives the same $C^j$ dependence on $x$ for the projection.
	\end{proof}
	
	\begin{remark}[Necessity of taking the closure]
		For every integer $m\ge2$, the range of $T$ in \eqref{eq:def-of-T} is not closed. Normalize $\theta=e_1+\mathsf{i}e_2$, put $n=e_1\times e_2$ and use the centered coordinates $\mathfrak z=\theta\cdot(y-x)$ and $t=n\cdot(y-x)$. Since the range of $T$ is independent of the choice of basis of $\theta^\perp$, we may take $\xi_1=\theta$ and $\xi_2=n$.
		
		Let $C$ be the smooth invertible matrix used in the proof of Lemma~\ref{lem:shellquotient}. Fix $e\in\C^3\setminus\{0\}$ and set $H(\mathfrak z,t)=t_+^m e$, where $t_+=\max\{t,0\}$. Since $H\in H^m(\mathcal B)^3$, $D_\theta H=0$ and $H(0,0)=0$, the leading state with transport column $CH$ has shell restriction $F\in\ker\operatorname{ev}_x$.
		
		Suppose $F\in\operatorname{ran}T$. By uniqueness of leading extensions and Lemma~\ref{lem:transportSobolev}, multiplication by $C^{-1}$ gives $t_+^m e=\mathfrak z H_1(\mathfrak z,t)+tH_2(\mathfrak z,t)$ for some $H_1,H_2\in H^m(\mathcal B)^3$ holomorphic in $\mathfrak z$. Choose a disk $\mathcal D$ centered at $0$ and an open interval $I$ containing $0$ such that $\mathcal D\times I\Subset\mathcal B$ in the centered coordinates. Since $m\ge2$, Sobolev embedding gives continuity of $H_1,H_2$. Setting $\mathfrak z=0$ and dividing by $t$ gives $H_2(0,t)=t_+^{m-1}e$ for $t\in I\setminus\{0\}$.
		
		The usual trace theorem on the line $\mathfrak z=0$ only gives $H_2(0,\cdot)\in H^{m-1}(I)^3$. For a.e. $t\in I$, the mean value property for the holomorphic function $H_2(\cdot,t)$ gives $H_2(0,t)=\frac{1}{|\mathcal D|}\int_{\mathcal D}H_2(\mathfrak z,t)\,d\mathfrak z$. Weak differentiation in $t$ commutes with averaging over the fixed disk $\mathcal D$. For $0\le k\le m$, the Cauchy--Schwarz inequality gives
		\[
		\|\partial_t^k[H_2(0,\cdot)]\|_{L^2(I)^3}\le |\mathcal D|^{-1/2}\|\partial_t^kH_2\|_{L^2(\mathcal D\times I)^3}.
		\]
		In particular, $t_+^{m-1}e\in H^m(I)^3$, contradicting $\partial_t^m t_+^{m-1}=(m-1)!\delta_0$. We obtain $\operatorname{ran}T\subsetneq\ker\operatorname{ev}_x=\overline{\operatorname{ran}T}^{\,\mathcal S_\theta^m}$ by Lemma~\ref{lem:shellquotient}.
	\end{remark}

	The quotient by the closure of the multiplier range has dimension three for $m\ge2$ by \eqref{eq:idealkernel} and is trivial for $m=0$. Indeed, let $p=p_{n,x}$ with $n$ a real unit normal to the null plane. For $F\in\mathcal S_\theta$ and $\epsilon>0$, the field $G_\epsilon:=pF/(p^2+\epsilon^2)$ belongs to $\mathcal S_\theta$ since the multiplier is bounded and annihilated by $D_\theta$. As $p\ne0$ almost everywhere, dominated convergence gives $pG_\epsilon=p^2F/(p^2+\epsilon^2)\to F$ in $L^2(\mathcal A)^4$.
	
	\subsection{Transport in space and holomorphic dependence on direction}\label{subsec:frames}
	
	By Lemma~\ref{lem:fiber}, the map $[F]_x\mapsto Z_F(x)$ identifies the quotient $\mathcal E_x(\theta)$ in \eqref{eq:datafiber} with $\theta^\perp\times\C$. Set $\mathcal E_x=\bigsqcup_{[\theta]\in\mathbb{CP}^1}\mathcal E_x(\theta)$ and $\mathcal E=\bigsqcup_{x\in\mathcal B}\mathcal E_x$, with projection $(x,[\theta],v)\mapsto(x,[\theta])$, where $v=[F]_x\in\mathcal E_x(\theta)$. The subscript $x$ on $\mathcal E$, a subbundle, or a quotient bundle denotes restriction to $\{x\}\times\mathbb{CP}^1$. A section of $\mathcal E_x$ assigns a vector in $\mathcal E_x(\theta)$ to each $[\theta]$. For fixed $\theta$, a spatial section assigns a vector in $\mathcal E_x(\theta)$ to each $x$.
	
	The matrix in \eqref{eq:rankthree} was computed for normalized directions. Replacing $\theta$ by $\widehat\theta=\theta/\kappa$ multiplies only the first entry of $A_xF$ by $\kappa$. With $S_\kappa=\operatorname{diag}(\kappa,1,1)$, the identity $D_\theta=\kappa D_{\widehat\theta}$ gives $\mathsf M_\theta=\kappa S_\kappa^{-1}\mathsf M_{\widehat\theta}S_\kappa$, in agreement with \eqref{eq:rankthree} for $D=D_\theta$ and the unit normal $n$.
	
	Fix $\theta$ and $x_0\in\mathcal B$. Choose $F_1,F_2,F_3\in\mathcal S_\theta^\infty$ so that $Z_{F_1}(x_0),Z_{F_2}(x_0),Z_{F_3}(x_0)$ form a basis of $\theta^\perp\times\C$. By Lemma~\ref{lem:shellquotient}, the basis condition is equivalent to linear independence of $\Pi_{x_0,\theta}^{(m)}F_1,\Pi_{x_0,\theta}^{(m)}F_2,\Pi_{x_0,\theta}^{(m)}F_3$ for any fixed $m\ge2$. With $F_1,F_2,F_3$ fixed, continuity of $Z_{F_j}$ gives a frame $([F_j]_x)_{j=1}^3$ near $x_0$. For a section $v(x)=\sum_{j=1}^3c_j(x)[F_j]_x$ with $C^1$ coefficients, define
	\begin{equation}\label{eq:dataconnection}
		(\nabla_\theta v)(x):=\sum_{j=1}^3(D_xc_j)(x)[F_j]_x,\quad D_x=\theta\cdot\nabla_x.
	\end{equation}
	For $t\in\C\setminus\{0\}$, the fibers for $\theta$ and $t\theta$ coincide, and \eqref{eq:dataconnection} gives $\nabla_{t\theta}=t\nabla_\theta$.
	
	Let the $j$th column of $Z(x)$ be the transport coordinates of $Z_{F_j}(x)$ in \eqref{eq:rankthree}. For $c=(c_1,c_2,c_3)^T$, the transport coordinates of $v$ and $\nabla_\theta v$ are $Zc$ and $ZD_xc$, respectively. Since $D_xZ=\mathsf M_\theta Z$, the identity $(D_xI_3-\mathsf M_\theta)(Zc)=ZD_xc$ identifies $\nabla_\theta$ with $D_xI_3-\mathsf M_\theta$. On the overlap with a second transport frame $ZP$, the equation $D_x(ZP)=\mathsf M_\theta ZP$ gives $ZD_xP=D_x(ZP)-(D_xZ)P=0$. Invertibility of $Z$ gives $D_xP=0$.
	
	To differentiate leading extensions with respect to $[\theta]$, we rotate the transport planes to a fixed plane and reduce all the transport systems to the same Cauchy--Riemann equation. In the fixed coordinates $z\in\R^3$, set $D_0=\partial_{z_1}+\mathsf{i}\partial_{z_2}$.
	
	\begin{lemma}[Smooth dependence of a transport frame]\label{lem:directionframes}
		Let $s\in\R^2$ be local coordinates on the projective null conic near $[\theta_0]$, let $s_0$ denote the coordinates of $[\theta_0]$, and choose a smooth representative $\theta(s)$. For some neighborhood $U$ of $s_0$ and some ball $V$ with $\mathcal B\Subset V$, the homogeneous transport system \eqref{eq:rankthree} admits a smooth invertible $3\times3$ complex matrix solution $C(s,y)$ on $U\times V$ satisfying $D_{\theta(s)}C(s,\cdot)=\mathsf M_{\theta(s)}C(s,\cdot)$ on $V$ for every $s\in U$.
	\end{lemma}
	
	\begin{proof}
		Put $\kappa(s)=|\operatorname{Re}\theta(s)|$. The null condition makes $\operatorname{Re}\theta(s)/\kappa(s)$ and $\operatorname{Im}\theta(s)/\kappa(s)$ orthonormal. Use the two vectors as the first and second columns of $O_s\in SO(3)$, respectively. Set $x=O_sz$ and $\widetilde v(z)=v(O_sz)$. The identity $D_0\widetilde v=\kappa(s)^{-1}(D_{\theta(s)}v)\circ O_s$ gives the rotated form of \eqref{eq:rankthree},
		\begin{equation}\label{eq:rotatedtransport}
			D_0\widetilde v=\widetilde{\mathsf M}_s\widetilde v,
		\end{equation}
		where $\widetilde{\mathsf M}_s(z)=\kappa(s)^{-1}\mathsf M_{\theta(s)}(O_sz)$ is smooth in $(s,z)$.
		
		Choose a concentric ball $V$ with $\mathcal B\Subset V$ and a neighborhood $U$ of $s_0$ compactly contained in the coordinate chart. Apply Lemma~\ref{lem:CRinverse} on a cylinder containing $\overline V$ in its interior, with parameters $(z_3,s)$ ranging over the product of the closed height interval and $\overline U$. The resulting smooth invertible matrix $H(z,s)$ satisfies $D_0H=\widetilde{\mathsf M}_sH$ on $V\times U$. Since $O_sV=V$, the matrix $C(s,x)=H(O_s^Tx,s)$ solves the original transport equation on $V$ for each $s\in U$.
	\end{proof}
	
	A \emph{free solution} is a field $h\in L^2(\mathcal B)^3$ satisfying $D_0h=0$ in $\mathcal B$. For each integer $p\ge0$, let $\mathcal H_0^p$ be the space of restrictions $H=h|_{\mathcal A}\in H^p(\mathcal A)^3$ of free solutions. Estimate \eqref{eq:threecomponentshell} gives uniqueness of $h$ and boundedness of $\operatorname{Ext}_0:H\mapsto h$ from $\mathcal H_0^p$ to $H^p(\mathcal B)^3$. Applied to differences, \eqref{eq:threecomponentshell} also gives closedness of $\mathcal H_0^p$. By uniqueness, the extension maps agree on intersections of the domains.
	
	\begin{lemma}[Differentiation of leading extensions]\label{lem:directionextension}
		Let $s=(s_1,s_2)\in U\subset\R^2$ be local coordinates on the projective null conic and choose a smooth representative $\theta(s)$. Let $F_s\in\mathcal S_{\theta(s)}$ for $s\in U$.
		\begin{enumerate}[\rm(i)]
			\item\label{item_1_lem_directionextension} For an integer $m\ge3$, suppose $F_s$ is continuous in $H^m(\mathcal A)^4$ and $C^1$ in $H^{m-1}(\mathcal A)^4$ with respect to $s$. Then $Z_{F_s}$ is continuous in $H^m(\mathcal B)^4$ and $C^1$ in $H^{m-1}(\mathcal B)^4$.
			\item\label{item_2_lem_directionextension} Under the assumptions of \ref{item_1_lem_directionextension}, suppose $\zeta=s_1+\mathsf{i}s_2$ is a local holomorphic coordinate and $\theta(\zeta)$ is a holomorphic representative. Writing $F(\zeta)=F_s$, we have $\partial_{\bar\zeta}F(\zeta)\in\mathcal S_{\theta(\zeta)}^{m-1}$ and $Z_{\partial_{\bar\zeta}F(\zeta)}=\partial_{\bar\zeta}Z_{F(\zeta)}$.
			\item\label{item_3_lem_directionextension} If $F_s$ depends smoothly on $s$ in every shell Sobolev norm, then $Z_{F_s}$ depends smoothly on $s$ in every Sobolev norm on $\mathcal B$. For each compact $K\subset U$, integer $m\ge0$, and multi-index $\alpha$,
			\begin{equation}\label{eq:parameterloss}
				\norm{\partial_s^\alpha Z_{F_s}}_{H^m(\mathcal B)^4}\le C_{K,m,\alpha}\sum_{\beta\le\alpha}\norm{\partial_s^\beta F_s}_{H^{m+|\alpha|-|\beta|}(\mathcal A)^4},\quad s\in K,
			\end{equation}
			where $\beta\le\alpha$ is understood componentwise, and the constant is independent of the family $F_s$.
		\end{enumerate}
	\end{lemma}
	
	\begin{proof}
		For \ref{item_1_lem_directionextension}, normalize $\theta(s)$ locally and use $O_s,C(s,y)$ from Lemma~\ref{lem:directionframes}. For the transport column $v_s$ of $Z_{F_s}$, set $h_s(z)=C(s,O_sz)^{-1}v_s(O_sz)$. By \eqref{eq:rotatedtransport}, $D_0h_s=0$. In particular, $h_s=\operatorname{Ext}_0(h_s|_{\mathcal A})$ with an extension operator independent of $s$.
		
		For $p\ge0$ an integer and $f\in H^{p+|\nu|}$ on $\mathcal A$ or $\mathcal B$, the chain rule and density give $\|\partial_s^\nu(f\circ O_s^{\pm1})\|_{H^p}\le C\|f\|_{H^{p+|\nu|}}$ locally uniformly in $s$. In particular, $h_s|_{\mathcal A}$ is continuous in $H^m$ and $C^1$ in $H^{m-1}$. The difference quotients converge in $H^{m-1}$ to an element of the closed subspace $\mathcal H_0^{m-1}$. Boundedness of $\operatorname{Ext}_0$ gives $\partial_s h_s=\operatorname{Ext}_0(\partial_s(h_s|_{\mathcal A}))$. Returning to $v_s(y)=C(s,y)h_s(O_s^Ty)$ gives the stated regularity of $Z_{F_s}$.
		
		For \ref{item_2_lem_directionextension}, return to the holomorphic representative $\theta(\zeta)$. By \ref{item_1_lem_directionextension}, we may differentiate \eqref{eq:Rlead}--\eqref{eq:Slead} and the constraint with respect to $\bar\zeta$ in $H^{m-2}(\mathcal B)$ componentwise, keeping the Cartesian coordinates fixed. Since $\partial_{\bar\zeta}\theta=0$, the derivative $\partial_{\bar\zeta}Z_{F(\zeta)}$ satisfies the same leading equations and constraint. Its shell restriction is $\partial_{\bar\zeta}F(\zeta)\in H^{m-1}(\mathcal A)^4$, so $\partial_{\bar\zeta}F(\zeta)\in\mathcal S_{\theta(\zeta)}^{m-1}$. Uniqueness of leading extensions gives $Z_{\partial_{\bar\zeta}F(\zeta)}=\partial_{\bar\zeta}Z_{F(\zeta)}$.
		
		For \ref{item_3_lem_directionextension}, the fixed operator $\operatorname{Ext}_0$ commutes with parameter differentiation at every Sobolev order. Applying the chain rule to $h_s|_{\mathcal A}$ and $v_s(y)=C(s,y)h_s(O_s^Ty)$, we see that at most $|\alpha|-|\beta|$ derivatives fall on the two rotations in a term containing $\partial_s^\beta F_s$. The rotation estimate in \ref{item_1_lem_directionextension}, the extension estimate and a finite covering of $K$ give \eqref{eq:parameterloss}.
	\end{proof}
	
	Fix $x\in\mathcal B$ and let $\theta(\zeta)$ and $F(\zeta)$ be as in Lemma~\ref{lem:directionextension}\ref{item_2_lem_directionextension}. For $v(\zeta)=[F(\zeta)]_x$, set $\bar\partial v=[\partial_{\bar\zeta}F(\zeta)]_x\,d\bar\zeta$. Since $m-1>3/2$, evaluation at $x$ commutes with differentiation. If $[F(\zeta)]_x=[G(\zeta)]_x$ throughout a chart, differentiating $Z_{F(\zeta)}(x)=Z_{G(\zeta)}(x)$ gives $[\partial_{\bar\zeta}F]_x=[\partial_{\bar\zeta}G]_x$. Under evaluation, $\bar\partial$ acts componentwise. The columns in Lemma~\ref{lem:directionframes}, written in Cartesian coordinates and restricted to the shell, give a smooth local frame. A section is holomorphic precisely when all four Cartesian components are holomorphic in $\zeta$.
	
	Fix $\theta$ and an integer $m\ge3$. For a $C^1$ family $x\mapsto F(x)\in\mathcal S_\theta^m$, set $v(x)=[F(x)]_x$, with $D_x$ acting on $F(x)(y)$ at fixed $y\in\mathcal A$. By Lemma~\ref{lem:shellquotient}, $A_x$ depends $C^1$ on $x$ in operator norm. For each fixed $G\in\mathcal S_\theta^m$, the transport equation \eqref{eq:rankthree} gives $D_x(A_xG)=\mathsf M_\theta A_xG$. By \eqref{eq:dataconnection} and the product rule, the transport column of $(\nabla_\theta v)(x)$ is
	\[
	(D_xI_3-\mathsf M_\theta)(A_xF(x))=A_xD_xF(x).
	\]
	Since the right-hand side is the transport column of $[D_xF(x)]_x$, we obtain
	\begin{equation}\label{eq:projectedconnection}
		(\nabla_\theta v)(x)=[D_xF(x)]_x=[\Pi_{x,\theta}^{(m)}D_xF(x)]_x,
	\end{equation}
	where the second equality follows from \eqref{eq:projectionclass} applied to $D_xF(x)\in\mathcal S_\theta^m$.
	
	\begin{proposition}[Local frames and connection matrices]\label{prop:computableframes}
		Let $m\ge2$ and $j\ge0$ be integers.
		\begin{enumerate}[\rm(i)]
			\item\label{item_1_prop_computableframes} Near each $(x_0,[\theta_0])\in\mathcal B\times\mathbb{CP}^1$, the shell data $\{\mathcal S_\theta\}_{[\theta]\in\mathbb{CP}^1}$ determine three local representatives $F_a(x,\theta)\in\mathcal S_\theta^m$, $a=1,2,3$, whose classes $[F_a(x,\theta)]_x$ form a basis of $\mathcal E_x(\theta)$. If $m>j+3/2$, the representatives depend $C^j$ on $(x,[\theta])$ with values in $H^{m-j}(\mathcal A)^4$.
			\item\label{item_2_prop_computableframes} Suppose $m>j+5/2$. Fix a local holomorphic coordinate $\zeta$ and a holomorphic representative $\theta(\zeta)$. The shell data determine the matrices of $\nabla_{\theta(\zeta)}$ and $\bar\partial$ in the frame $([F_a]_x)_{a=1}^3$ from \ref{item_1_prop_computableframes}, with entries of class $C^j$ in $(x,\operatorname{Re}\zeta,\operatorname{Im}\zeta)$. The transition matrices between frames constructed at the same order $m$ are $C^{j+1}$.
		\end{enumerate}
	\end{proposition}
	
	To use the same test functions in every direction, we first project onto $\mathcal S_\theta^m$ and then take orthogonal representatives. For $m\ge2$, set
	\begin{equation}\label{eq:ambientfiberprojection}
		\widehat\Pi_{x,\theta}^{(m)}:=\Pi_{x,\theta}^{(m)}P_\theta^{(m)},
	\end{equation}
	where $\Pi_{x,\theta}^{(m)}$ and $P_\theta^{(m)}$ are the orthogonal projections given by \eqref{eq:fiberprojection} and \eqref{eq:Sobolevprojection}, respectively. The operator $\widehat\Pi_{x,\theta}^{(m)}$ is the $H^m(\mathcal A)^4$-orthogonal projection onto $\operatorname{ran}\Pi_{x,\theta}^{(m)}$. Fix a base point $(x_0,[\theta_0])$. By Lemmas~\ref{lem:fiber} and~\ref{lem:shellquotient}, evaluation identifies $\operatorname{ran}\widehat\Pi_{x_0,\theta_0}^{(m)}$ with $\theta_0^\perp\times\C$. Choose a countable subset of $C^\infty(\overline{\mathcal A})^4$ dense in $H^m(\mathcal A)^4$. Its projections are dense in the three-dimensional range, so we may choose $G_1,G_2,G_3$ from the subset with linearly independent projections and set
	\begin{equation}\label{eq:knownlocalframe}
		F_a(x,\theta):=\widehat\Pi_{x,\theta}^{(m)}G_a,\quad a=1,2,3.
	\end{equation}
	
	Choose a local holomorphic coordinate $\zeta$ and a holomorphic representative $\theta(\zeta)$. Write $s=(\operatorname{Re}\zeta,\operatorname{Im}\zeta)$ and $\theta(s)=\theta(\zeta)$. The rotation $O_s$ from Lemma~\ref{lem:directionframes} satisfies $O_s(1,\mathsf{i},0)^T=\theta(s)/|\operatorname{Re}\theta(s)|$. On $\mathcal B$ and $\mathcal A$, define $U_s(a,b)(y)=(O_sa(O_s^Ty),b(O_s^Ty))$. The operators $U_s$ are unitary for the Sobolev inner products defined after \eqref{eq:Sobolevspaces}. For $f\in H^p$ and $0\le k\le p$, the rotation estimate in the proof of Lemma~\ref{lem:directionextension} gives $C^k$ dependence of $U_s^{\pm1}f$ on $s$ in $H^{p-k}$.
	
	By homogeneity, the normalized representative $\widehat\theta(s)=\theta(s)/|\operatorname{Re}\theta(s)|$ and $\theta(s)$ have the same leading states. In the coordinates $z=O_s^Ty$, Lemma~\ref{lem:directionframes} applied to $\widehat\theta(s)$ gives a smooth invertible matrix $C_s(z)$ satisfying $D_0C_s=\mathsf M_{\widehat\theta(s)}(O_sz)C_s$. In the rotated coordinates, the inclusion of the three transport components into the displacement and divergence components is $\iota_0(\alpha,\beta,b)=(\alpha,\mathsf{i}\alpha,\beta,b)$, with left inverse $\pi_0(a_1,a_2,a_3,b)=(a_1,a_3,b)$.
	
	For each integer $p\ge0$, define $\mathsf B_s:\mathcal H_0^p\to H^p(\mathcal A)^4$ by $\mathsf B_sH=\iota_0 C_sH$. For $F\in\mathcal S_{\theta(s)}^p$, write $U_s^{-1}Z_F=\iota_0v$. Since $v$ and the columns of $C_s$ solve the same rotated system, $D_0(C_s^{-1}v)=0$. The restriction $H=(C_s^{-1}v)|_{\mathcal A}$ belongs to $\mathcal H_0^p$ and satisfies $F=U_s\mathsf B_sH$. Conversely, for each $H\in\mathcal H_0^p$, the field $C_s\operatorname{Ext}_0H$ solves the rotated transport equation. The two inclusions give $\mathcal S_{\theta(s)}^p=U_s\mathsf B_s\mathcal H_0^p$. The identity $\pi_0\iota_0=I_3$ gives
	\begin{equation}\label{eq:freeshellrepresentation}
		H=C_s^{-1}\pi_0U_s^{-1}F,\quad Z_F=U_s\iota_0C_s\operatorname{Ext}_0H.
	\end{equation}
	
	\begin{lemma}[Dependence of the shell projection on the direction]\label{lem:rotatedshellprojection}
		Let $j\ge0$ and $m>j+3/2$ be integers. The map $(x,s)\mapsto U_s^{-1}\widehat\Pi_{x,\theta(s)}^{(m)}U_s$ is $C^j$ in operator norm on $H^m(\mathcal A)^4$. The representatives $F_a$ in \eqref{eq:knownlocalframe} are continuous in $H^m(\mathcal A)^4$ and $C^j$ in $H^{m-j}(\mathcal A)^4$. The classes $[F_a]_x$ form a local frame of $\mathcal E$ near the base point.
	\end{lemma}
	
	\begin{proof}
		Put $z=O_s^Tx$ and take $A_x$ relative to $\widehat\theta(s)$. By \eqref{eq:freeshellrepresentation}, $A_{x,s}H:=A_xU_s\mathsf B_sH=C_s(z)(\operatorname{Ext}_0H)(z)$ for $H\in\mathcal H_0^m$. By \eqref{eq:threecomponentshell} and the Taylor estimate in the proof of Lemma~\ref{lem:shellquotient}, evaluation $H\mapsto(\operatorname{Ext}_0H)(z)$ depends $C^j$ on $z$ in operator norm. Since $C_s(z)$ and $O_s$ are smooth, $A_{x,s}$ depends $C^j$ on $(x,s)$.
		
		Set $L_s=\mathsf B_s^*\mathsf B_s$, with adjoints taken in the shell $H^m$ inner products. The identity $C_s^{-1}\pi_0\mathsf B_s=I$ bounds $\mathsf B_s$ below, so $L_s$ is invertible. Smooth dependence of $\mathsf B_s$ on $s$ gives smooth dependence of $L_s^{-1}$. For $w\in\C^3$, write $A_x^*w=U_s\mathsf B_sK$ with $K\in\mathcal H_0^m$, since $A_x^*w\in\mathcal S_{\theta(s)}^m=U_s\mathsf B_s\mathcal H_0^m$. Taking adjoints in $A_{x,s}=A_xU_s\mathsf B_s$ gives $A_{x,s}^*w=\mathsf B_s^*U_s^{-1}A_x^*w=L_sK$. Set $V_{x,s}:=\mathsf B_sL_s^{-1}A_{x,s}^*=U_s^{-1}A_x^*$. Since $A_x$ is onto, $V_{x,s}$ is injective. By \eqref{eq:idealkernel}, the rotated projection has range $U_s^{-1}(\ker A_x)^\perp=\operatorname{ran}V_{x,s}$. Since $V_{x,s}^*$ is onto, the first identity in \eqref{eq:projectionclass} with $V_{x,s}^*$ in place of $A_x$ gives
		\begin{equation}\label{eq:finiteprojectionregularity}
			U_s^{-1}\widehat\Pi_{x,\theta(s)}^{(m)}U_s=V_{x,s}(V_{x,s}^*V_{x,s})^{-1}V_{x,s}^*.
		\end{equation}
		The right-hand side is $C^j$ in operator norm since $V_{x,s}$ is $C^j$ and $V_{x,s}^*V_{x,s}$ is invertible.
		
		Applying \eqref{eq:finiteprojectionregularity} to the smooth family $U_s^{-1}G_a$ gives $C^j$ dependence of $U_s^{-1}F_a$ in $H^m(\mathcal A)^4$. Rotating back preserves continuity in $H^m(\mathcal A)^4$ and gives $C^j$ dependence in $H^{m-j}(\mathcal A)^4$, since each derivative in $s$ of $f(O_s^Ty)$ uses at most one additional spatial derivative of $f$. By the choice of $G_1,G_2,G_3$, the Gram determinant of the three representatives is positive at the base point. Positivity persists nearby, so $[F_1]_x,[F_2]_x,[F_3]_x$ form a basis of the three-dimensional quotient.
	\end{proof}
	
	\begin{proof}[Proof of Proposition~\ref{prop:computableframes}]
		For \ref{item_1_prop_computableframes}, the shell data determine $F_a$ by \eqref{eq:ambientfiberprojection} and \eqref{eq:knownlocalframe}. Lemma~\ref{lem:rotatedshellprojection} gives the stated regularity of $F_1,F_2,F_3$ and shows that $e=([F_1]_x,[F_2]_x,[F_3]_x)$ is a local frame.
		
		For \ref{item_2_prop_computableframes}, suppose $m>j+5/2$ and put $q=m-1$. Differentiate $F_b(x,\theta)(y)$ at fixed shell point $y$. For fixed $\theta$, \eqref{eq:finiteprojectionregularity} gives $C^1$ dependence of $F_b$ on $x$ in the closed subspace $\mathcal S_\theta^m$, so $D_xF_b\in\mathcal S_\theta^m$. For fixed $x$, Lemma~\ref{lem:rotatedshellprojection} with $j=1$ gives continuity of $F_b$ in $H^m$ and $C^1$ dependence on $s$ in $H^q$. Lemma~\ref{lem:directionextension}\ref{item_2_lem_directionextension} gives $\partial_{\bar\zeta}F_b\in\mathcal S_\theta^q$. Formula \eqref{eq:projectedconnection} and the definition of $\bar\partial$ give $\nabla_\theta[F_b]_x=[D_xF_b]_x$ and $\bar\partial[F_b]_x=[\partial_{\bar\zeta}F_b]_x\,d\bar\zeta$.
		
		Since $\partial_{\bar\zeta}F_b$ may have one fewer spatial derivative than $F_b$, we compute both matrices in the shell $H^q$ inner product. Set $W_a=\Pi_{x,\theta}^{(q)}F_a$ and $G=(\langle W_a,W_b\rangle_q)_{a,b=1}^3$. By Lemma~\ref{lem:shellquotient}, $W_1,W_2,W_3$ are linearly independent, so $G$ is invertible. For $H\in\mathcal S_\theta^q$ and $d=(d_1,d_2,d_3)^T$, the identity $[H]_x=\sum_{a=1}^3d_a[F_a]_x$ is equivalent to $\Pi_{x,\theta}^{(q)}H=\sum_{a=1}^3d_aW_a$. Since $\Pi_{x,\theta}^{(q)}W_a=W_a$, taking inner products with $W_a$ gives $d=G^{-1}(\langle W_a,H\rangle_q)_{a=1}^3$. For $H=\partial F_b$, the column $d$ is the $b$th column of the connection matrix
		\begin{equation}\label{eq:knownconnectionmatrices}
			A(\partial)=G^{-1}(\langle W_a,\partial F_b\rangle_q)_{a,b=1}^3,\quad \partial\in\{D_x,\partial_{\bar\zeta}\}.
		\end{equation}
		In the frame $e$, the operators on coefficient columns are $D_x+A(D_x)$ and $(\partial_{\bar\zeta}+A(\partial_{\bar\zeta}))\,d\bar\zeta$.
		
		Put $\widetilde F_a=U_s^{-1}F_a$. By Lemma~\ref{lem:rotatedshellprojection} at levels $m$ and $q$, the fields $\widetilde F_a$ are $C^{j+1}$ in $H^m(\mathcal A)^4$ and $U_s^{-1}W_a=(U_s^{-1}\widehat\Pi_{x,\theta}^{(q)}U_s)\widetilde F_a$ is $C^j$ in $H^q(\mathcal A)^4$. Since $U_s$ is independent of $x$, $U_s^{-1}D_xF_b=D_x\widetilde F_b$. For the direction derivative, $U_s^{-1}\partial_{\bar\zeta}F_b=\partial_{\bar\zeta}\widetilde F_b+U_s^{-1}(\partial_{\bar\zeta}U_s)\widetilde F_b$. Put $\Omega_s=O_s^T\partial_{\bar\zeta}O_s$. Differentiating $O_s^TO_s=I$ gives $(\partial_{\bar\zeta}O_s^T)O_s=-\Omega_s$. For $f=(a,b)\in H^m(\mathcal A)^4$, the chain rule gives
		\[
		[U_s^{-1}(\partial_{\bar\zeta}U_s)f](y)=(\Omega_s a(y),0)-((\Omega_s y)\cdot\nabla_y)f(y).
		\]
		This first-order operator depends smoothly on $s$ from $H^m(\mathcal A)^4$ to $H^q(\mathcal A)^4$, so both rotated derivatives are $C^j$ in $H^q(\mathcal A)^4$. Since $U_s$ is unitary, the inner products in $G$ and \eqref{eq:knownconnectionmatrices} are $C^j$ in $(x,s)$, as are both connection matrices.
		
		On an overlap, let $e'=eP$ be a second frame constructed at order $m$. Uniqueness of the orthogonal representatives gives $F'_b=\sum_{a=1}^3 F_aP_{ab}$. With $G_m=(\langle F_a,F_b\rangle_m)_{a,b=1}^3$, we obtain $P=G_m^{-1}(\langle F_a,F'_b\rangle_m)_{a,b=1}^3$. Since rescaling $\theta$ leaves the shell space and the kernel of evaluation unchanged, we may use the same rotation $U_s$ for both frames. Both families of rotated representatives are $C^{j+1}$ in $H^m(\mathcal A)^4$, so unitarity gives $P\in C^{j+1}$. With the direction representative and coordinate fixed, the product rule gives $A'(\partial)=P^{-1}A(\partial)P+P^{-1}\partial P$ for $\partial=D_x$ or $\partial_{\bar\zeta}$.
	\end{proof}
	
	To identify the pure divergence line in Section~\ref{sec:reconstruction}, we need sections of $\mathcal E_x$ that are holomorphic on the whole conic. Fix $x_0\in\mathcal B$. By compactness of $\mathbb{CP}^1$, the local frames in Proposition~\ref{prop:computableframes} may be chosen on $U\times U_\alpha$, where $U\subset\mathcal B$ is a neighborhood of $x_0$ and $\{(U_\alpha,\zeta_\alpha)\}$ is a finite coordinate cover of $\mathbb{CP}^1$. The shell data determine the transition matrices and the matrix of $\bar\partial$ in each frame.
	
	Consider more generally a bundle $\mathcal W_x$ of rank $d$ over $\mathbb{CP}^1$ with transition matrices $g_{\alpha\beta}(x,p)$. For $p\in\mathbb{CP}^1$, the fiber $\mathcal W_x(p)$ consists of families of columns $(c_\alpha)_{\alpha:\,p\in U_\alpha}$ with $c_\alpha\in\C^d$ and $c_\alpha=g_{\alpha\beta}(x,p)c_\beta$ on overlaps. The local frame $e_\alpha(x,p):\C^d\to\mathcal W_x(p)$ assigns to $v$ the unique family with $c_\alpha=v$. The bundle $\mathcal W_x=\bigsqcup_{p\in\mathbb{CP}^1}\mathcal W_x(p)$ has projection $(p,w)\mapsto p$.
	
	Write $\mathfrak D(x)$ for the $\bar\partial$-operator in $p$ and define $A_{\alpha,x}$ by $\mathfrak D(x)e_\alpha=e_\alpha A_{\alpha,x}\,d\bar\zeta_\alpha$. The space $H^0(\mathcal W_x)$ of global holomorphic sections consists of sections $u$ with $u|_{U_\alpha}=e_\alpha c_\alpha$ satisfying $\partial_{\bar\zeta_\alpha}c_\alpha+A_{\alpha,x}c_\alpha=0$ on each $U_\alpha$. For $\mathcal W_x=\mathcal E_x$ and $p=[\theta]$, a compatible family represents a shell class $[F]_x\in\mathcal E_x(\theta)$ in \eqref{eq:datafiber}, and $A_{\alpha,x}$ is the matrix in \eqref{eq:knownconnectionmatrices} for $\partial=\partial_{\bar\zeta_\alpha}$.
	
	\begin{proposition}[Recovery of global holomorphic sections]\label{prop:globalholomorphicsections}
		Assume the transition matrices and the local coefficient matrices of $\mathfrak D(x)$ are at least $C^2$ in $p$. For each $x\in U$, the matrices $g_{\alpha\beta}(x,\cdot)$ and $A_{\alpha,x}$ determine $H^0(\mathcal W_x)$. Given a $C^2$ Hermitian metric on $\mathcal W_x$ and a smooth positive volume form on $\mathbb{CP}^1$, the matrices also determine the $L^2$-orthogonal projection $\mathcal K(x)$ onto $H^0(\mathcal W_x)$.
		
		Let $j,r\ge0$ be integers. Suppose $\dim H^0(\mathcal W_x)$ is constant near $x_0$ and $g_{\alpha\beta},A_{\alpha,x}$ are of class $C^j$ in $x$ with values in $C^{r+2}$ in $p$. Then every basis of $H^0(\mathcal W_{x_0})$ extends near $x_0$ to a basis of $H^0(\mathcal W_x)$ with local coefficient columns of class $C^j$ in $x$ with values in $H^{r+2}$ in $p$.
	\end{proposition}
	
	\begin{proof}
		To define $\mathfrak D(x)^*$, use the given bundle metric and volume form together with any smooth Hermitian metric on $\mathbb{CP}^1$. The operator $\mathfrak D(x)^*\mathfrak D(x)$ is nonnegative, self-adjoint and elliptic on $L^2(\mathcal W_x)$ with domain $H^2(\mathcal W_x)$. By elliptic regularity and $\langle u,\mathfrak D(x)^*\mathfrak D(x)u\rangle=\|\mathfrak D(x)u\|_{L^2}^2$, the kernel is $H^0(\mathcal W_x)$. Compactness of the resolvent gives a smallest positive eigenvalue $\lambda_*(x)$. On the positive spectrum, $\delta/(\lambda+\delta)\le\delta/(\lambda_*(x)+\delta)\to0$ as $\delta\to0^+$, while the multiplier equals one at $\lambda=0$. The spectral theorem gives the analogue of \eqref{eq:Sobolevprojection} with convergence in operator norm,
		\begin{equation}\label{eq:holomorphickernelprojection}
			\mathcal K(x)=\lim_{\delta\to0^+}\delta(\mathfrak D(x)^*\mathfrak D(x)+\delta I)^{-1}\quad\text{in operator norm on }L^2(\mathcal W_x).
		\end{equation}
		A smooth partition of unity $\{\rho_\alpha\}$ subordinate to $\{U_\alpha\}$ gives the metric $|u|_x^2=\sum_\alpha\rho_\alpha|c_\alpha|^2$ for $u=e_\alpha c_\alpha$. Projecting a dense sequence in $L^2(\mathcal W_x)$ and selecting a maximal linearly independent family of images gives a basis of $H^0(\mathcal W_x)$.
		
		To compare nearby kernels, put $J_x=\sum_\alpha\rho_\alpha e_\alpha(x,\cdot)e_\alpha(x_0,\cdot)^{-1}$. Since $J_{x_0}=I$ and $\mathbb{CP}^1$ is compact, $J_x:\mathcal W_{x_0}\to\mathcal W_x$ is invertible near $x_0$. On the fixed bundle $\mathcal W_{x_0}$, set $B_x=J_x^{-1}\mathfrak D(x)J_x$. In the frames $e_\alpha(x_0,\cdot)$ and $e_\alpha(x,\cdot)$, the matrix of $J_x$ is $J_\alpha=\sum_\beta\rho_\beta g_{\alpha\beta}(x,\cdot)g_{\beta\alpha}(x_0,\cdot)$. In the frame $e_\alpha(x_0,\cdot)$, the coefficient of $d\bar\zeta_\alpha$ in $B_x$ acts on a column $c_\alpha$ by
		\[
		J_\alpha^{-1}(\partial_{\bar\zeta_\alpha}+A_{\alpha,x})(J_\alpha c_\alpha)
		=\partial_{\bar\zeta_\alpha}c_\alpha+J_\alpha^{-1}(\partial_{\bar\zeta_\alpha}J_\alpha+A_{\alpha,x}J_\alpha)c_\alpha.
		\]
		Since $J_\alpha^{\pm1}$ are $C^j$ in $x$ with values in $C^{r+2}$ in $p$, the zeroth order coefficient is $C^j$ in $x$ with values in $C^{r+1}$ in $p$. It follows that $B_x$ depends $C^j$ on $x$ in operator norm from $H^{r+2}$ to $H^{r+1}$, with norms computed in local coordinates and frames. By elliptic regularity, $\ker B_x=J_x^{-1}H^0(\mathcal W_x)$.
		
		Let $K=\ker B_{x_0}$ and let $P$ be the orthogonal projection in $H^{r+1}$ onto $\operatorname{ran}B_{x_0}$, which is closed by ellipticity. On the $H^{r+2}$-orthogonal complement $K^\perp$, the operator $L_x=PB_x|_{K^\perp}:K^\perp\to\operatorname{ran}B_{x_0}$ is invertible at $x_0$, so $L_x^{-1}$ exists and depends $C^j$ on $x$ nearby. For $v\in K$ and $w\in K^\perp$, the equation $PB_x(v+w)=0$ reads $L_xw=-PB_xv$, so
		\[
		\ker(PB_x)=\{v-L_x^{-1}PB_xv:v\in K\}.
		\]
		Since $\ker B_x\subset\ker(PB_x)$ and both have dimension $\dim K$, the kernels agree. For any basis $(v_i)$ of $K$, the sections $J_x(v_i-L_x^{-1}PB_xv_i)$ form a basis of $H^0(\mathcal W_x)$ and agree with $v_i$ at $x_0$ since $J_{x_0}=I$ and $B_{x_0}v_i=0$.
	\end{proof}
	
	For $\mathcal W_x=\mathcal E_x$ and $m>j+r+9/2$, Proposition~\ref{prop:computableframes} gives joint $C^{j+r+2}$ regularity of the local matrices in $(x,p)$ on relatively compact coordinate charts. In particular, the matrices are $C^j$ in $x$ with values in $C^{r+2}$ in $p$. When $\dim H^0(\mathcal E_x)$ is locally constant, Proposition~\ref{prop:globalholomorphicsections} and the Sobolev embedding $H^{r+2}(\mathbb{CP}^1)\subset C^k(\mathbb{CP}^1)$ for $k<r+1$ give a local basis of class $C^j$ in $x$ with values in $C^k$ in $p$.

	\section{Reconstruction of the Lam\'e moduli}\label{sec:reconstruction}
	
	The shell data from Section~\ref{sec:transportdata} and the known value $\mu_0$ of $\mu$ on $\mathcal A$ determine the scaled longitudinal amplitude $X$ of every pressure state. The scalar equation for $X$ and the shell value $c_0$ determine $c$ and $K=\HH^{\mathrm{tf}}$. Integration along paths from $\mathcal A$ recovers $\mu$, and $\lambda=\mu(2c-1)/(1-c)$.
	
	\subsection{Pure divergence, pressure, and shear}\label{subsec:shear}
	
	By Lemma~\ref{lem:fiber}, evaluation identifies $[F]_x\in\mathcal E_x(\theta)$ with the leading displacement and divergence amplitudes $Z_F(x)=(a,b)\in\theta^\perp\times\C$. For a normalized representative $\theta=e_1+\mathsf{i}e_2$, with $e_1,e_2\in\R^3$ orthonormal and $n=e_1\times e_2$, equation \eqref{eq:a} reads $r(x)a=X\theta+\gamma n$ in the basis $(\theta,n)$ of $\theta^\perp$.
	
	Under evaluation, the pure divergence line $\mathcal Z_x(\theta)$ consists of the states $(0,b)$, and the pressure plane $\mathcal P_x(\theta)$ consists of the states $(t\theta,b)$, with $t,b\in\C$. The pressure states are exactly the states with $\gamma=0$. A displacement class $(a,b)+\mathcal Z_x(\theta)$ is determined by $a$. A shear class $(a,b)+\mathcal P_x(\theta)$ is determined by $a+\C\theta$. As $(x,[\theta])$ varies, the pure divergence lines and pressure planes form the subbundles $\mathcal Z\subset\mathcal P\subset\mathcal E$, with displacement quotient $\mathcal Q=\mathcal E/\mathcal Z$ and shear quotient $\mathcal G=\mathcal E/\mathcal P$.
	
	The shell data determine when two states agree at $x$, but the values $(a,b)$ are still unknown. We identify $\mathcal Z$ and $\mathcal P$ in the frames of Proposition~\ref{prop:computableframes}.
	
	\begin{lemma}\label{lem:pressureidentification}
		For each $x$ and $[\theta]$, evaluation $s\mapsto s([\theta])$ maps $H^0(\mathcal E_x)$ isomorphically onto $\mathcal Z_x(\theta)$. For fixed $\theta$ and a $C^1$ section $e$ of $\mathcal Z$ on an open set $U\subset\mathcal B$, the vectors $e(x),(\nabla_\theta e)(x)$ form a basis of $\mathcal P_x(\theta)$ at every $x\in U$ with $e(x)\ne0$. The shell data determine $\mathcal Z$, $\mathcal P$, and the operators induced by $\nabla_\theta$ and $\bar\partial$ on $\mathcal G$.
	\end{lemma}
	
	\begin{proof}
		Fix $x$ and let $s=(a,b)\in H^0(\mathcal E_x)$ under evaluation. By Subsection~\ref{subsec:frames}, $\bar\partial$ acts componentwise, so each component of $(a,b)$ is a holomorphic function on $\mathbb{CP}^1$ and is constant. Since the null vectors span $\C^3$ and $\theta\cdot a=0$ for every null vector $\theta$, $a=0$. Conversely, every constant pair $(0,b)$ defines a global holomorphic section. Evaluation at $[\theta]$ identifies $H^0(\mathcal E_x)$ with $\mathcal Z_x(\theta)$. Since $\dim H^0(\mathcal E_x)=1$ for every $x$, the conclusion following Proposition~\ref{prop:globalholomorphicsections} with $r=0$ and $m=j+5$ gives, for any integer $j\ge1$, a local basis of class $C^j$ in $x$ with values in $C^0$ in the direction. Evaluation at a fixed $[\theta]$ gives a nowhere vanishing $C^j$ section of $\mathcal Z$ near $x$.
		
		Fix $\theta$. A pressure section $v=(t\theta,b)$ has transport column $(t,0,b)^T$. By \eqref{eq:dataconnection} and \eqref{eq:rankthree}, the displacement of $\nabla_\theta v$ is $(D_\theta t+tD_\theta\log\mu+kb/(2\mu))\theta$, so $\nabla_\theta$ preserves $\mathcal P$. For $e=(0,b)$ with $b(x)\ne0$, the displacement of $(\nabla_\theta e)(x)$ is $k(x)b(x)\theta/(2\mu(x))\ne0$. The vectors $e(x),(\nabla_\theta e)(x)$ form a basis of $\mathcal P_x(\theta)$. The shell data determine $\mathcal P$ from $\mathcal Z$ and $\nabla_\theta$. At fixed $x$, the pairs $(0,1),(\theta(\zeta),0)$ form a local holomorphic frame of $\mathcal P_x$ for any holomorphic representative $\theta(\zeta)$. The operator $\bar\partial$ preserves $\mathcal P$, and $\nabla_\theta,\bar\partial$ induce derivatives on $\mathcal G=\mathcal E/\mathcal P$.
	\end{proof}
	
	Since $n$ depends on $\bar\theta$, we use a cross product to exhibit the holomorphic dependence of the shear component on $[\theta]$. For $\xi\in\theta^\perp$, set $\chi_0(\xi)=n\cdot\xi$, so $\ker\chi_0=\C\theta$. Since $\theta\times n=\mathsf{i}\theta$,
	\begin{equation}\label{eq:shearcross}
		\theta\times\xi=\mathsf{i}\chi_0(\xi)\theta.
	\end{equation}
	By homogeneity, \eqref{eq:shearcross} holds for every nonzero representative of $[\theta]$. For $v=(a,b)+\mathcal P_x(\theta)$, the identity $n\cdot(a+t\theta)=n\cdot a$ for $t\in\C$ makes $r(x)\chi_0(a)$ independent of the representative $(a,b)$. Define the shear functional by
	\begin{equation}\label{eq:shearnormalization}
		\Gamma_{\mathrm{sh}}(x,[\theta])(v)=\gamma=r(x)\,n\cdot a.
	\end{equation}
	Changing the normalized representative of $[\theta]$ rotates $(e_1,e_2)$ in the oriented plane perpendicular to $n$, leaving $n$ fixed. At fixed $x$, the fiber of the dual shear bundle $\mathcal G_x^*$ at $[\theta]$ consists of the complex-linear functionals on $\mathcal G_x(\theta)$. A global section $\ell$ belongs to $H^0(\mathcal G_x^*)$ exactly when $[\theta]\mapsto\ell([\theta])(v([\theta]))$ is holomorphic for every local holomorphic section $v$ of $\mathcal G_x$.
	
	\begin{lemma}\label{lem:recoveredshear}
		For each $x\in\mathcal B$, the shell data and the known value $\mu_0$ of $\mu$ on $\mathcal A$ determine $\Gamma_{\mathrm{sh}}(x,[\theta]):\mathcal G_x(\theta)\to\C$ for every $[\theta]\in\mathbb{CP}^1$. Moreover, $H^0(\mathcal G_x^*)=\C\Gamma_{\mathrm{sh}}(x,\cdot)$.
	\end{lemma}
	
	\begin{proof}
		Fix $x\in\mathcal B$ and a normalized representative $\theta=e_1+\mathsf{i}e_2$, and put $n=e_1\times e_2$. Given $v\in\mathcal G_x(\theta)$, Proposition~\ref{prop:computableframes} and Lemma~\ref{lem:pressureidentification} give a representative $F\in\mathcal S_\theta^m$, $m\ge3$, with $v=[F]_x+\mathcal P_x(\theta)$. By Lemma~\ref{lem:transportSobolev}, $Z_F=(a,b)\in C^1(\overline{\mathcal B})^4$. On the disk $\mathcal B\cap\{n\cdot y=n\cdot x\}$, the coordinate $\mathfrak z=\theta\cdot y$ gives $D_\theta=2\partial_{\bar{\mathfrak z}}$. By \eqref{eq:amplitudetransport}, $\gamma=r\,n\cdot a$ is holomorphic in $\mathfrak z$.
		
		Choose $\max\{R_i,|x|\}<R_c<R_o$ and set $C_t=\partial B_{R_c}\cap\{y:n\cdot y=t\}$ for $|t|<R_c$. In the plane $n\cdot y=t$, the circle $C_t$ is given by $|\mathfrak z|=\sqrt{R_c^2-t^2}$. Since $D_\theta=2\partial_{\bar{\mathfrak z}}$ contains no derivative in $t$, we recover $\gamma$ on each disk separately, keeping $F$ and $\theta$ fixed. To compute $\gamma(x)$, we take $t=n\cdot x$ and integrate along $C=C_{n\cdot x}$ with the positive orientation in the $\mathfrak z$ coordinate. On $C\subset\mathcal A$, we have $\gamma=\sqrt{\mu_0}\,n\cdot F^a$, where $F^a$ is the displacement component of $F$. Cauchy's integral formula and \eqref{eq:shearnormalization} give
		\[
		\Gamma_{\mathrm{sh}}(x,[\theta])(v)=\frac{\sqrt{\mu_0}}{2\pi\mathsf{i}}\int_C\frac{n\cdot F^a(y)}{\mathfrak z-\theta\cdot x}\,d\mathfrak z,\quad \mathfrak z=\theta\cdot y.
		\]
		Two representatives of $v$ differ at $x$ by a pressure state, so the displacement amplitudes differ by a multiple of $\theta$. Since $n\cdot\theta=0$, the Cauchy integral has the same value for both representatives. For fixed $F$, \eqref{eq:shearnormalization} and Lemma~\ref{lem:transportSobolev} give $C^k$ dependence of $\gamma$ on $x$ whenever $m>k+3/2$.
		
		For a local holomorphic representative $\theta(\zeta)$ and a local holomorphic section $(a,b)$ of $\mathcal E_x$, identity \eqref{eq:shearcross} gives $r(x)\chi_0(a)=r(x)(\theta(\zeta)\times a)_j/(\mathsf{i}\theta_j(\zeta))$ wherever $\theta_j(\zeta)\ne0$. The quotient is holomorphic in $\zeta$ and vanishes on pressure sections, so $\Gamma_{\mathrm{sh}}(x,\cdot)\in H^0(\mathcal G_x^*)$. In every direction, $\Gamma_{\mathrm{sh}}(x,[\theta])$ takes the nonzero value $r(x)$ on $(n,0)+\mathcal P_x(\theta)$. For $\ell\in H^0(\mathcal G_x^*)$, the ratio $\ell/\Gamma_{\mathrm{sh}}(x,\cdot)$ is holomorphic on $\mathbb{CP}^1$ and is constant.
	\end{proof}
	
	\subsection{Recovery of the scaled displacement}\label{sec:canonicaldisplacement}
	
	For fixed $[\theta]$, the vectors $r(x)a$ and $r(x)a+t\theta$ have the same shear amplitude for every $t\in\C$. We now fix $x\in\mathcal B$ and let $[\theta]$ vary over the projective null conic. We show that the shear functionals in Lemma~\ref{lem:recoveredshear} uniquely determine the holomorphic family of maps from displacement classes to scaled displacements.
	
	As in Lemma~\ref{lem:pressureidentification}, a global holomorphic choice of $a([\theta])\in\theta^\perp$ must vanish. To obtain a frame, we allow the vectors to depend linearly on the homogeneous coordinates parametrizing the conic.
	
	A point $p=[s_0:s_1]\in\mathbb{CP}^1$ represents the line $\C(s_0,s_1)\subset\C^2$. The dual tautological line bundle $\mathcal O(1)=\bigsqcup_{p\in\mathbb{CP}^1}p^*$ has fiber $p^*$, the space of complex-linear functionals on $p$, and projection $(p,\ell)\mapsto p$. A section is holomorphic precisely when evaluation on $(1,\zeta)$ and $(\eta,1)$ gives holomorphic functions in the charts $\zeta=s_1/s_0$ and $\eta=s_0/s_1$, respectively. On the overlap, $(1,\zeta)=\zeta(1/\zeta,1)$.
	
	Parametrize the null conic by $[s_0:s_1]\mapsto[\Theta(s_0,s_1)]$ and set
	\begin{equation}\label{eq:conicframe}
		\begin{aligned}
			\Theta(s_0,s_1)&=(\Theta_1,\Theta_2,\Theta_3)=(s_0^2-s_1^2,\mathsf{i}(s_0^2+s_1^2),2s_0s_1),\\
			h_1(s_0,s_1)&=(s_0,\mathsf{i}s_0,s_1),\quad h_2(s_0,s_1)=(-s_1,\mathsf{i}s_1,s_0),
		\end{aligned}
	\end{equation}
	where $\Theta\cdot\Theta=0$. The identities $\Theta_1-\mathsf{i}\Theta_2=2s_0^2$ and $-\Theta_1-\mathsf{i}\Theta_2=2s_1^2$ give the inverse in projective coordinates, namely $s_1/s_0=\Theta_3/(\Theta_1-\mathsf{i}\Theta_2)$ for $s_0\ne0$ and $s_0/s_1=\Theta_3/(-\Theta_1-\mathsf{i}\Theta_2)$ for $s_1\ne0$. Differentiating the parametrization gives $\partial_{s_0}\Theta=2h_1$ and $\partial_{s_1}\Theta=2h_2$, so $\Theta\cdot h_j=0$ follows from $\Theta\cdot\Theta=0$. Euler's identity gives $\Theta=s_0h_1+s_1h_2$, and direct calculation gives $h_1\times h_2=\mathsf{i}\Theta$. For $s=(s_0,s_1)\ne0$, the cross product is nonzero, so $h_1(s),h_2(s)$ form a basis of $\Theta(s)^\perp$. For $p=\C s$, identify $\Theta(s)^\perp\otimes_{\C}p^*$ with the space of linear maps $p\to\Theta(s)^\perp$ by $v\otimes\ell\mapsto(u\mapsto\ell(u)v)$. Since $h_j(ts)=t h_j(s)$ and $\Theta(ts)=t^2\Theta(s)$, the restrictions $h_1|_p,h_2|_p$ form a global holomorphic frame of the bundle with fiber $\Theta(s)^\perp\otimes_{\C}p^*$ at $p=\C s$.
	
	For $w\in\mathcal E_x(\theta)$, the quotient map is $\pi_{\mathcal Q}(w)=w+\mathcal Z_x(\theta)$. Two states $(a,b),(a',b')$ have equal images precisely when $a=a'$. By Lemma~\ref{lem:pressureidentification}, $(0,1)$ is a global holomorphic frame of $\mathcal Z_x$, so $\bar\partial$ descends to $\mathcal Q_x$ by $\bar\partial(\pi_{\mathcal Q}w)=\pi_{\mathcal Q}(\bar\partial w)$. Since $\mathcal Z\subset\mathcal P$, set $\Gamma_{\mathrm{sh}}(x,[\theta])(\pi_{\mathcal Q}(w))=\Gamma_{\mathrm{sh}}(x,[\theta])(w+\mathcal P_x(\theta))$. On $\mathcal Q_x(\theta)$ the kernel is $\mathcal P_x(\theta)/\mathcal Z_x(\theta)$, identified by evaluation with $\C\theta$.
	
	\begin{lemma}\label{lem:canonicaldisplacement}
		For each $x\in\mathcal B$, the shell data and the known value $\mu_0$ of $\mu$ on $\mathcal A$ determine the unique holomorphic family $\Phi_x$ of linear maps $\Phi_{x,[\theta]}:\mathcal Q_x(\theta)\to\theta^\perp$ satisfying $\chi_0\circ\Phi_{x,[\theta]}=\Gamma_{\mathrm{sh}}(x,[\theta])$ for every $[\theta]\in\mathbb{CP}^1$. Each $\Phi_{x,[\theta]}$ is an isomorphism. For $v\in\mathcal E_x(\theta)$ identified with $(a,b)$ under evaluation,
		\begin{equation}\label{eq:weighteddisplacement}
			\Phi_{x,[\theta]}(\pi_{\mathcal Q}(v))=\Phi_{x,[\theta]}(v+\mathcal Z_x(\theta))=r(x)a.
		\end{equation}
	\end{lemma}
	
	\begin{proof}
		Fix $x\in\mathcal B$. Under evaluation, the map $(a,b)+\mathcal Z_x(\theta)\mapsto r(x)a$ defines a holomorphic family of isomorphisms from $\mathcal Q_x(\theta)$ onto $\theta^\perp$, since $\bar\partial$ acts componentwise and $r(x)$ is independent of $[\theta]$. By \eqref{eq:shearnormalization}, the family has the prescribed shear component.
		
		To recover $\Phi_x$, we construct a global holomorphic frame of $\mathcal Q_x\otimes\mathcal O(1)$ by projecting holomorphic sections of $\mathcal E_x\otimes\mathcal O(1)$. For $m=5$, Proposition~\ref{prop:computableframes}\ref{item_2_prop_computableframes} gives $C^2$ matrices for $\bar\partial$ and $C^3$ transition matrices. Tensoring with local holomorphic frames of $\mathcal O(1)$ multiplies the transition matrices by the scalar transition functions and leaves the $\bar\partial$ matrices unchanged. Applying \eqref{eq:holomorphickernelprojection} to a dense sequence in $L^2(\mathcal E_x\otimes\mathcal O(1))$ gives a spanning set of $H^0(\mathcal E_x\otimes\mathcal O(1))$.
		
		For $s=(s_0,s_1)\ne0$, put $p=\C s$ and $\theta=\Theta(s)$. Under evaluation, the global holomorphic sections $p\mapsto(h_i|_p,0)$, $i=1,2$, project to a frame of $\mathcal Q_x\otimes\mathcal O(1)$. The projections of the computed sections therefore span each fiber. Since $\mathcal Z_x$ is known by Lemma~\ref{lem:pressureidentification}, we can select two sections from the spanning set whose projections $\psi_1,\psi_2$ are independent at $[1:0]$. The coefficients of $\psi_1,\psi_2$ in the projected frame are constant since they are holomorphic on $\mathbb{CP}^1$. In particular, $v_j(s):=\psi_j(p)(s)$, $j=1,2$, form a basis of $\mathcal Q_x(\theta)$ for every $s\ne0$.
		
		For any holomorphic family $\Phi_x$ with the prescribed shear component, the section $\Phi_{x,[\theta]}\circ\psi_j(p)$ likewise has constant coefficients in the frame $h_1|_p,h_2|_p$. Evaluating at $s$ gives
		\[
		\Phi_{x,[\theta]}(v_j(s))=u_{1j}h_1(s)+u_{2j}h_2(s),\quad u_{1j},u_{2j}\in\C.
		\]
		Using $\Theta=s_0h_1+s_1h_2$ and $h_1\times h_2=\mathsf{i}\Theta$ from \eqref{eq:conicframe}, we obtain $\Theta\times h_1=-\mathsf{i}s_1\Theta$ and $\Theta\times h_2=\mathsf{i}s_0\Theta$. Comparing with \eqref{eq:shearcross} gives $\chi_0(h_1(s))=-s_1$ and $\chi_0(h_2(s))=s_0$. Applying $\chi_0$ gives
		\[
		g_j(s):=\Gamma_{\mathrm{sh}}(x,[\Theta(s)])(v_j(s))=-s_1u_{1j}+s_0u_{2j}.
		\]
		Lemma~\ref{lem:recoveredshear} determines $g_j$. Evaluation at $(0,1)$ and $(1,0)$ gives $u_{1j}=-g_j(0,1)$ and $u_{2j}=g_j(1,0)$. Substituting these coefficients determines $\Phi_x$ uniquely by
		\begin{equation}\label{eq:canonicalmatrix}
			\Phi_{x,[\theta]}(v_j(s))=-g_j(0,1)h_1(s)+g_j(1,0)h_2(s),\quad j=1,2.
		\end{equation}
		The construction of $\psi_1,\psi_2$ uses $\bar\partial$ on the whole conic. Once the frame is known, \eqref{eq:canonicalmatrix} uses the shear functional only at $[0:1]$ and $[1:0]$.
	\end{proof}
	
	For $v\in\mathcal P_x(\theta)$, the shear identity gives $\Phi_{x,[\theta]}(\pi_{\mathcal Q}(v))\in\ker\chi_0=\C\theta$. Define $X_\theta(v)$ as the unique scalar satisfying $\Phi_{x,[\theta]}(\pi_{\mathcal Q}(v))=X_\theta(v)\theta$. Since $[t\theta]=[\theta]$, $X_{t\theta}(v)=t^{-1}X_\theta(v)$ for every $t\in\C\setminus\{0\}$.
	
	With the notation of the proof of Lemma~\ref{lem:canonicaldisplacement}, let $\theta_+=\Theta(1,0)=(1,\mathsf{i},0)$ and $w_*\in\mathcal P_x(\theta_+)$. Write $\pi_{\mathcal Q}(w_*)=c_1v_1(1,0)+c_2v_2(1,0)$. Keeping $x,c_1,c_2$ fixed, we evaluate the same section $\psi=c_1\psi_1+c_2\psi_2$ in every direction. The shear amplitude is $g(s)=c_1g_1(s)+c_2g_2(s)$. Since $w_*$ is a pressure state, $g(1,0)=0$. At $s=(1,0)$, \eqref{eq:canonicalmatrix} gives
	\[
	X_{\theta_+}(w_*)\theta_+=-g(0,1)h_1(1,0)+g(1,0)h_2(1,0)=-g(0,1)\theta_+.
	\]
	In particular, $X_{\theta_+}(w_*)=-g(0,1)$. Along $\Theta(\cos\alpha,\sin\alpha)=(\cos 2\alpha,\mathsf{i},\sin 2\alpha)$, linearity of $g$ gives $g(\cos\alpha,\sin\alpha)=-X_{\theta_+}(w_*)\sin\alpha$ for $0\le\alpha\le\pi/2$.
	
	\subsection{From pressure amplitudes to the Lam\'e moduli}\label{subsec:invariants}
	
	\begin{proposition}\label{prop:pressinvariants}
		The shell data and the exterior constants $(\lambda_0,\mu_0)$ determine $c=(\lambda+\mu)/(\lambda+2\mu)$ and the trace-free part $K=\HH^{\mathrm{tf}}$ of the tensor in \eqref{eq:H} throughout $\mathcal B$.
	\end{proposition}

	\begin{proof}
		Fix a normalized null vector $\theta$ and put $D=D_\theta$. For a pressure solution, \eqref{eq:scalartransport} gives $D^2Y+V_\theta Y=0$. Lemma~\ref{lem:canonicaldisplacement} recovers $X$, but the factor $\sigma=\sqrt{B/c}$ in $Y=\sigma X$ is still unknown. Using $D^2(\sigma X)=\sigma D^2X+2(D\sigma)DX+(D^2\sigma)X$ and dividing by $\sigma$, we obtain
		\begin{equation}\label{eq:dataoper}
			D^2X+A_\theta DX+B_\theta X=0,\quad A_\theta=\frac{2D\sigma}{\sigma},\quad B_\theta=\frac{D^2\sigma}{\sigma}+V_\theta.
		\end{equation}
		To recover both coefficients near a given point $x_*\in\mathcal B$, we construct two pressure solutions for which the rows $(DX_j,X_j)$, $j=1,2$, are linearly independent.
		
		For an integer $m\ge6$, choose $G_1,G_2,G_3$ as in \eqref{eq:knownlocalframe} at $(x_*,[\theta])$. Set $F_i=\widehat\Pi_{x_*,\theta}^{(m)}G_i$ and keep the three shell fields fixed as $x$ varies. By Lemma~\ref{lem:transportSobolev}, the leading states $Z_{F_i}=(a_i,b_i)$ are $C^4$ and remain linearly independent near $x_*$. Put $n=\operatorname{Re}\theta\times\operatorname{Im}\theta$. By Lemma~\ref{lem:recoveredshear} and \eqref{eq:shearnormalization}, the shell data and $\mu_0$ determine
		\[
		\gamma_i(x)=\Gamma_{\mathrm{sh}}(x,[\theta])([F_i]_x+\mathcal P_x(\theta))=r(x)n\cdot a_i(x),\quad i=1,2,3.
		\]
		Since the three states span $\theta^\perp\times\C$ at $x_*$, we may assume after relabeling that $\gamma_3\ne0$ near $x_*$.
		
		For $j=1,2$, we seek a pressure solution of the form $fZ_{F_j}+gZ_{F_3}$. By the product rule in \eqref{eq:rankthree}, the combination solves the transport equations if $Df=Dg=0$. To cancel the shear we need $f\gamma_j+g\gamma_3=0$, or $g=-f\gamma_j/\gamma_3$ near $x_*$. Taking $f=\gamma_3$ and $g=-\gamma_j$ avoids division by $\gamma_3$ outside this neighborhood. Moreover, $D\gamma_i=0$ by \eqref{eq:amplitudetransport}, so the two coefficients satisfy $Df=Dg=0$ throughout $\mathcal B$. For $j=1,2$, define the leading states
		\[
		Z_j^{\mathrm p}:=\gamma_3 Z_{F_j}-\gamma_j Z_{F_3}.
		\]
		Both $Z_1^{\mathrm p}$ and $Z_2^{\mathrm p}$ are pressure solutions since their shear amplitudes vanish identically. Moreover,
		\[
		(Z_1^{\mathrm p},Z_2^{\mathrm p})
		=(Z_{F_1},Z_{F_2},Z_{F_3})
		\begin{pmatrix}
			\gamma_3&0\\
			0&\gamma_3\\
			-\gamma_1&-\gamma_2
		\end{pmatrix}.
		\]
		Since $\gamma_3\ne0$ near $x_*$, the two columns of the coefficient matrix are linearly independent, so $Z_1^{\mathrm p}(x),Z_2^{\mathrm p}(x)$ form a basis of $\mathcal P_x(\theta)$ near $x_*$.
		
		On $\mathcal A$, we have $\gamma_i=\sqrt{\mu_0}\,n\cdot F_i^a$, so the shell data determine
		\[
		F_j^{\mathrm p}:=Z_j^{\mathrm p}|_{\mathcal A}
		=\sqrt{\mu_0}\big((n\cdot F_3^a)F_j-(n\cdot F_j^a)F_3\big),\quad j=1,2.
		\]
		Since $H^m(\mathcal A)$ is an algebra, $F_j^{\mathrm p}\in\mathcal S_\theta^m$, and uniqueness of leading extensions gives $Z_{F_j^{\mathrm p}}=Z_j^{\mathrm p}$.
		
		Write $Z_j^{\mathrm p}=(r^{-1}X_j\theta,b_{0,j})$, where $r^{-1}X_j\theta=\gamma_3a_j-\gamma_j a_3$ and $b_{0,j}=\gamma_3b_j-\gamma_j b_3$. With $a_{i,\parallel}=\bar\theta\cdot a_i/2$ and $\bar\theta\cdot\theta=2$, \eqref{eq:weighteddisplacement} gives
		\[
		X_j(x)=\tfrac12\bar\theta\cdot\Phi_{x,[\theta]}(\pi_{\mathcal Q}([F_j^{\mathrm p}]_x))=r(x)(\gamma_3a_{j,\parallel}-\gamma_ja_{3,\parallel})(x).
		\]
		The last expression involves only $r$ and the three fixed $C^4$ leading states, so $X_j\in C^4$ even if the holomorphic frame is chosen separately at each $x$.
		
		To compute $X_j(x)$, choose $s$ with $[\Theta(s)]=[\theta]$. Evaluating the two sections selected in Lemma~\ref{lem:canonicaldisplacement} at $s$ before passing to the quotient gives lifts $\widetilde v_1,\widetilde v_2$ of $v_1(s),v_2(s)$. Complete the lifts to a basis of $\mathcal E_x(\theta)$ by choosing $0\ne\widetilde v_3\in\mathcal Z_x(\theta)$. Apply $\Pi_{x,\theta}^{(2)}$ to shell representatives of the basis and use the Gram matrix calculation preceding \eqref{eq:knownconnectionmatrices} with $q=2$ to find the coefficients in
		\[
		[F_j^{\mathrm p}]_x=\sum_{a=1}^3d_{aj}\widetilde v_a,\quad
		\pi_{\mathcal Q}([F_j^{\mathrm p}]_x)=d_{1j}v_1(s)+d_{2j}v_2(s).
		\]
		Formula \eqref{eq:canonicalmatrix} now gives the scaled displacement and hence $X_j(x)$.
		
		For each pressure solution, \eqref{eq:amplitudetransport} gives $2D(rX_j)=-kb_{0,j}$. Solving for $DX_j$ gives $DX_j=-(D\log r)X_j-kb_{0,j}/(2r)$, so the coefficient matrix for $A_\theta,B_\theta$ factors as
		\[
		\mathsf W:=\begin{pmatrix}DX_1&X_1\\ DX_2&X_2\end{pmatrix}
		=\begin{pmatrix}X_1&b_{0,1}\\ X_2&b_{0,2}\end{pmatrix}
		\begin{pmatrix}-D\log r&1\\ -k/(2r)&0\end{pmatrix}.
		\]
		The first factor is invertible since the pairs $(X_j,b_{0,j})$ are independent, and the second has determinant $k/(2r)>0$. In particular, $\det\mathsf W=(DX_1)X_2-(DX_2)X_1\ne0$ near $x_*$. Applying \eqref{eq:dataoper} to $X_j$ gives $(DX_j)A_\theta+X_jB_\theta=-D^2X_j$ for $j=1,2$. Solving the two equations gives
		\[
		\begin{pmatrix} A_\theta\\ B_\theta\end{pmatrix}
		=-\mathsf W^{-1}\begin{pmatrix} D^2X_1\\ D^2X_2\end{pmatrix}
		=\frac{1}{\det\mathsf W}\begin{pmatrix} X_1D^2X_2-X_2D^2X_1\\ (DX_2)D^2X_1-(DX_1)D^2X_2\end{pmatrix}.
		\]
		Since $X_j\in C^4$, both coefficients are $C^2$ near $x_*$. By \eqref{eq:definitions}, $2D\log\sigma=-D\log c$. Differentiating $D\sigma=A_\theta\sigma/2$ gives $D^2\sigma/\sigma=\tfrac12 DA_\theta+\tfrac14 A_\theta^2$. Substitution in \eqref{eq:dataoper} yields
		\begin{equation}\label{eq:operinvariants}
			A_\theta=-D\log c,\quad V_\theta=B_\theta-\tfrac12 DA_\theta-\tfrac14 A_\theta^2.
		\end{equation}
		
		Since $x_*$ was arbitrary, we know $A_\theta$ and $V_\theta$ throughout $\mathcal B$ for each normalized null vector $\theta$. We now fix $x$ and use the three directions $\theta_{ij}=\mathbf e_i+\mathsf{i}\mathbf e_j$, $1\le i<j\le3$, in the standard basis of $\R^3$. Since $\log c$ is real, the identities $-A_{\theta_{ij}}=\partial_i\log c+\mathsf{i}\partial_j\log c$ determine $\nabla\log c$. For any piecewise smooth path $\alpha:[0,1]\to\mathcal B$ from $\alpha(0)\in\mathcal A$ to $\alpha(1)=x$, we obtain
		\begin{equation}\label{eq:sigmapath}
			\log c(x)=\log c_0+\int_0^1\nabla\log c(\alpha(t))\cdot\alpha'(t)\,dt.
		\end{equation}
		By \eqref{eq:scalarop}, \eqref{eq:H} and $\theta\cdot\theta=0$,
		\[
		V_\theta=\frac{B}{2w^2}D^2\rho-\frac{D^2w}{w}=\theta^T\HH\theta=\theta^TK\theta.
		\]
		Since $K$ is real and symmetric, the same three directions give $V_{\theta_{ij}}=K_{ii}-K_{jj}+2\mathsf{i}K_{ij}$, so $K_{ij}=\tfrac12\operatorname{Im}V_{\theta_{ij}}$ for $i<j$. Using $\tr K=0$, we obtain
		\[
		\operatorname{Re}(V_{\theta_{12}}+V_{\theta_{13}})=2K_{11}-K_{22}-K_{33}=3K_{11}.
		\]
		The remaining diagonal entries are $K_{jj}=K_{11}-\operatorname{Re}V_{\theta_{1j}}$ for $j=2,3$. By \eqref{eq:operinvariants}, the reconstruction gives $\nabla\log c\in C^2$ and $K\in C^1$ throughout $\mathcal B$.
	\end{proof}
	
	With $c$ and $K$ now known, we derive a first-order system for the recovery of $\mu$ along paths.
	
	\begin{lemma}\label{lem:coefficientpaths}
		Let $c,K$ be given on $\mathcal B$ as in Proposition~\ref{prop:pressinvariants}, and suppose $\mu=\mu_0$ on $\mathcal A$ for a known constant $\mu_0$. For each $x\in\mathcal B$, the shear modulus $\mu(x)$ can be reconstructed by solving five scalar first-order ODEs along any piecewise smooth path in $\mathcal B$ from $\mathcal A$ to $x$.
	\end{lemma}
	
	\begin{proof}
		Set $s=\log c$, $\eta=\log r=\tfrac12\log\mu$, $g=\nabla\eta$ and $q=\tfrac13\Delta\eta$. We first express the trace-free part of $\nabla^2\eta$ in terms of $c,K$ and $g$. Since $\beta=\mu c=e^{2\eta+s}$ and $\rho=r^{-2}=e^{-2\eta}$, \eqref{eq:definitions} gives $w=\sqrt{B/\beta}=\sqrt B\,e^{-\eta-s/2}$ and $B\rho/w^2=\beta\rho=c$. Using $e^{-f}\nabla^2e^f=\nabla^2f+\nabla f\otimes\nabla f$ in \eqref{eq:H} gives
		\[
		\begin{aligned}
			\frac{B}{2w^2}\nabla^2\rho=-c\nabla^2\eta+2c\,g\otimes g,\quad 			-\frac{\nabla^2w}{w}=\nabla^2\eta+\tfrac12\nabla^2s-(g+\tfrac12\nabla s)\otimes(g+\tfrac12\nabla s).
		\end{aligned}
		\]
		Adding the two identities gives $\HH=\frac{B}{2w^2}\nabla^2\rho-\frac{\nabla^2w}{w}=(1-c)\nabla^2\eta+S(x,g)$, where
		\[
		S(x,v)=2c\,v\otimes v+\tfrac12\nabla^2s-(v+\tfrac12\nabla s)\otimes(v+\tfrac12\nabla s).
		\]
		Taking the trace-free part gives $K=(1-c)(\nabla^2\eta-qI)+S(x,g)^{\mathrm{tf}}$. Since $1-c=\mu/\ell>0$, we obtain
		\begin{equation}\label{eq:constructiveHessian}
			\nabla^2\eta=F(x,g)+qI,\quad F(x,v):=\frac{K(x)-S(x,v)^{\mathrm{tf}}}{1-c(x)}.
		\end{equation}
		
		The shell value $q=0$ allows us to recover the missing trace along a path once we know how to compute $\nabla q$ in terms of $x,g,q$. Since $\Div(\nabla^2\eta)=\nabla\Delta\eta=3\nabla q$ and $\Div(qI)=\nabla q$, taking the divergence of \eqref{eq:constructiveHessian} gives $2\nabla q=\Div(F(x,g(x)))$. Applying the chain rule and substituting $\partial_i g_b=F_{ib}(x,g)+q\delta_{ib}$ from \eqref{eq:constructiveHessian}, we obtain $\nabla q=E(x,g,q)$, where for $(v,z)\in\R^3\times\R$ and $j=1,2,3$,
		\[
		2E_j(x,v,z):=\sum_{i=1}^3\partial_{x_i}F_{ij}(x,v)+\sum_{i,b=1}^3\partial_{v_b}F_{ij}(x,v)(F_{ib}(x,v)+z\delta_{ib}).
		\]
		Here $\partial_{x_i}$ holds $v$ fixed and $\delta_{ib}$ is the Kronecker delta. The recovered fields $\nabla s\in C^2$ and $K\in C^1$ determine all derivatives entering $F$ and $E$.
		
		Let $\alpha:[0,1]\to\mathcal B$ be any piecewise smooth path from $\alpha(0)\in\mathcal A$ to $x_*=\alpha(1)$. Set $(u,v,z)=(\eta,g,q)\circ\alpha$. On each smooth segment of $\alpha$, the chain rule gives
		\begin{equation}\label{eq:constructiveODE}
			u'=v\cdot\alpha',\quad v'=(F(\alpha,v)+zI)\alpha',\quad z'=E(\alpha,v,z)\cdot\alpha',
		\end{equation}
		where primes denote differentiation with respect to the path parameter $t$.
		Since $\mu=\mu_0$ on $\mathcal A$, the initial values are $(u,v,z)(0)=(\tfrac12\log\mu_0,0,0)$. The material fields solve \eqref{eq:constructiveODE} on $[0,1]$, and polynomial dependence on $(v,z)$ gives uniqueness on each smooth segment. In particular, $u(1)=\tfrac12\log\mu(x_*)$. The identities $\mu=r^2$ and $c=(\lambda+\mu)/(\lambda+2\mu)$ give
		\begin{equation}\label{eq:constructivecoeffs}
			\mu(x_*)=e^{2u(1)},\quad \lambda(x_*)=\mu(x_*)\frac{2c(x_*)-1}{1-c(x_*)}.
		\end{equation}
	\end{proof}
	
	\begin{proof}[Proof of Theorem~\ref{thm:exactreconstruction}]
		The boundary jets determined by $\Lambda_{\lambda,\mu}$ give an exterior extension by Lemma~\ref{lem:exteriormaterial}. For each displacement $f$ on $\partial\mathcal B$, \eqref{eq:shellDN} determines $u_f|_{\partial\Omega}$. Solving the Dirichlet problem in $\mathcal B\setminus\overline\Omega$ with traces $(u_f|_{\partial\Omega},f)$ gives $\mathcal O_h f$ in \eqref{eq:observation}, and \eqref{eq:projectorformula} recovers the shell data. Proposition~\ref{prop:pressinvariants} and Lemma~\ref{lem:coefficientpaths} recover both Lam\'e moduli in $\Omega$.
	\end{proof}

	\section{Uniqueness from mixed pressure--shear moments}\label{sec:uniqueness}
	
	For the second proof of Corollary~\ref{cor:uniqueness}, use the subscript $j$ for quantities associated with $(\lambda_j,\mu_j)$ and set $K_j=\HH_j^{\mathrm{tf}}$, $j=1,2$. For two materials with the same DtT map, the longitudinal identity in \cite{ER02} gives $K_1=K_2$, and Proposition~\ref{prop:mixed} gives mixed pressure--shear moments of $\NN_1-\NN_2$. The moments yield compactly supported solutions of the scalar equation. Holomorphic dependence and homogeneity in the null direction force the solutions to vanish, giving $\sigma_1=\sigma_2$ and, by \eqref{eq:definitions}, $c_1=c_2$. Lemma~\ref{lem:coefficientpaths} completes the proof.
	
	\subsection{The mixed boundary identity}\label{subsec:mixed}
	
	Let the smooth real pairs $(\lambda_j,\mu_j)$, $j=1,2$, satisfy \eqref{eq:positivity} on $\R^3$ and equal the same constant pair $(\lambda_0,\mu_0)$ outside $B_R$. Write $\Lambda_j$ for the DtT map of $(\lambda_j,\mu_j)$ on $\partial\mathcal B$, where $\mathcal B=B_{R_o}$ and $R_o>R$. By \eqref{eq:definitions}, $w_j=\sqrt{B/\beta_j}$ and $\sigma_j=w_jr_j$, with $B=\mu_0c_0$ common to both materials. Fix a normalized null vector $\theta$ and put $D=D_\theta$, $n=\operatorname{Re}\theta\times\operatorname{Im}\theta$, and $\mathcal P_{j,\theta}=D^2+V_{j,\theta}$. In the common basis $(\theta,n)$, we pair a pressure state for the first material with a state of unit shear amplitude for the second. By \eqref{eq:scalartransport}, the scalar equations are
	\begin{equation}\label{eq:choices}
		\mathcal P_{1,\theta}Y_1=0,\quad \gamma_1=0,\quad \mathcal P_{2,\theta}Y_2=-\theta^T\NN_2 n,\quad \gamma_2=1.
	\end{equation}
	Let $Y_1$ be any smooth solution of the first equation near $\overline{\mathcal B}$. To construct $Y_2$, choose a cylinder containing $\overline{\mathcal B}$ with axis parallel to $n$. On each disk $n\cdot x=t$ in the cylinder, the equation for $Y_2$ takes the first-order form $D(Y_2,DY_2)^T=(DY_2,-V_{2,\theta}Y_2-\theta^T\NN_2n)^T$. Lemma~\ref{lem:CRinverse}\ref{item_2_lem_CRinverse} with parameter $t\in[-R_o,R_o]$ gives a smooth solution near $\overline{\mathcal B}$. Equations~\eqref{eq:a} and \eqref{eq:inverseamps} give the leading states $(a_0^{(j)},b_0^{(j)})$, $j=1,2$. Equations~\eqref{eq:Rlead}--\eqref{eq:Slead} and the constraint $\theta\cdot a_0^{(2)}=0$ are homogeneous in $\theta$, so the second pair can be realized with phase $-\theta$. Replacing $\theta$ by $-\theta$ preserves $n$ and $\gamma_2=1$. In the basis $(-\theta,n)$ the scalar $Y$ is $-Y_2$. We use the common basis $(\theta,n)$ below.
	
	Write $O_X(h^a)$ for a remainder whose norm in $X$ is bounded by $Ch^a$ as $h\to0^+$. Proposition~\ref{prop:CGOrealization} with $M=3$ and $K=2$ gives exact elastic solutions $u_{j,h}$ on $\mathcal B$ satisfying
	\begin{equation}\label{eq:mixedCGO}
		\begin{aligned}
			e^{\mp\theta\cdot x/h}u_{j,h}=a_0^{(j)}+h a_1^{(j)}+O_{H_h^2}(h^2),\quad
			e^{\mp\theta\cdot x/h}\Div u_{j,h}=b_0^{(j)}+O_{L^2}(h),
		\end{aligned}
	\end{equation}
	with the upper sign for $j=1$ and the lower sign for $j=2$.
	The complex bilinear boundary pairing $\langle t,f\rangle$ equals $\int_{\partial\mathcal B}t\cdot f\,dS$ for smooth traction $t$ and displacement $f$.
	
	\begin{proposition}\label{prop:mixed}
		Let $Y_1,Y_2$ be smooth near $\overline{\mathcal B}$ and satisfy \eqref{eq:choices}. The elastic solutions in \eqref{eq:mixedCGO} satisfy
		\begin{equation}\label{eq:mixed}
			\lim_{h\to0^+}\langle(\Lambda_1-\Lambda_2)(u_{1,h}|_{\partial\mathcal B}),u_{2,h}|_{\partial\mathcal B}\rangle
			=\frac4B\int_{\mathcal B}\big[(V_{1,\theta}-V_{2,\theta})Y_1Y_2+Y_1\,\theta^T(\NN_1-\NN_2)n\big]\,dx.
		\end{equation}
	\end{proposition}
	
	\begin{proof}
		To cancel the leading transverse displacement of $u_{2,h}$ in the exterior, we subtract a negative-phase solution $\widehat u_h$ for material $1$ with unit shear amplitude. Choose the corresponding $\widehat Y$ as in \eqref{eq:choices}, with $\mathcal P_{1,\theta}\widehat Y=-\theta^T\NN_1n$. Put $U_+=u_{1,h}$, $U_-=u_{2,h}-\widehat u_h$, and $Y_-=Y_2-\widehat Y$. Let $L_0=\mu_0\Delta+k_0\nabla\Div$ be the exterior operator. Write $f_j=u_{j,h}|_{\partial\mathcal B}$ and $\widehat f=\widehat u_h|_{\partial\mathcal B}$. On $\partial\mathcal B$, the common traction operator $\tau_0$ satisfies $\tau_0U_+=\Lambda_1f_1$ and $\tau_0U_-=\Lambda_2f_2-\Lambda_1\widehat f$. Since $U_-|_{\partial\mathcal B}=f_2-\widehat f$, we obtain $\Lambda_1(U_-|_{\partial\mathcal B})-\tau_0U_-=(\Lambda_1-\Lambda_2)f_2$. Bilinear symmetry of the DtT maps and Green's formula for $L_0$ give
		\[
		\begin{aligned}
			\langle(\Lambda_1-\Lambda_2)f_1,f_2\rangle
			=\langle\tau_0U_+,U_-|_{\partial\mathcal B}\rangle-\langle\tau_0U_-,f_1\rangle
			=\int_{\mathcal B}((L_0U_+)\cdot U_--(L_0U_-)\cdot U_+)\,dx.
		\end{aligned}
		\]
		
		The integrand is $\Div J_h$, where
		\[
		J_h=\mu_0((\nabla U_+)^TU_--(\nabla U_-)^TU_+)+k_0((\Div U_+)U_--(\Div U_-)U_+).
		\]
		Choose $\eta\in C_c^\infty(\mathcal B)$ equal to one near $\overline{B_R}$. Since $L_0U_\pm=0$ outside $\overline{B_R}$, the pairing equals $-\int_{\mathcal B}\nabla\eta\cdot J_h\,dx$.
		
		On $\operatorname{supp}\nabla\eta$, the leading transverse terms $n/\sqrt{\mu_0}$ in $u_{2,h}$ and $\widehat u_h$ cancel in $U_-$. With $w=1$ and $r^2=\mu_0$, \eqref{eq:inverseamps} gives the leading displacements $\alpha_\pm\theta$ of $U_\pm$, where $\alpha_+=Y_1/\mu_0$ and $\alpha_-=Y_-/\mu_0$. The leading divergence amplitudes of $U_\pm$ are $b_\pm=-2\mu_0D\alpha_\pm/k_0$ by \eqref{eq:amplitudetransport}. Denote by $C_\pm$ the coefficient of $h$ in $e^{\mp\theta\cdot x/h}U_\pm$. The divergence constraint in \eqref{eq:recursion} gives
		\[
		\theta\cdot C_+=b_+-D\alpha_+,\quad \theta\cdot C_-=D\alpha_--b_-.
		\]
		Put $A_{\pm,h}=e^{\mp\theta\cdot x/h}U_\pm$. On $\operatorname{supp}\nabla\eta$ we have $A_{\pm,h}=\alpha_\pm\theta+hC_\pm+O_{H_h^2}(h^2)$ and
		\[
		(\nabla U_+)^TU_--(\nabla U_-)^TU_+=\frac{2}{h}(A_{+,h}\cdot A_{-,h})\theta+(\nabla A_{+,h})^TA_{-,h}-(\nabla A_{-,h})^TA_{+,h}.
		\]
		Since $\theta\cdot\theta=0$, the last two terms are $O_{L^1}(h)$ and $A_{+,h}\cdot A_{-,h}=h(\alpha_-\theta\cdot C_++\alpha_+\theta\cdot C_-)+O_{L^1}(h^2)$. Put $W=(DY_1)Y_--Y_1DY_-$. Since $\alpha_-D\alpha_+-\alpha_+D\alpha_-=W/\mu_0^2$, we have $b_+\alpha_--b_-\alpha_+=-2W/(\mu_0k_0)$. Substituting the expressions for $\theta\cdot C_\pm$ gives
		\[
		\begin{aligned}
			J_h
			&=[2\mu_0(\alpha_-\theta\cdot C_++\alpha_+\theta\cdot C_-)
			+k_0(b_+\alpha_--b_-\alpha_+)]\theta+O_{L^1}(h)\\
			&=[(2\mu_0+k_0)(b_+\alpha_--b_-\alpha_+)-2W/\mu_0]\theta+O_{L^1}(h)\\
			&=-4(\mu_0^{-1}+k_0^{-1})W\theta+O_{L^1}(h),
		\end{aligned}
		\]
		where the error follows from \eqref{eq:mixedCGO} by Cauchy--Schwarz, since one spatial derivative of the weighted displacement remainder is $O_{L^2}(h)$.
		
		Since $B^{-1}=\mu_0^{-1}+k_0^{-1}$, the limit of the pairing is $(4/B)\int_{\mathcal B}W D\eta\,dx=-(4/B)\int_{\mathcal B}\eta DW\,dx$. Since $\mathcal P_{1,\theta}Y_1=0$ and $Y_-=Y_2-\widehat Y$, \eqref{eq:choices} and the equation for $\widehat Y$ give
		\[
		-DW=Y_1\mathcal P_{1,\theta}Y_-=(V_{1,\theta}-V_{2,\theta})Y_1Y_2+Y_1\,\theta^T(\NN_1-\NN_2)n.
		\]
		The differences $V_{1,\theta}-V_{2,\theta}$ and $\NN_1-\NN_2$ vanish outside $\overline{B_R}$. Since $\eta=1$ on $\overline{B_R}$, the integral of $-\eta DW$ gives \eqref{eq:mixed} after multiplication by $4/B$.
	\end{proof}
	
	\subsection{Compactly supported solutions of the scalar equation}\label{subsec:supported}
	
	Suppose now that $\Lambda_{\lambda_1,\mu_1}=\Lambda_{\lambda_2,\mu_2}$ on $\partial\Omega$. By Subsection~\ref{subsec:boundary}, the boundary jets agree. Lemma~\ref{lem:exteriormaterial} gives extensions agreeing outside $\Omega$. The exterior blocks are common to both materials, so \eqref{eq:shellDN} gives $\Lambda_1=\Lambda_2$ on $\partial\mathcal B$. The scalar denoted by $b_j$ in \cite[Section~3, following (3.4)]{ER04} equals $\beta_j/2=B/(2w_j^2)$. By \eqref{eq:scalarop},
	\[
	(\beta_j/2)^{1/2}D^2((\beta_j/2)^{-1/2})-(\beta_j/2)D^2\rho_j
	=\frac{D^2w_j}{w_j}-\frac{B}{2w_j^2}D^2\rho_j=-V_{j,\theta}.
	\]
	The longitudinal identity in \cite{ER02}, stated explicitly in \cite[Section~3, following (3.5)]{ER04}, gives $V_{1,\theta}=V_{2,\theta}$ in $\mathcal B$. Since $V_{j,\theta}=\theta^T\HH_j\theta$ and both tensors vanish outside $\mathcal B$,
	\begin{equation}\label{eq:ERinput}
		\theta^T\HH_1(x)\theta=\theta^T\HH_2(x)\theta
		\quad\text{for every }x\in\R^3\text{ and every nonzero null vector }\theta.
	\end{equation}
	For $\theta_{ij}=\mathbf e_i+\mathsf{i}\mathbf e_j$, $1\le i<j\le3$, the real and imaginary parts of \eqref{eq:ERinput} give equality of the diagonal differences and off-diagonal entries, respectively. In particular, $K_1=K_2$.
	
	\begin{remark}\label{rem:radial}
		The longitudinal identity \eqref{eq:ERinput} alone does not determine the Lam\'e moduli, even if one pair is constant \cite[Section~3, discussion following (3.5)]{ER04}. For a radial example, fix $B(x_0,a)\Subset\Omega$ and $0\ne\varphi\in C_c^\infty((0,a^2);\R)$. For radial functions of $s=|x-x_0|^2$, the identity $\nabla^2 f(s)=2f'(s)I+4f''(s)(x-x_0)\otimes(x-x_0)$ reduces $\HH^{\mathrm{tf}}=0$ in \eqref{eq:H} to $B\rho''=2ww''$. We prescribe $w$ and integrate twice with $B\rho=c_0$ and $\rho'=0$ for $s\ge a^2$. Set
		\[
		w(s)=1+\varepsilon\varphi(s),\quad B\rho(s)=w(s)^2+c_0-1-2\int_s^\infty(t-s)w'(t)^2\,dt.
		\]
		Put $\mu=\rho^{-1}$, $c=B\rho/w^2$ and $\lambda=\mu(2c-1)/(1-c)$. For all sufficiently small nonzero $\varepsilon\in\R$, the inequalities $\rho>0$ and $1/4<c<1$ hold. The smooth pair $(\lambda,\mu)$ satisfies \eqref{eq:positivity} and equals $(\lambda_0,\mu_0)$ outside $B(x_0,a)$.
		
		Differentiation gives $B\rho'=2ww'+2\int_s^\infty w'(t)^2\,dt$ and $B\rho''=2ww''$. Substitution into \eqref{eq:H} gives
		\[
		\HH=\Big(\frac{B\rho'}{w^2}-\frac{2w'}w\Big)I=\frac{2}{w(s)^2}\Big(\int_s^\infty w'(t)^2\,dt\Big)I.
		\]
		Both pairs satisfy $V_\theta=0$ for every null $\theta$, but the radial pair has $\tr\HH(x_0)>0$ and $c(x_0)=c_0-2\int_0^\infty t w'(t)^2\,dt<c_0$.
	\end{remark}
	
	Write $V_\theta$ for the common value in \eqref{eq:ERinput} and $\mathcal P_\theta=D_\theta^2+V_\theta$. Set
	\begin{equation}\label{eq:DeltaN}
		\mathcal T:=\NN_1-\NN_2,\quad \delta\sigma:=\sigma_1-\sigma_2.
	\end{equation}
	$\mathcal T$ and $\delta\sigma$ are supported in $\overline{B_R}$. Fix a normalized null vector $\theta$ and put $n=\operatorname{Re}\theta\times\operatorname{Im}\theta$. In \eqref{eq:mixed}, the boundary pairing vanishes by equality of the DtT maps, and the $Y_1Y_2$ term vanishes by \eqref{eq:ERinput}. Taking $Y_1=Y$ gives
	\begin{equation}\label{eq:moments}
		\int_{\mathcal B}Y(x)\,\theta^T\mathcal T(x)n\,dx=0
	\end{equation}
	for every solution of $\mathcal P_\theta Y=0$ smooth near $\overline{\mathcal B}$. Subtracting \eqref{eq:longcompat} for the two materials gives
	\begin{equation}\label{eq:Phicompat}
		\mathcal P_\theta(\delta\sigma)=\theta^T\mathcal T\theta.
	\end{equation}
	We seek an analogue of \eqref{eq:Phicompat} for the source $\theta^T\mathcal T n$ with a solution supported in $\overline{B_R}$. On each plane $n\cdot x=t$, integration by parts twice in $D_\theta$ shows that the source must integrate to zero against every solution of $\mathcal P_\theta Y=0$. Lemma~\ref{lem:range} proves sufficiency of this condition, and Lemma~\ref{lem:mixedsupported} derives the planar moments from \eqref{eq:moments}.
	
	\begin{lemma}\label{lem:range}
		On $\R^2$ let $D_y=\partial_{y_1}+\mathsf{i}\partial_{y_2}$ and $P=D_y^2+V$, with $V\in C^\infty(\R^2;\C)$. Let $\mathcal D_0\Subset\mathcal D$ be concentric disks and $F\in C_c^\infty(\mathcal D_0)$. If $\int_{\mathcal D}F\phi\,dy=0$ for every $\phi\in L^2(\mathcal D)$ satisfying $P\phi=0$ in distributions, then $P\psi=F$ has a unique compactly supported smooth solution on $\R^2$, with $\operatorname{supp}\psi\subset\overline{\mathcal D_0}$.
		
		Let $V_s(y)$ and $F_s(y)$ be smooth in $(s,y)\in S\times\R^2$, where $S\subset\R^d$ is open, and put $P_s=D_y^2+V_s$. If each equation $P_s\psi_s=F_s$ has a solution supported in a common compact subset of $\mathcal D$, then $s\mapsto\psi_s$ is smooth in every $H^m(\R^2)$.
	\end{lemma}
	
	\begin{proof}
		Let $\varepsilon_1,\varepsilon_2$ be the standard basis of $\C^2$ and set $M=\left(\begin{smallmatrix}0&1\\-V&0\end{smallmatrix}\right)$. For $Z=(\psi,D_y\psi)^T$ we have $(D_y-M)Z=\varepsilon_2P\psi$. By Lemma~\ref{lem:CRinverse}, choose a smooth invertible matrix $C$ satisfying $D_yC=MC$ near $\overline{\mathcal D}$. For $P\psi=0$, the column $C^{-1}Z$ is holomorphic. Applying the identity theorem on overlapping disks gives unique continuation on connected open sets and uniqueness among compactly supported solutions.
		
		To solve $P\psi=F$, write $Z=CH$. Since $D_yC=MC$, the equation $(D_y-M)Z=\varepsilon_2F$ reduces to $D_yH=qF$ with $q=C^{-1}\varepsilon_2$. Differentiating $q$ gives $D_yq=-C^{-1}M\varepsilon_2=-C^{-1}\varepsilon_1$ and $D_y^2q=C^{-1}M\varepsilon_1=-Vq$. With $\mathfrak z=y_1+\mathsf{i}y_2$, use \eqref{eq:CRparaminverse} to set
		\begin{equation}\label{eq:momentcauchy}
			H(\mathfrak z)=\mathcal C(qF)(\mathfrak z)=\frac{1}{2\pi}\int_{\mathcal D}\frac{q(\mathfrak w)F(\mathfrak w)}{\mathfrak z-\mathfrak w}\,d\mathfrak w.
		\end{equation}
		For $\mathfrak z\notin\overline{\mathcal D}$, the factor $(\mathfrak z-\mathfrak w)^{-1}$ is holomorphic in $\mathfrak w$ near $\overline{\mathcal D}$. Each component of $q(\mathfrak w)/(\mathfrak z-\mathfrak w)$ is then an $L^2$ solution of $P\phi=0$ in $\mathcal D$. Applying the moment condition to \eqref{eq:momentcauchy} gives $H(\mathfrak z)=0$ for all such $\mathfrak z$. Since $qF$ is smooth and compactly supported, $H$ is smooth with $D_yH=qF$, so the column $H$ is holomorphic on $\C\setminus\overline{\mathcal D_0}$ and vanishes there by the identity theorem. Extending $Z=CH$ by zero gives a smooth compactly supported solution of $(D_y-M)Z=\varepsilon_2F$. The first row gives $Z_2=D_yZ_1$ and the second gives $PZ_1=F$.
		
		For the parameter assertion, choose $C_s$ smoothly near any $s_0\in S$ by Lemma~\ref{lem:CRinverse} with $V_s$ in place of $V$. By locality, $F_s$ has the same common support bound as $\psi_s$. Applying $\mathcal C D_y=I$ to the compactly supported column $C_s^{-1}(\psi_s,D_y\psi_s)^T$ gives
		\begin{equation}\label{eq:supportedparameter}
			(\psi_s,D_y\psi_s)^T=C_s\mathcal C\big((C_s^{-1}\varepsilon_2)F_s\big)\quad\text{on }\mathcal D.
		\end{equation}
		The right-hand side of \eqref{eq:supportedparameter} is jointly smooth by Lemma~\ref{lem:CRinverse}\ref{item_2_lem_CRinverse}. The common compact support gives smooth dependence on $s$ in every $H^m(\R^2)$.
	\end{proof}
	
	\begin{lemma}\label{lem:mixedsupported}
		Fix a normalized null vector $\theta$ and suppose \eqref{eq:moments} holds. Write $x=y+tn$ with $y\in\Pi_\theta$ and let $\mathcal D\subset\Pi_\theta$ be a disk centered at $0$ of radius greater than $R_o$. For each $t\in\R$, we have $\int_{\mathcal D}Y(y)\,\theta^T\mathcal T(y+tn)n\,dy=0$ for every $Y\in L^2(\mathcal D)$ satisfying $(D_\theta^2+V_\theta(y+tn))Y=0$ in distributions on $\mathcal D$. A unique function $\psi_{\theta,n}\in C_c^\infty(\R^3)$ solves
		\begin{equation}\label{eq:psishear}
			\mathcal P_\theta\psi_{\theta,n}=\theta^T\mathcal T n.
		\end{equation}
		The support of $\psi_{\theta,n}$ lies in $\overline{B_R}$.
	\end{lemma}
	
	\begin{proof}
		Fix $t_0\in\R$ and an $L^2$ solution $Y_*$ on $\mathcal D$ at $t_0$. By planar ellipticity, $Y_*$ is smooth in $\mathcal D$. Lemma~\ref{lem:CRinverse}\ref{item_3_lem_CRinverse}, applied to the system for $(Y,D_\theta Y)^T$, gives a smooth family $Y_t$ of homogeneous solutions on $\mathcal D$ for $t$ in an interval $I$ about $t_0$, with $Y_{t_0}=Y_*$. For $\chi\in C_c^\infty(I)$, the function $\chi(t)Y_t(y)$, extended by zero in $t$, is a solution near $\overline{\mathcal B}$ since $D_\theta t=0$. By \eqref{eq:moments},
		\[
		\int_I\chi(t)\int_{\mathcal D}Y_t(y)\,\theta^T\mathcal T(y+tn)n\,dy\,dt=0.
		\]
		Since $\mathcal T$ is supported in $\overline{B_R}$, the inner integral is continuous in $t$ and vanishes at $t_0$ by the arbitrariness of $\chi$.
		
		Choose a fixed disk $\mathcal D_0$ centered at $y=0$ with radius between $R$ and $R_o$. Lemma~\ref{lem:range} gives a unique solution on each slice supported in $\overline{\mathcal D_0}$, smooth in $t$ in every planar Sobolev norm. The resulting function $\psi_{\theta,n}$ is smooth on $\R^3$. On the connected set $\{y:|y|^2+t^2>R^2\}$, the equation is homogeneous and the solution vanishes for large $|y|$. Unique continuation gives $\operatorname{supp}\psi_{\theta,n}\subset\overline{B_R}$.
	\end{proof}
	
	\subsection{Holomorphic dependence on the null direction}
	
	For a nonzero null vector $\theta$, put $\kappa=|\operatorname{Re}\theta|$, $\widehat\theta=\theta/\kappa$, and $n=\tfrac{\mathsf{i}}2\widehat\theta\times\overline{\widehat\theta}$. Since $n$ depends on $\bar\theta$, the source $\theta^T\mathcal T n$ need not depend holomorphically on $\theta$. To allow a holomorphic choice of the second vector, we consider all sources $\theta^T\mathcal T\xi$ with $\xi\in\theta^\perp$. Since $\theta,n$ span $\theta^\perp$, define $\xi\mapsto\psi_{\theta,\xi}$ by linearity from $\psi_{\theta,\theta}=\delta\sigma$ and $\psi_{\theta,n}=\kappa^{-1}\psi_{\widehat\theta,n}$. Since $\mathcal P_\theta=\kappa^2\mathcal P_{\widehat\theta}$, \eqref{eq:Phicompat} and \eqref{eq:psishear} give
	\begin{equation}\label{eq:psiv}
		\mathcal P_\theta\psi_{\theta,\xi}=\theta^T\mathcal T\xi,\quad \psi_{\theta,\theta}=\delta\sigma.
	\end{equation}
	The solution is supported in $\overline{B_R}$. For $t\in\C\setminus\{0\}$, $\mathcal P_{t\theta}=t^2\mathcal P_\theta$ and $(t\theta)^T\mathcal T\xi=t\theta^T\mathcal T\xi$. Uniqueness of compactly supported solutions on each plane gives
	\begin{equation}\label{eq:homogeneity}
		\psi_{t\theta,\xi}=t^{-1}\psi_{\theta,\xi}.
	\end{equation}
	
	For related arguments using a complex direction parameter, see \cite{Esk01,Cek25}.
	
	\begin{lemma}\label{lem:mixedholomorphic}
		For each $x\in\R^3$ and holomorphic families $\theta(\zeta),\xi(\zeta)\in\C^3$ with $\theta(\zeta)$ nonzero and null and $\theta(\zeta)\cdot\xi(\zeta)=0$, the function $\zeta\mapsto\psi_{\theta(\zeta),\xi(\zeta)}(x)$ is holomorphic. In fact $\psi_{\theta,\xi}=0$ for every nonzero null $\theta$ and every $\xi\in\theta^\perp$.
	\end{lemma}
	
	\begin{proof}
		Put $\kappa=|\operatorname{Re}\theta(\zeta)|$, $e_1=\operatorname{Re}\theta(\zeta)/\kappa$, $e_2=\operatorname{Im}\theta(\zeta)/\kappa$, and $n=e_1\times e_2$. In the coordinates $x=y_1e_1+y_2e_2+tn$, $D_{\theta(\zeta)}=\kappa D_y$. Dividing \eqref{eq:psiv} by $\kappa^2$ gives a planar equation with principal part $D_y^2$ and smooth potential and source in $(\operatorname{Re}\zeta,\operatorname{Im}\zeta,t,y)$. The solutions are supported in $|y|\le R$. By Lemma~\ref{lem:range} and planar Sobolev embedding, the solutions depend smoothly on $(\operatorname{Re}\zeta,\operatorname{Im}\zeta,t,y)$ and, after the smooth change of coordinates, on $(\operatorname{Re}\zeta,\operatorname{Im}\zeta,x)$.
		
		At fixed $x$, the coefficients of $D_{\theta(\zeta)}^2$, the potential $\theta(\zeta)^T\HH_1(x)\theta(\zeta)$ and the source $\theta(\zeta)^T\mathcal T(x)\xi(\zeta)$ are holomorphic in $\zeta$. Differentiating \eqref{eq:psiv} gives $\mathcal P_{\theta(\zeta)}\partial_{\bar\zeta}\psi_{\theta(\zeta),\xi(\zeta)}=0$. The support of the derivative lies in $\overline{B_R}$ for every $\zeta$, so uniqueness on each plane gives $\partial_{\bar\zeta}\psi_{\theta(\zeta),\xi(\zeta)}=0$.
		
		Fix $x$. For $s=(s_0,s_1)\ne0$ and $j=1,2$, set $f_j(s)=\psi_{\Theta(s),h_j(s)}(x)$ using \eqref{eq:conicframe}. Since $\Theta(ts)=t^2\Theta(s)$ and $h_j(ts)=t h_j(s)$, \eqref{eq:homogeneity} and linearity in $\xi$ give $f_j(ts)=t^{-1}f_j(s)$ for $t\ne0$. The function $\zeta\mapsto f_j(1,\zeta)$ is entire and satisfies
		\begin{equation}\label{eq:Liouville}
			f_j(1,\zeta)=\zeta^{-1}f_j(1/\zeta,1)=O(|\zeta|^{-1})\quad\text{as }|\zeta|\to\infty,
		\end{equation}
		since $f_j(\cdot,1)$ is holomorphic at zero. Liouville's theorem gives $f_j(1,\cdot)=0$, and homogeneity and continuity give $f_j=0$ on $\C^2\setminus\{0\}$. Since $h_1(s),h_2(s)$ span $\Theta(s)^\perp$, linearity in $\xi$ gives $\psi_{\Theta(s),\xi}(x)=0$ for every $\xi\in\Theta(s)^\perp$. By \eqref{eq:homogeneity} and \eqref{eq:psiv} with $\xi=\theta$,
		\begin{equation}\label{eq:psizero}
			\psi_{\theta,\xi}=0\quad(\xi\in\theta^\perp),\quad \delta\sigma=0.\qedhere
		\end{equation}
	\end{proof}
	
	\begin{proof}[Second proof of Corollary~\ref{cor:uniqueness}]
		By \eqref{eq:ERinput}, $K_1=K_2$. Equations~\eqref{eq:definitions} and~\eqref{eq:psizero} give $c_1=B/\sigma_1^2=B/\sigma_2^2=c_2$. Applying Lemma~\ref{lem:coefficientpaths} with the common shell value $\mu_0$ yields $\mu_1=\mu_2$ throughout $\mathcal B$, and \eqref{eq:constructivecoeffs} gives $\lambda_1=\lambda_2$ in $\Omega$.
	\end{proof}
	
	\clearpage
	\appendix
	\section{Notation}\label{app:notation}
	
	\begin{table}[!ht]
		\centering
		\caption{Principal notation in the reconstruction.}\label{tab:notation}
		\small
		\renewcommand{\arraystretch}{1.22}
		\begin{tabular}{|l|p{0.69\linewidth}|}
			\hline
			\textbf{Symbol} & \textbf{Definition} \\ \hline
			$k,\ell,c$ & $k=\lambda+\mu$, $\ell=\lambda+2\mu$, $c=k/\ell$. \\ \hline
			$r,\rho,\beta,B$ & $r=\sqrt\mu$, $\rho=r^{-2}=\mu^{-1}$, $\beta=\mu c$, and $B$ is the value of $\beta$ on $\mathcal A$. \\ \hline
			$[\theta],D_\theta$ & $[\theta]=\C\theta$ for $\theta\ne0$ with $\theta\cdot\theta=0$, and $D_\theta=\theta\cdot\nabla$. \\ \hline
			$n,X,\gamma$ & For $\theta=e_1+\mathsf{i}e_2$ with $e_1,e_2$ real and orthonormal, $n=e_1\times e_2$ and $ra_0=X\theta+\gamma n$. \\ \hline
			$z,T,w,\sigma,Y$ & $z=rX$, $T=(\ell/\mu)b_0$, $w=\sqrt{B/\beta}$, $\sigma=wr=\sqrt{B/c}$, $Y=wz=\sigma X$. \\ \hline
			$\mathcal B,\mathcal A$ & The ball $B_{R_o}$ and the exterior shell $B_{R_o}\setminus\overline{B_{R_i}}$. \\ \hline
			$\mathcal O_h$ & $\mathcal O_h f=e^{-\theta\cdot x/h}(u_f,\Div u_f)|_{\mathcal A}$, where $Lu_f=0$ in $\mathcal B$ and $u_f|_{\partial\mathcal B}=f$. \\ \hline
			$\mathcal S_\theta,Z_F$ & $\mathcal S_\theta$ consists of the shell restrictions of $L^2$ leading states in direction $\theta$. For $F\in\mathcal S_\theta$, $Z_F$ is the unique leading state with $Z_F|_{\mathcal A}=F$. \\ \hline
			$Q_{h,\theta},Q_\theta$ & Orthogonal projections in $L^2(\mathcal A)^4$ onto $\overline{\operatorname{ran}\mathcal O_h}^{\,L^2(\mathcal A)^4}$ and $\mathcal S_\theta$, respectively. \\ \hline
			$\mathcal S_\theta^m,\mathcal S_\theta^\infty$ & $\mathcal S_\theta^m=\mathcal S_\theta\cap H^m(\mathcal A)^4$ and $\mathcal S_\theta^\infty=\bigcap_{m\ge0}\mathcal S_\theta^m$. \\ \hline
			$P_\theta^{(m)},\Pi_{x,\theta}^{(m)}$ & Orthogonal projections from $H^m(\mathcal A)^4$ onto $\mathcal S_\theta^m$ and from $\mathcal S_\theta^m$ onto $(\ker\operatorname{ev}_x)^\perp$ in $\mathcal S_\theta^m$, respectively, for $m\ge2$. \\ \hline
			$\mathcal I_{x,\theta}^\infty,\mathcal E_x(\theta)$ & $\mathcal I_{x,\theta}^\infty$ is the span of the products $p_{\xi,x}F$ in \eqref{eq:datafiber}. In $\mathcal E_x(\theta)=\mathcal S_\theta^\infty/\mathcal I_{x,\theta}^\infty$, evaluation identifies $[F]_x=F+\mathcal I_{x,\theta}^\infty$ with $Z_F(x)\in\theta^\perp\times\C$. \\ \hline
			$\nabla_\theta,\bar\partial$ & Spatial covariant derivative in direction $\theta$ and the operator defining holomorphic sections in $[\theta]$ at fixed $x$. \\ \hline
			$H^0(\mathcal E_x)$ & The space of global holomorphic sections of $\mathcal E_x$ over $\mathbb{CP}^1$. \\ \hline
			$\mathcal Z_x(\theta),\mathcal P_x(\theta)$ & Under evaluation, the pure divergence line $\{0\}\times\C$ and the pressure plane $\C\theta\times\C$, respectively. \\ \hline
			$\mathcal Q,\mathcal G$ & The displacement quotient $\mathcal E/\mathcal Z$ and the shear quotient $\mathcal E/\mathcal P$, respectively. \\ \hline
			$\mathcal O(1)$ & The dual tautological line bundle over $\mathbb{CP}^1$. Its fiber at a line $p\subset\C^2$ is the space $p^*$ of complex-linear functionals on $p$. \\ \hline
			$\Gamma_{\mathrm{sh}},\Phi_{x,[\theta]}$ & The shear functional maps the class of $(a,b)$ in $\mathcal G_x(\theta)$ to $r(x)n\cdot a$. The scaled displacement map sends the class of $(a,b)$ in $\mathcal Q_x(\theta)$ to $r(x)a$. \\ \hline
			$\HH,\NN,K$ & The tensors in \eqref{eq:H} and \eqref{eq:N}, with $K=\HH^{\mathrm{tf}}$. \\ \hline
			$\mathcal P_\theta,V_\theta$ & $\mathcal P_\theta=D_\theta^2+V_\theta$, where $V_\theta=\theta^T\HH\theta=\theta^TK\theta$. \\ \hline
			$A_\theta,B_\theta$ & The coefficients of $D_\theta X$ and $X$ in \eqref{eq:dataoper}, respectively. \\ \hline
		\end{tabular}
	\end{table}
	\clearpage

	\section*{Statements and declarations}
	
	\para{Data availability statement} No datasets were generated or analyzed.
	
	\para{Conflict of interest} The authors declare no conflicts of interest.
	
	\para{Acknowledgments} The second author is partially supported by the National Science and Technology Council (NSTC), Taiwan, under the project 113-2115-M-A49-017-MY3. The second author also acknowledges financial support from the Alexander von Humboldt Foundation through the Henriette Herz Scouting Programme, hosted by Universit\"at Duisburg-Essen, Germany. The third author was supported by the Hong Kong RGC General Research Funds (projects 11311122, 11304224 and 11303125).
	
	\para{AI disclosure} The second author used ChatGPT (OpenAI) to check calculations and improve the exposition throughout the manuscript. Discussions with ChatGPT also helped refine several mathematical arguments, particularly in Section~\ref{sec:transportdata}. The authors take full responsibility for all mathematical statements and proofs.
	
	\raggedbottom
	
	\bibliographystyle{amsplain}
	\bibliography{ref}
	
\end{document}